\documentclass[10pt]{amsart}
\PassOptionsToPackage{shortlabels}{enumitem}
\usepackage{amssymb, enumitem}
\usepackage[all]{xy}
\usepackage{hyperref, aliascnt}
\usepackage[english]{babel}
\usepackage{enumitem}
\usepackage{bbm}
\usepackage{tikz-cd}
\usepackage{comment}

\def\today{\number\day\space\ifcase\month\or   January\or February\or
   March\or April\or May\or June\or   July\or August\or September\or
   October\or November\or December\fi\   \number\year}

\theoremstyle{definition}
\newtheorem{lma}{Lemma}[section]

\newaliascnt{thmCt}{lma}
\newtheorem{thm}[thmCt]{Theorem}
\aliascntresetthe{thmCt}

\newaliascnt{corCt}{lma}
\newtheorem{cor}[corCt]{Corollary}
\aliascntresetthe{corCt}

\newaliascnt{cnjCt}{lma}

\aliascntresetthe{cnjCt}

\newaliascnt{exCt}{lma}

\aliascntresetthe{exCt}

\newaliascnt{propCt}{lma}
\newtheorem{prop}[propCt]{Proposition}
\aliascntresetthe{propCt}

\newtheorem*{thm*}{Theorem}
\newtheorem*{cor*}{Corollary}
\newtheorem*{prop*}{Proposition}

\newcounter{theoremintro}
\newtheorem{thmintro}[theoremintro]{Theorem}
\newtheorem{corintro}[theoremintro]{Corollary}

\newaliascnt{pgrCt}{lma}

\aliascntresetthe{pgrCt}

\newaliascnt{dfCt}{lma}
\newtheorem{df}[dfCt]{Definition}
\aliascntresetthe{dfCt}

\newaliascnt{remCt}{lma}
\newtheorem{rem}[remCt]{Remark}
\aliascntresetthe{remCt}

\newaliascnt{remsCt}{lma}

\aliascntresetthe{remsCt}

\newaliascnt{egCt}{lma}

\aliascntresetthe{egCt}

\newaliascnt{egsCt}{lma}

\aliascntresetthe{egsCt}

\newaliascnt{qstCt}{lma}

\aliascntresetthe{qstCt}

\newaliascnt{pbmCt}{lma}

\aliascntresetthe{pbmCt}

\newaliascnt{notaCt}{lma}
\newtheorem{nota}[notaCt]{Notation}
\aliascntresetthe{notaCt}

\newcommand{\beq}{\begin{equation}}
\newcommand{\eeq}{\end{equation}}
\newcommand{\beqa}{\begin{eqnarray*}}
\newcommand{\eeqa}{\end{eqnarray*}}
\newcommand{\bal}{\begin{align*}}
\newcommand{\eal}{\end{align*}}
\newcommand{\bi}{\begin{itemize}}
\newcommand{\ei}{\end{itemize}}
\newcommand{\be}{\begin{enumerate}}
\newcommand{\ee}{\end{enumerate}}

\newcommand{\ep}{\varepsilon}

\newcommand{\Q}{{\mathbb{Q}}}

\newcommand{\Z}{{\mathbb{Z}}}
\newcommand{\R}{{\mathbb{R}}}
\newcommand{\C}{{\mathbb{C}}}
\newcommand{\N}{{\mathbb{N}}}

\newcommand{\K}{{\mathcal{K}}}
\newcommand{\Ca}{{\mathcal{Q}}}
\newcommand{\M}{{\mathcal{M}}}

\newcommand{\U}{{\mathcal{U}}}

\newcommand{\T}{{\mathbb{T}}}

\newcommand{\id}{{\mathrm{id}}}

\newcommand{\spec}{{\mathrm{sp}}}

\newcommand{\supp}{{\mathrm{supp}}}

\newcommand{\Aut}{{\mathrm{Aut}}}

\newcommand{\Ext}{{\mathrm{Ext}}}

\newcommand{\Ad}{{\mathrm{Ad}}}
\newcommand{\Aff}{{\mathrm{Aff}}}

\date{\today}

\author[Eusebio Gardella]{Eusebio Gardella}
\address{Eusebio Gardella
Department of Mathematical Sciences, Chalmers University of
Technology and University of Gothenburg, Gothenburg SE-412 96, Sweden.}
\email{gardella@chalmers.se}
\urladdr{www.math.chalmers.se/~gardella}

\title[A classification theorem for strongly outer actions]{A classification theorem for amenable,\\ strongly outer actions}
\thanks{The author was supported by the Swedish Research Council through the
VR grant 2025-05763, ``Symmetries of simple C*-algebras''.}
\hypersetup{pdftitle={A classification theorem for strongly outer actions},
  pdfauthor={Eusebio Gardella}}

\usepackage{mathtools}
\newcommand{\Pcal}{\mathcal{P}}
\newcommand{\KK}{\operatorname{KK}}
\newcommand{\cc}{\simeq_{\mathrm{cc}}}
\renewcommand{\M}{M}
\renewcommand{\Ca}{Q}
\renewcommand{\Ext}{\operatorname{Ext}}
\renewcommand{\spec}{\operatorname{sp}}
\renewcommand{\Aff}{\operatorname{Aff}}

\newaliascnt{corintroCt}{theoremintro}

\newtheorem{corintro}[corintroCt]{Corollary}
\aliascntresetthe{corintroCt}

\newtheorem*{cnjintro*}{Conjecture}

\newenvironment{claim}
  {\par\vspace{.2cm}\noindent\textbf{Claim:}\enspace\itshape\ignorespaces}
  {\ifhmode\unskip\/\fi\ignorespacesafterend}
\newenvironment{claimproof}
  {\normalfont\nobreakspace\ignorespaces}
  {\par\vspace{.2cm}\ignorespacesafterend}
\numberwithin{equation}{section}
\setlist[enumerate]{label=\textup{(\arabic*)}}

\begin{document}

\begin{abstract}
Let $G$ be a countable group with the Haagerup property. By proving
existence and uniqueness results for
cocycle morphisms into sequence algebras, we classify strongly outer amenable
actions of $G$ on simple, separable, unital, stably finite, nuclear, $\mathcal{Z}$-stable C*-algebras
which satisfy the Universal
Coefficient Theorem (UCT). More explicitly, we prove that two such actions are cocycle conjugate precisely
when there are an invertible KK$^G$-class preserving the unit and an equivariant
affine homeomorphism of their trace spaces satisfying a natural 
compatibility condition
in equivariant KK-theory. Compatibility with the ordinary trace
pairing does not suffice for classification, even for actions of $\mathbb{Z}$ on the irrational rotation algebra.

We obtain the following two prominent applications, without assuming the UCT. First, we show that
strongly outer amenable actions of countable groups with the Haagerup property on such algebras absorb the Bernoulli shift on $\mathcal{Z}$. And second, for torsion-free amenable groups, any two strongly outer actions on a stably finite, strongly self-absorbing C*-algebra are cocycle conjugate. 
\end{abstract}
\maketitle
\tableofcontents

\section{Introduction}
The classification of outer actions on the hyperfinite $\mathrm{II}_1$-factor $\mathcal R$ goes back to the work of Connes on cyclic groups
(\cite[Corollary 3]{ConnesOuter} and \cite[Theorem 1.5]{Connes}) and of Jones
on finite groups \cite{Jones}, and it culminated with Ocneanu's work \cite{Ocneanu}, who proved that any two
outer actions of a countable amenable group $G$ on $\mathcal R$ are cocycle
conjugate.
A convenient model for the unique outer action on $\mathcal{R}$ is the \emph{Bernoulli shift} $\overline{\beta}_G$, which permutes
the factors of the von Neumann tensor product
$\overline{\bigotimes}_{g\in G}\mathcal{R}\cong\mathcal{R}$ according to the group operation on $G$. In fact, Popa later used the Bernoulli shift as the model action to obtain a new proof of Ocneanu's theorem for finitely-generated groups; see \cite[Theorem~4.5 and p.~209]{PopaWstar}.

One major ingredient in proving uniqueness of outer actions on $\mathcal{R}$ is the W*-Rokhlin property, which is a noncommutative analog of the Rokhlin lemma in Ergodic Theory.
Given an automorphism $\alpha$ of $\mathcal{R}$ whose nonzero powers are outer and given $n\in\N$, the W*-Rokhlin property for $\alpha$ (established in \cite[Theorem~1.2.5]{ConnesOuter}) allows us to find projections $p_0,\ldots,p_n\in\mathcal{R}^\omega\cap \mathcal{R}$ which are permuted cyclically by $\alpha$ and add up to the unit. A C*-algebraic version of the Rokhlin property appeared in early work on finite cyclic group actions on UHF algebras by Kishimoto \cite{KishimotoPeriodic}, by Herman and Jones \cite{HermanJones}, and by Fack and Mar\'echal \cite{FackMarechalSym,FackMarechalPeriodic}.
This line of research saw a major highlight in Izumi's work \cite{IzumiRokhlinI}, who
showed that two Rokhlin actions of a finite group which are pointwise approximately unitarily equivalent are, in fact, conjugate; see \cite[Theorem~3.5]{IzumiRokhlinI}. 

On the other hand, and unlike the case for outer actions of amenable groups on $\mathcal{R}$, the C*-Rokhlin property is not automatic, and it is indeed too restrictive for actions on C*-algebras, as it for example requires the existence of nontrivial projections.
In particular, no action of
a nontrivial finite group on $\mathcal{Z}$ has the Rokhlin property. 
There is, however, a very promising candidate for a model action on $\mathcal{Z}$, namely the Bernoulli shift $\beta_G$ on $\mathcal{Z}\cong\bigotimes_{g\in G}\mathcal{Z}$. Note that the weak extension of $\beta_G$ in the GNS representation of $\mathcal{Z}$ is conjugate to $\overline{\beta}_G$.

When trying to classify actions on C*-algebras, it is reasonable to 
assume, at a minimum, that the extensions of the actions in question to the weak closures in GNS representations (of invariant traces) can themselves be
classified. This leads to the notion of \emph{strong outerness}: 
an automorphism $\alpha\in\Aut(A)$ of a C*-algebra $A$ with traces is said to be 
strongly outer if whenever $\tau\in T(A)$ is $\alpha$-invariant, then the 
extension of $\alpha$ in the GNS representation is outer. Moreover, an action
$G\to \Aut(A)$ is strongly outer if the automorphism associated to every nontrivial group element is strongly outer. 
For a few decades now, strong outerness has been regarded as the ``right" C*-algebraic analog for W*-algebraic outerness. Early results supporting this
perspective include Kishimoto's \cite[Theorems~1.3 and~1.4]{KishimotoUHF} establishing uniqueness up to
cocycle conjugacy for strongly outer actions of $\mathbb{Z}$ on UHF algebras, as well as Sato's uniqueness of strongly outer automorphisms of $\mathcal{Z}$; see \cite[Theorem~1.3]{Sato}. 
For UHF algebras of infinite type and for $\mathcal{Z}$, Izumi conjectured
uniqueness for actions of amenable groups admitting a finite CW model for
their classifying space in his ICM address 
\cite[Conjecture~2(2)]{IzumiICM}. Matui and Sato
proved uniqueness on $\mathcal{Z}$ for $\mathbb{Z}^2$ in
\cite[Theorem~7.9]{MatuiSato}, and for the Klein bottle group
in \cite[Theorem~7.15]{MatuiSatoII}.
Extending these results, Szab\'o proved uniqueness for a class of torsion-free elementary amenable
groups containing all countable torsion-free abelian groups in
\cite[Theorem~C and Corollary~3.3]{SzaboElementary}. 
These developments led Szab\'o to formulate the following conjecture in 
\cite[Conjecture~A]{SzaboElementary}; see also \cite[Conjecture~A]{GL} and \cite[Problem~LI]{STW99}.

\begin{cnjintro*}
Let $G$ be a countable, torsion-free\footnote{There are couterexamples to uniqueness if $G$ is allowed to have torsion; see \cite{BlackadarCAR}.} amenable group and let $\mathcal{D}$
be a strongly self-absorbing C*-algebra. Then any two strongly outer action of $G$ on $\mathcal{D}$ are cocycle conjugate.
\end{cnjintro*}

The recent breakthrough of Gabe-Szabo 
\cite{GSKP} established this conjecture when $\mathcal{D}$ is purely infinite,
while the stably finite case remained open in general. We confirm this conjecture in \autoref{cor:ssa-intro} below.

On more general C*-algebras, uniqueness can fail even for actions of
$\Z$, as we show in \autoref{prop:rotation-example}. For strongly
outer, locally KK-trivial cocycle actions of $\Z^2$ on unital simple AF
algebras with finitely many extremal traces, Matui and Sato classified
the actions up to cocycle conjugacy via an approximately inner
automorphism by an $\operatorname{OrderExt}$-class
\cite[Theorem~6.9]{MatuiSatoII}.

The categorical approach developed by
Szab\'o's in \cite{SCat} allows us, among other things, 
to use Elliott's intertwining argument
in order to obtain cocycle conjugacies. The technical issue that 
Szab\'o addressed was, essentially, that of finding a 
(useful) notion of morphisms for $G$-C*-algebras for which the isomorphisms
are precisely the cocycle conjugacies. Szab\'o's
\emph{cocycle morphisms} (see \autoref{def:cocycle-morphism})
consist of a homomorphism and a unitary cocycle (for the codomain action) 
making the
homomorphism equivariant after perturbation of the target action with respect to the cocycle. Using this machinery, the dynamical Kirchberg--Phillips theorem of
Gabe and Szab\'o gives a classification for outer actions of every countable amenable group
$G$ (and more generally, too) in the purely infinite setting: two outer actions of $G$ on stable Kirchberg algebras are
cocycle conjugate exactly when they are $\KK^G$-equivalent; see \cite[Theorem~A]{GSKP}. 

\cite[Problem~LIII]{STW99} asks for a stably finite counterpart to
the Gabe-Szab\'o's theorem. It is not entirely clear what the invariant should be for actions on C*-algebras with traces: beyond equivariant KK-theory, one 
expects to record the induced action on the trace spaces, and there ought to be
a compatibility condition between the two (similarly to the nonequivariant setting through the Elliott invariant).

We work beyond the setting of amenable groups, so we will
consider amenable actions in the sense of Anantharaman-Delaroche
\cite{AD87}. We will occassionally also use a weaker version of amenability, introduced in \cite{GGKNV} and 
called \emph{tracial amenability}, which in our setting
is equivalent to (topological) amenability of the induced action on $T(A)$ is topologically amenable \cite[Theorem~2.5]{GGKNV}. 
For actions on classifiable C*-algebras, the difference between
amenability and tracial amenability is precisely equivariant property (SI); see \cite[Theorem~B]{GarKraVac_actions_2024}.

In some of our arguments, it will be important to be able to prove whether a class in $\KK^G$ is invertible by showing that its restriction to every finite subgroup of $G$ is invertible. For amenable groups, this is a well-known consequence of a result of Meyer-Nest in \cite{MN}. Beyond amenable groups, we will need a mild assumption on the group $G$ that allows this argument to go through (as shown in the work \cite{HigsonKasparov} of Higson and Kasparov) and this assumption is the \emph{Haagerup property}; see \cite{CCJJV_Haagerup_2001}.

In this paper, we propose a complete invariant for classification, up to cocycle conjugacy, for strongly outer amenable actions of countable groups with the Haagerup property on unital classifiable, stably finite C*-algebras, thus settling \cite[Problem~LIII]{STW99}. (We allow groups with torsion,
arbitrary trace simplices, and arbitrary actions on the trace spaces.) 
As anticipated above, the invariant we use consists of a KK$^G$-equivalence and an equivariant affine homeomorphism of tracial state spaces, with a compatibility condition which we call \emph{tracial compatibility}, which we
proceed to define. 

Let $G$ be a countable group with the Haagerup property, and let $\alpha\colon G\to\Aut(A)$
and $\beta\colon G\to\Aut(B)$ be amenable and strongly outer actions on simple,
separable, unital, stably finite, nuclear, $\mathcal{Z}$-stable C*-algebras. Denote by
$\mathcal{M}_A$ the uniform tracial completion of $A$. 
By extending \cite[Theorem~9.13]{CCEGSTW} to the equivariant setting, we show 
that strong outerness gives a version of Ocneanu's 
theorem at the level of the tracial completions in which one may prescribe
the map on traces; see \autoref{prop:tracialCC}. More explicitly, given an equivariant affine
homeomorphism $h\colon T(B)\to T(A)$, there is a cocycle conjugacy
$(\Theta,\mathbbmss{w})\colon(\mathcal{M}_A,\alpha)\to(\mathcal{M}_B,\beta)$
such that $(\tau\circ\Theta)|_A=h(\tau)$ for all $\tau\in T(B)$.  
In order to produce a KK$^G$-class from $h$, we need to compare different choices of
$(\Theta,\mathbbmss{w})$. For this, we construct the auxiliary $G$-algebra 
$\mathcal{Q}_B=\varinjlim \mathcal{M}_{B\otimes\mathcal{Z}^{\otimes n}}$,
with Bernoulli shifts on the additional copies of $\mathcal{Z}$. 
We set $\theta=\Theta|_A\colon A\to \mathcal{M}_B$ and regard the cocycle morphism $(\theta,\mathbbmss{w})$ as taking values in the larger algebra $\mathcal{Q}_B$. If $A$
satisfies the UCT, we show in \autoref{prop:canonicalclass} that the class $[(\theta,\mathbbmss{w})]\in \KK^G(A,\mathcal{Q}_B)$ depends only on
$h$. We denote this class by
$\mathfrak{t}_{\alpha,\beta}(h)$. With $\lambda_B\colon B\to \mathcal{Q}_B$ denoting the canonical inclusion, we say that a class $x\in \KK^G(A,B)$ is \emph{tracially compatible} with $h$ if $\KK^G(\lambda_B)(x)=\mathfrak{t}_{\alpha,\beta}(h)$. 
Our classification theorem is then the 
following: 

\begin{thmintro}[Classification]\label{thm:main}
	Let $G$ be a countable group with the Haagerup property, and let $A$ and $B$ be simple,
	separable, unital, stably finite, nuclear, $\mathcal{Z}$-stable C*-algebras
	satisfying the UCT. Let $\alpha\colon G\to\Aut(A)$ and
	$\beta\colon G\to\Aut(B)$ be amenable and strongly outer actions. Then the following
	are equivalent.
	\begin{enumerate}
		\item $(A,\alpha)$ and $(B,\beta)$ are cocycle conjugate.
		\item There are an equivariant
		affine homeomorphism $h\colon T(B)\to T(A)$ and a tracially compatible invertible class $x\in\KK^G(A,B)$ preserving the units.
	\end{enumerate}
\end{thmintro}

When $G=\{1\}$, one can check that tracial compatibility
amounts exactly to preservation of the pairing between $K$-theory and traces.
Indeed, by \autoref{prop:QK} the trace
pairing gives an isomorphism $K_0(\mathcal{Q}_B) \cong \Aff(T(B))$, and $K_1(\mathcal{Q}_B)=0$. Since $\Aff(T(B))$ is divisible as an abelian group, the Ext term in the UCT vanishes, and the UCT
determines a class in
$\KK(A,\mathcal{Q}_B)$ by its map on $K_0$ (see also the proof of
\cite[Proposition~8.6]{CGSTW}). In general, tracial compatibility always
implies that the pairing is preserved (see \autoref{lem:pairing}). It may be tempting to think that our 
condition on tracial compatibility should be replaced by preservation of 
the pairing, and in \autoref{prop:rotation-example} we construct 
examples of strongly outer $\Z$-actions on irrational rotation algebras 
showing that this is not the case.

Before moving on, we briefly describe the role that the UCT plays in \autoref{thm:main}, since its use can sometimes be avoided (most notably, in the applications we give below). 
Given $x$ and $h$ as in part~\textup{(2)} of \autoref{thm:main}, we use 
\autoref{prop:tracialCC}, which does not require the UCT, to
choose a cocycle conjugacy $(\Theta,\mathbbmss{w})\colon
(\mathcal{M}_A,\alpha)\to(\mathcal{M}_B,\beta)$ inducing $h$.
Write $q\colon (B\otimes \mathcal{Z}^{\otimes\N})_\infty \to (B\otimes \mathcal{Z}^{\otimes\N})^\infty$ for the canonical quotient map.
By \autoref{thm:realization}, which also does not require the UCT, 
there exists a unital cocycle morphism
$F\colon A\to q^{-1}(\mathcal{Q}_B)\subseteq (B\otimes \mathcal{Z}^{\otimes\N})_\infty$ realizing $x$
and satisfying $q\circ F=(\Theta|_A,\mathbbmss{w})$.
The only use of the UCT in \autoref{thm:main} is to show that
$[\Theta|_A,\mathbbmss{w}]$ depends only on $h$, regardless of the choice of $(\Theta,\mathbbmss{w})$. If the equality $(\lambda_B)_*(x)=[\Theta|_A,\mathbbmss{w}]$ holds for even one such 
choice, then the proof gives a
cocycle conjugacy without the UCT. In other words, and this is what we need 
for the following corollaries, 
if there exists a unital cocycle morphism $(A,\alpha)\to(B,\beta)$
which is a KK$^G$-equivalence and induces an affine homeomorphism of the trace spaces, then \autoref{thm:rigidity} shows, without assuming the UCT, that
$(A,\alpha)$ and $(B,\beta)$ are cocycle conjugate.

\begin{corintro}\label{cor:bernoulli-intro}
Let $G$ be a countable group with the Haagerup property, let $A$ be a simple, separable,
unital, stably finite, nuclear, $\mathcal{Z}$-stable C*-algebra, and let
$\alpha\colon G\to\Aut(A)$ be an amenable action. Then $\alpha$ is strongly outer if 
and only if
\[
(A,\alpha)\cc(A\otimes\mathcal{Z},\alpha\otimes\beta_G).
\]
\end{corintro}

Note that $\beta_G$ is not an amenable action unless $G$ is itself
amenable.
In order to prove \autoref{cor:bernoulli-intro}, we consider the (equivariant) first factor embedding $j_A\colon (A,\alpha)\to(A\otimes\mathcal{Z},\alpha\otimes\beta_G)$, regarded as a
cocycle morphism with the trivial cocycle. Then $j_A$ is a $KK^G$-equivalence 
by work of Kranz and Nishikawa (\cite[equation~(2.5) in the proof of Corollary~2.12]{KranzNishikawa}), and its induced map
on tracial state spaces is the affine homeomorphism $\tau\mapsto \tau\otimes\tau_{\mathcal{Z}}$. The result thus follows from \autoref{thm:rigidity}.

We now turn to actions on strongly self-absorbing C*-algebras, for which we know that 
uniqueness can fail
when $G$ has torsion, as Blackadar's example shows \cite{BlackadarCAR}.
For torsion-free amenable groups we obtain the remaining case of
Szab\'o's conjecture.

\begin{corintro}\label{cor:ssa-intro}
	Let $G$ be a countable torsion-free amenable group, and let $\mathcal{D}$ be a stably
	finite strongly self-absorbing C*-algebra. Then any two strongly outer
	actions of $G$ on $\mathcal{D}$ are cocycle conjugate.
\end{corintro}

Similarly to the application to Bernoulli absorption, in order to prove \autoref{cor:ssa-intro}, given strongly outer actions $\alpha$ and $\beta$, we consider the
(equivariant) first factor embedding 
\[j_{\mathcal{D}}\colon (\mathcal{D},\alpha)\to(\mathcal{D}\otimes\mathcal{D},\alpha\otimes\beta),\] regarded as a
cocycle morphism with the trivial cocycle. Then $j_\mathcal{D}$ is a (nonequivariant) $\KK$-equivalence, since it is asymptotically unitarily equivalent to an isomorphism. When $G$ is torsion-free, its only compact subgroup is the trivial one, and thus a result of Meyer and Nest 
(\cite[Theorem~8.5]{MN}) allows us to deduce that $j_\mathcal{D}$ is a $\KK^G$-equivalence. Since $\mathcal{D}$ has a unique trace, it follows from \autoref{thm:rigidity} that $\alpha$ is cocycle conjugate to $\alpha\otimes\beta$. Reversing the roles of $\alpha$ and $\beta$ gives the desired conclusion.

Before discussing the proof of our main result, we make a brief comment
about the auxiliary algebra $\mathcal{Q}_B$. Once we know that strongly
outer actions absorb the Bernoulli shift, it follows that the action on
the uniform tracial completion of $\mathcal{Q}_B$ is cocycle conjugate
to the action on $\mathcal{M}_B$. It follows that 
tracial compatibility can already be detected in $\mathcal{M}_B$. 
The more transparent formulation of tracial compatibility does not, however, lead to a simplification of the arguments even if we were to prove \autoref{cor:bernoulli-intro} before \autoref{thm:main}. (For example, the K-theory computation in \autoref{prop:QK} requires the additional copy of $\mathcal{Z}^{\otimes \N}$.)

\subsection*{Idea of the proof of \autoref{thm:main}}
The basic strategy to prove \autoref{thm:main} is inspired by 
the recent abstract approach to classification by Carri\'on, Gabe,
Schafhauser, Tikuisis and White; see \cite{CGSTW}.
For $A$ and $B$ as in \autoref{thm:main}, unital homomorphisms
$A\to B^\infty$ are classified up to unitary equivalence by their
maps on traces by \cite[Theorem~A and erratum]{CETW}. The authors 
in \cite{CGSTW} then use $K$-theoretic
data to construct and compare lifts $A\to B_\infty$.
For the tracial completions themselves,
\cite[Theorem~9.13]{CCEGSTW} shows that every affine homeomorphism
$T(B)\to T(A)$ is induced by an isomorphism $\mathcal M_A\to\mathcal M_B$.
By comparing the chosen lifts with their
reindexings, they obtain embeddings into $B$, and Elliott's
two-sided intertwining argument then gives the classification of the
C*-algebras. When implementing this strategy in the equivariant setting, 
we need to make sure that certain maps are equivariant or that certain unitaries are $G$-invariant. 
In some steps, averaging with the central amenability weights obtained in \cite{GZ} suffices, while several of the main constructions require a form of the W*-Rokhlin property in uniform
tracial sequence algebras to perform averages that (approximately) preserve products. (A ``continuous" version of the Rokhlin property, using homotopies and inspired by \cite{PhiVio_universal_2024,Gar_continuous_2022}, is crucial in \autoref{prop:canonicalclass}.)
The fact that amenable actions on classifiable C*-algebras are
equivariantly $\mathcal{Z}$-stable, as recently established in \cite[Theorem~A]{GZ}, is
crucial in the intertwining argument of \autoref{thm:rigidity}, where we use a unital embedding $\mathcal{Z}\to \big(B_\infty\cap B'\big)^{\beta_\infty}$
to lift the unitary given by tracial uniqueness from $B^\infty$
to a $G$-invariant unitary in $B_\infty$.

We give a rough sketch of our argument, dividing it into three steps that roughly parallel the steps used in the nonequivariant classification. 
For the sake of the exposition, we will assume that both $A$ and $B$ have a unique trace (which implies amenability of $G$ by \cite[Lemma~2.9]{GGKNV}). Uniqueness of the trace forces 
$h$ to be the obvious map, but does not make tracial compatibility a vacuous condition (see \autoref{prop:rotation-example}).

\vspace{.2cm}

\noindent\textbf{(1). Prove cocycle conjugacy of the tracial completions with prescribed class.}
The completions $\mathcal{M}_A$ and $\mathcal{M}_B$ are both isomorphic to $\mathcal{R}$, and strong outerness means that
the extensions of $\alpha$ and $\beta$ are outer.
Ocneanu's theorem \cite{Ocneanu} therefore gives a cocycle conjugacy
$(\Theta,\mathbbmss{w})\colon(\mathcal{M}_A,\alpha)\to
(\mathcal{M}_B,\beta)$. Set $\theta=\Theta|_A$ and regard
$(\theta,\mathbbmss{w})$ as a cocycle morphism into $\mathcal{Q}_B$
as explained above.
Using the UCT for $A$ and W*-Rokhlin projections for the finite subgroups
of $G$, we show in \autoref{prop:canonicalclass} that the class
$[\theta,\mathbbmss{w}]\in\KK^G(A,\mathcal{Q}_B)$ is independent of
the cocycle conjugacy provided by Ocneanu's theorem. 
With $\lambda_B\colon B\to\mathcal{Q}_B$ denoting the canonical map,
tracial compatibility implies that $[\theta,\mathbbmss{w}]=(\lambda_B)_*(x)$.

\vspace{.2cm}

\noindent\textbf{(2). Lift the cocycle morphism (1) with the prescribed KK$^G$-class.}
Let $j_B\colon B\to B\otimes \mathcal{Z}^{\otimes\N}$ be the first-factor embedding and let $\iota_\infty\colon B\otimes \mathcal{Z}^{\otimes\N}\to q^{-1}(\mathcal{Q}_B)\subseteq (B\otimes \mathcal{Z}^{\otimes\N})_\infty$ be the inclusion as constant sequences.
Since $q\circ\iota_\infty\circ j_B=\lambda_B$, 
the class $\kappa=\KK^G(\iota_\infty\circ j_B)(x)\in \KK^G(A,q^{-1}(\mathcal{Q}_B))$ is a lift of the class $[\theta,\mathbbmss{w}]\in \KK^G(A,\mathcal{Q}_B)$ of the cocycle morphism from the previous step.
This second step consists in realizing $\kappa$ by a cocycle morphism $F\colon (A,\alpha)\to (q^{-1}(\mathcal{Q}_B),\beta_\infty)$. 
Since $\KK^G(q)(\kappa)=[\theta,\mathbbmss{w}]$, the
six-term exact sequence in $\KK^G$-theory (as in \autoref{prop:bootstrap}) for the trace kernel extension gives
$\partial_0\big([\theta,\mathbbmss{w}]\big)=0$. We make this
calculation in a separable subextension, where
$(\theta,\mathbbmss{w})$ is represented by an equivariant homomorphism.
By naturality of the boundary map, the extension obtained by pulling
back along this homomorphism has zero class.
We then use positive contractions with orthogonal
translates obtained from the Bernoulli shift to average intertwiners and prove the absorption needed. The range result of
Gabe and Szab\'o \cite[Corollary~3.17]{GS} allows us to prescribe
the class of the lift. In this way, we obtain a unital cocycle morphism
$F$ satisfying $q\circ F=(\theta,\mathbbmss{w})$ and $[F]=\kappa$; see \autoref{thm:realization}.

\vspace{.2cm}

\noindent\textbf{(3). Turn the lift from (2) into a cocycle conjugacy.}
To obtain an embedding into $B\otimes \mathcal{Z}^{\otimes\N}$ itself, we compare $F$ with its reindexings with respect to proper maps
$r\colon\mathbb{N}\to\mathbb{N}$. Using Szab\'o's \cite[Theorem~4.6]{S26}, we show that 
$F$ is unitarily equivalent to each of its reindexings, and it thus 
follows from
\cite[Theorem~4.10]{SCat} that $F$ is unitarily equivalent, in
$(B\otimes \mathcal{Z}^{\otimes\N})_\infty$, 
to a cocycle morphism $S\colon(A,\alpha)\to(B\otimes \mathcal{Z}^{\otimes\N},\beta\otimes\beta_G^{\otimes\N})$.

In the proof of \autoref{thm:classification-restated}, we show that
$[S]$ is invertible by reindexing homotopies and using that $[S]$ and
the invertible class $\KK^G(j_B)(x)$ have the same image in
$\KK^G(A,(B\otimes\mathcal Z^{\otimes\N})_\infty)$.
The intertwining argument of \autoref{thm:rigidity} then uses relative
lifting and uniqueness to replace $S$ and $j_B$ by cocycle conjugacies,
and composing the first with the inverse of the second gives a cocycle
conjugacy from $(A,\alpha)$ to $(B,\beta)$, as desired.

\subsection*{Use of artificial intelligence}
When I began this project several months ago, I used an early model of 
ChatGPT to test variants of what is here called tracial compatibility on classes of actions
for which cocycle conjugacy was already understood, particularly certain
actions of $\Z^n$ on irrational rotation algebras. These tests helped me discard some
earlier versions of the invariant and shape the current notion. 
My discussions with ChatGPT led me to a road map for proving the 
classification theorem: as explained above, it was expected that the 
overall strategy in \cite{CGSTW} would admit an equivariant extension.
My original plan was to prove Bernoulli absorption first and then use the
resulting tensor product structure to prove the classification theorem, 
and a later model of ChatGPT suggested changes to my argument that allowed 
me to prove the classification theorem without first obtaining 
Bernoulli absorption. The last model that contributed to the mathematical
arguments beyond minor adjustments was GPT-6 Astra.

I revised and incorporated several arguments proposed by ChatGPT (and dismissed many which were wrong), and also used it to look for gaps in proofs and to locate references. I take 
full responsibility for the exposition, mathematical content, references, and
the final text.

\section{Sequence algebras and KK$^G$-theory}\label{sec:prelim}

In this section, we recall the definitions of uniform tracial completions,
cocycle morphisms, Cuntz pairs, and twisted extensions. We also formalize
our use of KK$^G$-theory with nonseparable coefficients, and we fix the notation we will use.

\subsection{Uniform tracial completions and sequence algebras}\label{Subs:TrCompl}

Let $A$ be a unital C*-algebra with $T(A)\ne\emptyset$. Following
\cite[Definition 3.19]{CCEGSTW}, we define the \emph{uniform tracial seminorm} by
\[
\|a\|_{2,u}=\sup_{\tau\in T(A)}\tau(a^*a)^{\tfrac12}
\]
for all $a\in A$. The \emph{uniform tracial completion} $\mathcal M_A$ of $A$ is the quotient of the algebra of norm-bounded
$\|\cdot\|_{2,u}$-Cauchy sequences in $A$ by the ideal of $\|\cdot\|_{2,u}$-null sequences.
Every trace on $A$ extends uniquely to $\mathcal M_A$ by uniform $2$-norm continuity on bounded sets, and
we will identify each such trace with its extension throughout. 

\begin{df}\label{def:sequences}
Let $A$ be a unital C*-algebra. We define the \emph{sequence algebra} of $A$
by $A_\infty=\ell^\infty(\N,A)/c_0(\N,A)$. If $T(A)\ne\emptyset$, we define
the \emph{uniform tracial sequence algebra} $A^\infty$ of $A$ by
\[
A^\infty=\ell^\infty(\N,A)\big/
\big\{(a_n)_{n\in\N}\colon\lim_{n\to\infty}\|a_n\|_{2,u}=0\big\}.
\]
We denote by $q_{A_\infty}\colon A_\infty\to A^\infty$ the quotient map and refer to
its kernel $J_A$ as the \emph{trace kernel ideal} of $A$. For a group $G$
and an action $\alpha\colon G\to\Aut(A)$, we denote the induced actions on
$A_\infty$ and $A^\infty$ by $\alpha_\infty$ and $\alpha^\infty$, respectively.
\end{df}

We denote the inclusion as constant sequences by $\iota_\infty\colon A\to A_\infty$, and when $T(A)\ne\emptyset$, we write $\iota^\infty=q_{A_\infty}\circ\iota_\infty\colon A\to A^\infty$.
We identify $A$ with its image in $A_\infty$ and, when the traces on $A$
separate positive elements, also in $A^\infty$. Given a free
ultrafilter $\omega$ on $\N$ and a sequence $(\tau_n)_{n\in\N}$ in $T(A)$,
we define a trace $\tau$ on $A^\infty$ by
\[
\tau([(a_n)_{n\in\N}])=\lim_{n\to\omega}\tau_n(a_n)
\]
for every bounded sequence $(a_n)_{n\in\N}$ in $A$. We call $\tau$ a
\emph{limit trace} and denote by $T_\infty(A)$ the set of all limit traces on $A^\infty$,
allowing $\omega$ to vary. We canonically regard limit traces as traces on $A_\infty$
by composing them with $q_{A_\infty}$.

Similarly, for a fixed free ultrafilter $\omega$ on $\N$, we define the
\emph{uniform tracial ultrapower} $A^\omega$ by using the limit along $\omega$
in the definition of $A^\infty$. We write $A_\omega$ for the \emph{norm ultrapower},
which is the quotient of $\ell^\infty(\N,A)$ by
\[
c_\omega(\N,A)=\big\{(a_n)_{n\in\N}\in\ell^\infty(\N,A)\colon
\lim_{n\to\omega}\|a_n\|=0\big\}.
\]
We denote the quotient map by $q_{A_\omega}\colon A_\omega\to A^\omega$ and the
inclusion as constant sequences by $\iota_\omega\colon A\to A_\omega$, and set
$\iota^\omega=q_{A_\omega}\circ\iota_\omega\colon A\to A^\omega$.
(If necessary, we will distinguish the maps
by including the algebra in the subscript, as in $\iota_{\infty,A}$ and $\iota^\infty_A$.)
We write $T_\omega(A)$ for the set of limit traces associated with $\omega$,
and use $q_{A_\omega}$ to regard them as traces on either algebra. For an action $\alpha$ of a group $G$ on $A$, we denote
the induced actions on $A_\omega$ and $A^\omega$ by $\alpha_\omega$ and
$\alpha^\omega$, respectively. Similarly, for a finite von Neumann algebra $\mathcal N$
with a faithful normal tracial state, we write $\mathcal N^\omega$ for its tracial
ultrapower. Since the $2$-norm associated with any faithful normal tracial state on
$\mathcal N$ induces the strong$^*$ operator topology on norm-bounded
subsets of $\mathcal N$ (see \cite[p.~1392, before Definition~1.7]{SWGamma}),
any two such traces determine the same ideal in $\ell^\infty(\mathcal N)$
and hence the same tracial ultrapower.

\begin{rem}\label{rem:tracial-completions}
Let $A$ be a unital C*-algebra with traces. By \cite[Proposition 5.6]{CCEGSTW} applied to $(A,T(A))$, it follows that $A^\infty$ is canonically isomorphic to the uniform tracial sequence algebra of $(\mathcal M_A,T(A))$. Under this identification, the map $\iota^\infty\colon A\to A^\infty$ extends to an embedding $\mathcal M_A\to A^\infty$, which we also denote by $\iota^\infty$.

If $A$ is exact and $\mathcal Z$-stable, then the convex hull of $T_\infty(A)$ is weak-$*$ dense in $T(A_\infty)$ by \cite[Proposition 4.16]{CGSTW}. Since all limit traces vanish on $J_A$, every trace on $A_\infty$ factors through $q_{A_\infty}$. Thus the convex hull of $T_\infty(A)$ is weak-$*$ dense in $T(A^\infty)$, and $q_{A_\infty}$ identifies the uniform tracial completion of $A_\infty$ with $A^\infty$.
For a unital $\mathcal Z$-stable C*-algebra $A$ with traces, every trace on $\mathcal M_A$
is the extension of a trace on $A$ by \cite[Theorem A]{EvingtonTraces}.
\end{rem}

We will generally use calligraphic letters to denote tracial completions, von Neumann algebras, and closely related objects.

\begin{nota}
	A map $r\colon\N\to\N$ is said to be \emph{proper} if
	$\lim_{n\to\infty}r(n)=\infty$. If $r$ is proper, then $r$ induces a
	homomorphism $r^*\colon A_\infty\to A_\infty$ given by
	$r^*([(a_n)_{n\in\N}])=[(a_{r(n)})_{n\in\N}]$ for every bounded sequence
	$(a_n)_{n\in\N}$ in $A$. We use the same notation for the induced
	homomorphism on $A^\infty$. Since reindexing fixes constant sequences in
	$\mathcal M_A$, we have $r^*(a)=a$ for all $a\in \mathcal M_A$. Note that $r$ does not in general induce a map $A_\omega\to A^\omega$ for a free ultrafilter $\omega$.
\end{nota}

Let $G$ be a countable group, let $A$ be a C*-algebra, and let
$\alpha\colon G\to\Aut(A)$ be an action. Following \cite[Definition 4.1]{SzaboSSII},
a $G$-invariant ideal $J\subseteq A$ is said to be a \emph{$G$-$\sigma$-ideal}
if for every separable $G$-invariant subalgebra $S\subseteq A$ there is a positive
contraction $e\in(J\cap S')^\alpha$ such that $ex=x$ for all $x\in J\cap S$.

Recall (see \cite{WZ}) that a completely positive map $\psi\colon A\to B$ between C*-algebras
is said to have \emph{order zero} if for all $a_1,a_2\in A_+$ with
$a_1a_2=0$ we have $\psi(a_1)\psi(a_2)=0$. We will use the following
standard facts about trace kernel ideals to lift equivariant 
homomorphisms into the relative commutant
of a prescribed separable subset $D\subseteq A_\omega$. We assume that $D$ is
selfadjoint so that $A_\omega\cap D'$ is closed under adjoints and is hence a C*-algebra.

\begin{prop}\label{prop:prelim-sigmaideal}
Let $G$ be a countable group, let $A$ be a unital C*-algebra with
traces, and let $\alpha\colon G\to\Aut(A)$ be an action. Let $\omega$ be either $\infty$ or a free ultrafilter on $\N$, and set $J_\omega=\ker(q_{A_\omega})$. Let $D\subseteq A_\omega$ be a separable
selfadjoint $G$-invariant subset. Then the following hold.
\begin{enumerate}
\item The restriction $q_{A_\omega}\colon A_\omega\cap D'\to A^\omega\cap q_{A_\omega}(D)'$
is surjective, and its kernel $J_\omega\cap D'$ is a $G$-$\sigma$-ideal in $A_\omega\cap D'$. In particular, $J_\omega$ is a $G$-$\sigma$-ideal in $A_\omega$, and if $D$ is a subalgebra, then there is a positive contraction $e\in(J_\omega\cap D')^{\alpha_\omega}$ with $ex=x$ for all $x\in J_\omega\cap D$.
\item Let $C\subseteq A^\omega\cap q_{A_\omega}(D)'$ be a separable $G$-invariant
subalgebra. Then there is an equivariant completely positive contractive
map of order zero $\psi\colon C\to A_\omega\cap D'$ such that $q_{A_\omega}(\psi(c))=c$
for all $c\in C$.
\end{enumerate}
In particular, let $B$ be a unital C*-algebra with an action of $G$, and let $\rho\colon B\to A^\omega\cap q_{A_\omega}(D)'$ be a unital equivariant homomorphism with separable image. Then there is an equivariant completely positive contractive order zero map
$\varphi\colon B\to A_\omega\cap D'$ satisfying
\[
q_{A_\omega}\circ\varphi=\rho
\quad\text{and}\quad
1-\varphi(1_B)\in J_\omega\cap D'.
\]
\end{prop}
\begin{proof}
For a free ultrafilter $\omega$, the proof of
\cite[Proposition~1.8]{SzaboElementary}, using the uniform $2$-seminorm,
shows that $J_\omega$ is a $G$-$\sigma$-ideal in $A_\omega$. For
$\omega=\infty$, the same argument applies, as in the proof of \cite[Example~4.3]{SzaboSSII}. 
Part~(i) of \cite[Proposition~4.5]{SzaboSSII}, applied to
$J_\omega\subseteq A_\omega$ gives the surjection in (1),
and shows that its kernel $J_\omega\cap D'$ is a $G$-$\sigma$-ideal.
Applying part~(ii) to this surjection gives (2). The last assertion is immediate.
\end{proof}

The following lemma computes the trace of a product when one factor belongs to a subalgebra with unique trace and the other commutes with this subalgebra. 

\begin{lma}\label{lem:commuting-traces}
Let $A$ and $D$ be unital C*-algebras, let $\rho\colon D\to A$ be a unital
homomorphism, let $\tau\in T(A)$, and set $\sigma_\tau=\tau\circ\rho$. If $\sigma_\tau$
is extremal in $T(D)$, then
\begin{equation}\label{eq:commuting-traces}
\tau(\rho(d)a)=\sigma_\tau(d)\tau(a)
\end{equation}
for all $d\in D$ and all $a\in A\cap\rho(D)'$. In particular, if $D$ has a
unique tracial state $\tau_D$, then $\tau(\rho(d)a)=\tau_D(d)\tau(a)$ for
all $d\in D$, all $a\in A\cap\rho(D)'$, and all $\tau\in T(A)$.
\end{lma}
\begin{proof}
    For a positive contraction $a\in A\cap\rho(D)'$, define a functional
    $\sigma_{\tau,a}\colon D\to\C$ by $\sigma_{\tau,a}(d)=\tau(\rho(d)a)$ for all $d\in D$.
    Since $a$ commutes with $\rho(D)$, the product $\rho(d)a$ is positive for
    all $d\in D_+$, and using that $\tau$ is a trace, we have
    \[
    \sigma_{\tau,a}(de)=\tau(\rho(d)\rho(e)a)=\tau(\rho(e)a\rho(d))
    =\tau(\rho(ed)a)=\sigma_{\tau,a}(ed)
    \]
    for all $d,e\in D$. Thus $\sigma_{\tau,a}$ is a positive tracial functional of norm
    $\sigma_{\tau,a}(1_D)=\tau(a)$. Since $\sigma_\tau=\sigma_{\tau,a}+\sigma_{\tau,1_A-a}$, if $0<\tau(a)<1$ then
    \[
    \sigma_\tau=\sigma_{\tau,a}+\sigma_{\tau,1_A-a}
    =\sigma_{\tau,a}(1_D)\frac{\sigma_{\tau,a}}{\sigma_{\tau,a}(1_D)}
    +\sigma_{\tau,1_A-a}(1_D)\frac{\sigma_{\tau,1_A-a}}{\sigma_{\tau,1_A-a}(1_D)}.
    \]
    Extremality of $\sigma_\tau$ then gives $\sigma_{\tau,a}=\tau(a)\sigma_\tau$. The same identity (trivially) holds when $\tau(a)=0$ or $\tau(a)=1$, giving \eqref{eq:commuting-traces}.
\end{proof}

\subsection{Cocycle representations}

For a C*-algebra $I$, we denote by $\M(I)$ its multiplier algebra, by
$\Ca(I)=\M(I)/I$ its corona algebra, and by $\pi_I\colon\M(I)\to\Ca(I)$ the
quotient map. If $\gamma\colon G\to\Aut(I)$ is an action, we also write 
$\gamma$ for the induced actions on $\M(I)$ and $\Ca(I)$. We write $\U(1+I)$ for
the group of unitaries $u\in\M(I)$ satisfying $u-1_{\M(I)}\in I$.

\begin{df}\label{def:strong-stability}
Let $G$ be a discrete group, let $I$ be a C*-algebra, and let
$\gamma\colon G\to\Aut(I)$ be an action. We say that $\gamma$ is \emph{strongly stable}
if there are isometries $s_n\in\M(I)^\gamma$, for all $n\in\N$, with mutually orthogonal ranges satisfying $\sum_{n\in\N}s_ns_n^*=1$ in the strict topology.
\end{df}

We will need the following (probably well-known) characterizations of strong stability. We endow $\ell^2(I)$ with the coordinatewise $G$-action.

\begin{prop}\label{prop:strong-stability}
Let $G$ be a discrete group, let $I$ be a C*-algebra, and let
$\gamma\colon G\to\Aut(I)$ be an action. Then the following are equivalent.
\begin{enumerate}
\item The action $\gamma$ is strongly stable.
\item There is a conjugacy $(I,\gamma)\cong(I\otimes\K,\gamma\otimes\id_{\K})$.
\item There is an equivariant unitary of Hilbert $I$-modules $\ell^2(I)\to I$.
\end{enumerate}
\end{prop}
 
\begin{proof}
    The equivalence of (1) and (2) is \cite[Remark 1.4]{GS}. We show that (1) implies (3). Given isometries $(s_n)_{n\in\N}$ as in
    \autoref{def:strong-stability}, the map $U\colon\ell^2(I)\to I$ given by
    $U((a_n)_{n\in\N})=\sum_{n\in\N}s_na_n$ is an equivariant unitary,
    with the series converging in norm. To see that (3) implies (1), let
    $U\colon\ell^2(I)\to I$ be an equivariant unitary, and let
    $v_n\colon I\to\ell^2(I)$ be the coordinate inclusions for $n\in\N$. Then the isometries $s_n=U\circ v_n\in\M(I)^\gamma$ have orthogonal ranges
    and satisfy $\sum_{n\in\N}s_ns_n^*=1$ strictly, as desired.
\end{proof}

We recall the following terminology from \cite[Definitions 1.10 and 2.8]{SCat} and
part~(i) of \cite[Definition 1.2]{GS}.
\begin{df}\label{def:cocycle-morphism}
Let $G$ be a discrete group, let $A$ be a C*-algebra, let $B$ be a unital C*-algebra, and let
$\alpha\colon G\to\Aut(A)$ and $\beta\colon G\to\Aut(B)$ be actions. A \emph{$\beta$-cocycle} is a map $\mathbbmss{u}\colon G\to\U(B)$ satisfying $\mathbbmss{u}_{gh}=\mathbbmss{u}_g\beta_g(\mathbbmss{u}_h)$ for all $g,h\in G$. A \emph{cocycle morphism}
$(\varphi,\mathbbmss{u})\colon(A,\alpha)\to(B,\beta)$ consists of a homomorphism
$\varphi\colon A\to B$ and a $\beta$-cocycle $\mathbbmss{u}$ satisfying
\[
\varphi(\alpha_g(a))=\mathbbmss{u}_g\beta_g(\varphi(a))\mathbbmss{u}_g^*
\]
for all $g\in G$ and all $a\in A$. We say that $(\varphi,\mathbbmss{u})$ is a \emph{cocycle embedding} if $\varphi$ is injective, and that it is \emph{unital} if $A$ and $\varphi$ are unital. The $G$-algebras $(A,\alpha)$ and $(B,\beta)$ are said to be
\emph{cocycle conjugate}, written $(A,\alpha)\cc(B,\beta)$, if there is a cocycle morphism $(\varphi,\mathbbmss{u})\colon(A,\alpha)\to(B,\beta)$ for which $\varphi$ is an isomorphism. For $w\in\U(B)$, the \emph{conjugation} of $(\varphi,\mathbbmss{u})$ by $w$ is the cocycle morphism
\[
\Ad(w)\cdot(\varphi,\mathbbmss{u})
=\bigl(\Ad(w)\circ\varphi,(w\mathbbmss{u}_g\beta_g(w^*))_{g\in G}\bigr).
\]
Two cocycle morphisms $(\varphi,\mathbbmss{u}),(\psi,\mathbbmss{v})\colon(A,\alpha)\to(B,\beta)$ are said to be
\begin{enumerate}[label=\textup{(\alph*)}]
\item \emph{unitarily equivalent}, written $(\varphi,\mathbbmss{u})\sim_{\mathrm{u}}(\psi,\mathbbmss{v})$, if there is $w\in\U(B)$ such that $\Ad(w)\cdot(\varphi,\mathbbmss{u})=(\psi,\mathbbmss{v})$.
\item \emph{approximately unitarily equivalent}, written $(\varphi,\mathbbmss{u})\approx_{\mathrm{u}}(\psi,\mathbbmss{v})$, if there is a sequence
$(w_n)_{n\in\N}$ of unitaries in $B$ such that
\[
\lim_{n\to\infty}\|w_n\varphi(a)w_n^*-\psi(a)\|=0
\quad\text{and}\quad
\lim_{n\to\infty}\|w_n\mathbbmss{u}_g\beta_g(w_n^*)-\mathbbmss{v}_g\|=0
\]
for all $a\in A$ and all $g\in G$.
\end{enumerate}
\end{df}

Whenever we do not need to specify the homomorphism or the cocycle in a cocycle representation, we may use the symbols $S$ or $T$ instead of the more explicit $(\varphi,\mathbbmss{u})$ or $(\psi,\mathbbmss{v})$.

Cocycle morphisms into multiplier algebras will play a special role in our
work, among other things because they admit (finite and infinite) sums.
We recall the terminology from \cite{GS}.

\begin{df}\label{def:cocycle-representation}
Let $G$ be a discrete group and let $(A,\alpha)$ and $(I,\gamma)$ be $G$-C*-algebras.
A cocycle morphism $(\varphi,\mathbbmss{u})\colon(A,\alpha)\to(\M(I),\gamma)$ is called a
\emph{cocycle representation} of $(A,\alpha)$ on $(I,\gamma)$. When $A$ and $\varphi$ are unital, we call $(\varphi,\mathbbmss{u})$ a \emph{unital cocycle representation}. The \emph{corona image} of $(\varphi,\mathbbmss{u})$ is the cocycle morphism
$(\pi_I)_*(\varphi,\mathbbmss{u})\colon(A,\alpha)\to(\Ca(I),\gamma)$ given by
$(\pi_I)_*(\varphi,\mathbbmss{u})=(\pi_I\circ\varphi,\pi_I\circ\mathbbmss{u})$.

Let $(\varphi,\mathbbmss{u}),(\psi,\mathbbmss{v})\colon(A,\alpha)\to(\M(I),\gamma)$ be cocycle
representations.
If $\gamma$ is strongly stable, a choice of orthogonal $G$-invariant isometries
$s_1,s_2\in\M(I)^\gamma$ with $s_1s_1^*+s_2s_2^*=1$ defines their \emph{Cuntz sum}
$(\varphi\oplus\psi,\mathbbmss{u}\oplus\mathbbmss{v})\colon(A,\alpha)\to(\M(I),\gamma)$ by
\[
(\varphi\oplus\psi)(a)
=s_1\varphi(a)s_1^*+s_2\psi(a)s_2^*
\quad\text{and}\quad
(\mathbbmss{u}\oplus \mathbbmss{v})_g=s_1\mathbbmss{u}_gs_1^*+s_2\mathbbmss{v}_gs_2^*
\]
for all $a\in A$ and all $g\in G$. If $s_n\in \M(I)^\gamma$, for $n\in\N$, are isometries as in \autoref{def:strong-stability}, define the
\emph{infinite repeat} $(\varphi^\infty,\mathbbmss{u}^\infty)$ by
\[
\varphi^\infty(a)=\sum_{n\in\N}s_n\varphi(a)s_n^*
\quad\text{and}\quad
\mathbbmss{u}_g^\infty=\sum_{n\in\N}s_n\mathbbmss{u}_gs_n^*
\]
for all $a\in A$ and all $g\in G$, with both sums converging strictly.
\end{df}

Cuntz sums and infinite repeats are independent of the isometries up to
conjugation by a $G$-invariant unitary, as explained in \cite[Definition 1.6]{GS}.
We use the following conventions from \cite[Definitions 3.1, 3.13, and 4.1]{GS}.

\begin{df}\label{def:absorption-prelim}
Let $G$ be a discrete group, let $A$ and $I$ be C*-algebras, and let $\alpha\colon G\to\Aut(A)$ and $\gamma\colon G\to\Aut(I)$ be actions. Two cocycle representations
$(\varphi,\mathbbmss{u}),(\psi,\mathbbmss{v})\colon(A,\alpha)\to(\M(I),\gamma)$ are said to be
\emph{asymptotically
unitarily equivalent}, written $(\varphi,\mathbbmss{u})\sim_{\mathrm{asymp}}(\psi,\mathbbmss{v})$,
if there is a norm-continuous path $w\colon[0,\infty)\to\U(\M(I))$ with the following properties:
\begin{enumerate}
\item For all $a\in A$ and $t\geq0$, we have
\[
\psi(a)-w_t\varphi(a)w_t^*\in I
\quad\text{and}\quad \displaystyle\lim_{t\to\infty}\|\psi(a)-w_t\varphi(a)w_t^*\|=0.
\]
\item For all $g\in G$ and $t\geq0$, we have
\[
\mathbbmss{v}_g-w_t\mathbbmss{u}_g\gamma_g(w_t^*)\in I
\quad\text{and}\quad \displaystyle\lim_{t\to\infty}\|\mathbbmss{v}_g-w_t\mathbbmss{u}_g\gamma_g(w_t^*)\|=0.
\]
\end{enumerate}
When $\gamma$ is strongly stable, a cocycle representation $(\varphi,\mathbbmss{u})$ is said to be \emph{absorbing}
if for every cocycle representation $(\psi,\mathbbmss{v})\colon(A,\alpha)\to(\M(I),\gamma)$ we have
$(\varphi,\mathbbmss{u})\oplus(\psi,\mathbbmss{v})\sim_{\mathrm{asymp}}(\varphi,\mathbbmss{u})$.
\end{df}

\subsection{Equivariant KK-theory and Cuntz pairs}

For a countable group $G$ and separable $G$-C*-algebras $A$ and $B$, we write $\KK_j^G(A,B)$ for the equivariant KK-group for $j=0,1$, usually omitting
the subscript when $j=0$. For an equivariant homomorphism $\varphi\colon(A,\alpha)\to(B,\beta)$ and a
$G$-C*-algebra $C$, we denote precomposition with $\varphi$ by
$\KK^G(\varphi)\colon\KK_j^G(B,C)\to\KK_j^G(A,C)$, for $j=0,1$.
Equip $\C$ with the trivial action and consider the localizing subcategory of $\KK^G$ generated
by the algebras $\operatorname{Ind}_H^G C$, with $H\leq G$ finite and $C$ a separable
$H$-C*-algebra. Following \cite[Definition~4.5]{MN}, a \emph{Dirac morphism} for $G$ is a class
$d\in\KK^G(P,\C)$ such that $P$ belongs to this subcategory and the restriction of $d$ to every
finite subgroup $H\leq G$ is invertible in $\KK^H(P,\C)$.
By the theorem of Higson and Kasparov in \cite{HigsonKasparov}, every countable group with the Haagerup property has an invertible Dirac morphism, and thus restriction to finite subgroups detects zero objects in equivariant KK-theory by \cite[Theorem~4.7]{MN}. Applying this also to mapping cones gives the following lemma.

\begin{lma}\label{lem:prelim-detection}
Let $G$ be a countable torsion-free group with the Haagerup property, and let $(A,\alpha)$ be a separable $G$-C*-algebra. 
\begin{enumerate}
	\item If $\KK(A,A)=0$, then
	$\KK^G(A,A)=0$. 
	\item Let $(B,\beta)$ be a separable $G$-C*-algebra and let
	$f\colon(A,\alpha)\to(B,\beta)$ be an equivariant homomorphism.
	If $f$ is a nonequivariant $KK$-equivalence, then $f$ is a $KK^G$-equivalence.
\end{enumerate} 
\end{lma}

We will compare lifts using equivariant Cuntz pairs (see
\cite[Definitions 1.2 and 1.11]{GS}), which record both the homomorphism and the cocycle.

\begin{df}\label{def:prelim-cuntz}
Let $G$ be a countable group, let $A$ and $I$ be separable C*-algebras, and let
$\alpha\colon G\to\Aut(A)$ and $\gamma\colon G\to\Aut(I)$ be actions, with $\gamma$ strongly
stable. A pair $\big((\varphi,\mathbbmss{u}),(\psi,\mathbbmss{v})\big)$ of cocycle representations
$(\varphi,\mathbbmss{u}),(\psi,\mathbbmss{v})\colon(A,\alpha)\to(\M(I),\gamma)$ is said to form
an \emph{equivariant Cuntz pair} if
\[
\varphi(a)-\psi(a)\in I
\quad\text{and}\quad
\mathbbmss{u}_g-\mathbbmss{v}_g\in I
\]
for all $a\in A$ and all $g\in G$. We denote by $\Pcal^G(A,I)$ the group of homotopy classes of
all such pairs, using the homotopies and Cuntz addition of \cite[Section 1]{GS}. Moreover, a Cuntz pair
$\big((\varphi,\mathbbmss{u}),(\psi,\mathbbmss{v})\big)$ as above is said to be
\begin{enumerate}\item[(i)] \emph{anchored}, if
its cocycle pair $(\mathbbmss{u},\mathbbmss{v})$ is homotopic to $(\mathbbm{1},\mathbbm{1})$; 
\item[(ii)] \emph{pure}, if $\varphi=\psi=0$.
\end{enumerate}
We denote by $H_\gamma$
the subgroup of $\Pcal^G(A,I)$ represented by the pure cocycle pairs
\end{df}

The following is an immediate consequence of \cite[Proposition 1.12]{GS} and
naturality of the Cuntz picture.

\begin{prop}\label{prop:prelim-cuntz}
Let $G$ be a countable group, let $A$ and $I$ be separable C*-algebras, and let
$\alpha\colon G\to\Aut(A)$ and $\gamma\colon G\to\Aut(I)$ be actions, with $\gamma$ strongly
stable. Then there is a natural isomorphism of abelian groups
\begin{equation}\label{eq:Pdecomp}
\Pcal^G(A,I)\cong\KK^G(A,I)\oplus H_\gamma.
\end{equation}
For a separable C*-algebra $A_0$ with an action $\alpha_0\colon G\to\Aut(A_0)$ and an equivariant
homomorphism $f\colon A_0\to A$, precomposition induces a group homomorphism
$\Pcal^G(f)\colon\Pcal^G(A,I)\to\Pcal^G(A_0,I)$, which, under the identification in \eqref{eq:Pdecomp} satisfies
$\Pcal^G(f)(x,h)=(\KK^G(f)(x),h)$ for all $x\in\KK^G(A,I)$ and all $h\in H_\gamma$.
\end{prop}

We will use the following range and uniqueness for equivariant Cuntz pairs.

\begin{prop}\label{prop:range-uniqueness}
Let $G$ be a countable group, let $A$ and $I$ be separable C*-algebras, and let
$\alpha\colon G\to\Aut(A)$ and $\gamma\colon G\to\Aut(I)$ be actions, with $\gamma$ strongly
stable. Then the following hold.
\begin{enumerate}
\item If $S\colon(A,\alpha)\to(\M(I),\gamma)$ is an absorbing cocycle representation and
$y\in\Pcal^G(A,I)$, then there is an absorbing cocycle representation
$T\colon(A,\alpha)\to(\M(I),\gamma)$ such that $[T,S]=y$.
If $y$ belongs to the summand $\KK^G(A,I)$, then $T$ can be chosen so that
$(T,S)$ is anchored.
\item For absorbing cocycle representations
$(\varphi,\mathbbmss{u}),(\psi,\mathbbmss{v})\colon(A,\alpha)\to(\M(I),\gamma)$,
if the associated pair is anchored and has trivial component in $\KK^G(A,I)$, then there is a norm-continuous path
$w\colon[0,\infty)\to\U(1+I)$ with $w_0=1$ and
\[
\lim_{t\to\infty}\|w_t\varphi(a)w_t^*-\psi(a)\|=0
\quad\text{and}\quad
\lim_{t\to\infty}\|w_t\mathbbmss{u}_g\gamma_g(w_t^*)-\mathbbmss{v}_g\|=0
\]
for all $a\in A$ and all $g\in G$.
\end{enumerate}
\end{prop}
\begin{proof}
    Part (1) is \cite[Corollary 3.17]{GS}. For (2), apply
    \cite[Theorem 4.6]{S26} to the set of all cocycle representations:
   by part~(1) of \cite[Example 3.7]{S26}, the corresponding relative group is
    $\KK^G(A,I)$, and the hypotheses on the pair give precisely the
    conditions of that theorem.
\end{proof}

\subsection{Twisted extensions}

A homomorphism into a corona algebra need not lift to a homomorphism into the multiplier algebra,
and extension theory measures the obstruction to a
homomorphic lift by a
KK-class. In the equivariant setting, we need to record both the homomorphism into the corona algebra and
a cocycle in the multiplier algebra, and the following definition makes this precise.

\begin{df}\label{def:prelim-extension}
Let $G$ be a discrete group, let $A$ and $I$ be C*-algebras, and let
$\alpha\colon G\to\Aut(A)$ and $\gamma\colon G\to\Aut(I)$ be actions. Let $\varphi\colon A\to\Ca(I)$ be a homomorphism, and let $\mathbbmss{u}\colon G\to\U(\M(I))$
be a $\gamma$-cocycle. The pair $(\varphi,\mathbbmss{u})$ is said to be a \emph{twisted
extension} of $A$ by $I$ if
$(\varphi,\pi_I\circ\mathbbmss{u})\colon(A,\alpha)\to(\Ca(I),\gamma)$ is a cocycle morphism.
The twisted extension $(\varphi,\mathbbmss{u})$ is said to be \emph{split}\footnote{Thomsen uses the term \emph{degenerate} twisted extension instead of \emph{split}.} if there is a homomorphism
$\widetilde{\varphi}\colon A\to\M(I)$ with $\varphi=\pi_I\circ\widetilde{\varphi}$ and such that
$(\widetilde{\varphi},\mathbbmss{u})$ is a cocycle representation.
\end{df}

Two twisted extensions $(\varphi,\mathbbmss{u})$ and $(\psi,\mathbbmss{v})$
are said to be \emph{strongly unitarily equivalent}, written
$(\varphi,\mathbbmss{u})\sim_{\mathrm{su}}(\psi,\mathbbmss{v})$, if there
is a unitary $w\in\M(I)$ satisfying
\[
\Ad(\pi_I(w))\cdot(\varphi,\pi_I\circ\mathbbmss{u})
=(\psi,\pi_I\circ\mathbbmss{v}).
\]
Suppose now that $G$ is countable, that $A$ and $I$ are separable, and that $\gamma$ is strongly stable.
Following \cite{Thomsen}, we say that two twisted extensions
$(\varphi,\mathbbmss{u})$ and $(\psi,\mathbbmss{v})$ are \emph{equivalent}
if there are split twisted extensions $(\theta_0,\mathbbmss{w}_0)$ and
$(\theta_1,\mathbbmss{w}_1)$ such that
\[
(\varphi,\mathbbmss{u})\oplus(\theta_0,\mathbbmss{w}_0)
\sim_{\mathrm{su}}(\psi,\mathbbmss{v})\oplus(\theta_1,\mathbbmss{w}_1).
\]
As shown in \cite[Section~5]{Thomsen}, the set of equivalence classes of twisted extensions of $A$ by $I$ is an abelian semigroup under Cuntz addition,
with zero element given by the class of the split extensions. We denote by
$\Ext^{G,\mathrm{t}}(A,I)$ the group of invertible elements of this semigroup.
The following is \cite[Theorem 5.3 and Corollary 5.4]{Thomsen}.

\begin{thm}\label{prop:prelim-thomsen}
Let $G$ be a countable group, let $A$ and $I$ be separable C*-algebras, and let
$\alpha\colon G\to\Aut(A)$ and $\gamma\colon G\to\Aut(I)$ be actions, with $\gamma$ strongly
stable. Then there is a natural isomorphism
$\Ext^{G,\mathrm{t}}(A,I)\cong\KK_1^G(A,I)$.
\end{thm}

\begin{cor}\label{cor:absorbing-extension-lift}
Let $G$ be a countable group, let $A$ and $I$ be separable C*-algebras, and let
$\alpha\colon G\to\Aut(A)$ and $\gamma\colon G\to\Aut(I)$ be actions, with $\gamma$ strongly
stable. Let $\rho\colon(A,\alpha)\to(\Ca(I),\gamma)$ be an equivariant homomorphism
such that $[(\rho,\mathbbm{1})]=0$ in $\Ext^{G,\mathrm{t}}(A,I)$. Suppose that for every cocycle
representation $S\colon (A,\alpha)\to (M(I),\gamma)$ there is a unitary $u\in\M(I)$ such that
\begin{equation}\label{eq:absorb-split-summand}
\Ad(\pi_I(u))\cdot\big((\rho,\mathbbm{1})\oplus(\pi_I)_*(S)\big)=(\rho,\mathbbm{1}).
\end{equation}
Then there is a cocycle representation $(\Phi,\mathbbmss{w})\colon (A,\alpha)\to (M(I),\gamma)$ lifting $(\rho,\mathbbm{1})$.
\end{cor}
\begin{proof}
    Since $(\rho,\mathbbm{1})$ represents the zero element in $\Ext^{G,\mathrm{t}}(A,I)$, the definition of the operation on this semigroup allows us to choose
    cocycle representations $T_0,T_1$ and a unitary $v\in\M(I)$ such that
    $\Ad(\pi_I(v))\cdot((\rho,\mathbbm{1})\oplus(\pi_I)_*(T_0))=(\pi_I)_*(T_1)$.
    Choose $u\in\U(\M(I))$ satisfying \eqref{eq:absorb-split-summand} for $T_0$,
    and set $(\Phi,\mathbbmss{w})=\Ad(uv^*)\cdot T_1$. Then
    \[
    (\pi_I)_*(\Phi,\mathbbmss{w})
    =\Ad(\pi_I(u))\cdot\big((\rho,\mathbbm{1})\oplus(\pi_I)_*(T_0)\big)
    \overset{\eqref{eq:absorb-split-summand}}{=}(\rho,\mathbbm{1}).\qedhere
    \]
\end{proof}

\subsection{Nonseparable coefficients}

We will use equivariant KK-theory with the second coordinate sometimes being either a trace kernel ideal or a sequence algebra, which are not separable. We briefly explain how this extension of
(equivariant) $KK$-theory is defined and some of its basic properties, and refer
the reader to \cite{CGSTW} for more material (in the nonequivariant setting).
Let $G$ be a countable group, let $A$ be a separable
$G$-C*-algebra, and let $B$ be a possibly nonseparable $G$-C*-algebra. We define
$\KK^G(A,B)$ as the direct limit of $\KK^G(A,B_0)$ over the separable
$G$-invariant subalgebras $B_0\subseteq B$, using the natural equivariant version of
\cite[Definition 5.4]{CGSTW}.

The following proposition records the exactness and invariance properties needed later, and it is the way in which the UCT will enter our arguments.

\begin{prop}\label{prop:bootstrap}
Let $G$ be a countable group with the Haagerup property, and let $A$ be a separable nuclear $G$-C*-algebra. Then the following hold.
\begin{enumerate}
\item Suppose that $G$ is torsion-free and that $A$ satisfies the UCT. Let $B_0$ and $B_1$ be $G$-C*-algebras, and let
$f\colon B_0\to B_1$ be an equivariant homomorphism. If $f$ induces an isomorphism
on $K$-theory, then
\[
f_*\colon\KK_j^G(A,B_0)\to\KK_j^G(A,B_1)
\]
is an isomorphism for $j=0,1$.
\item If $0\to I\to B\to C\to0$ is an equivariant extension, then there is
a six-term exact sequence
\[
\begin{tikzcd}[column sep=large]
	\KK^G(A,I) \arrow[r] &
	\KK^G(A,B) \arrow[r] &
	\KK^G(A,C) \arrow[d, "\partial_0"] \\
	\KK_1^G(A,C) \arrow[u, "\partial_1"] &
	\KK_1^G(A,B) \arrow[l] &
	\KK_1^G(A,I) \arrow[l].
\end{tikzcd}
\]
\end{enumerate}
\end{prop}
 
\begin{proof}
    Note that it suffices to prove (1) when $B_0$ and $B_1$ are separable. Let $\mathcal B$ denote
    the (nonequivariant) bootstrap category (see \cite[Definition 22.3.4]{Blackadar}), and let $\mathcal{B}^G$ denote the full subcategory of $\KK^G$ of objects for which the underlying C*-algebra belongs to $\mathcal B$. Let $R\colon \mathcal{B}^G\to \mathcal{B}$ be the restriction functor to the trivial subgroup. By \cite[equation (20)]{MN}, induction from the trivial subgroup is left adjoint to $R$.
    Since the trivial subgroup is the only compact subgroup of $G$, a $G$-C*-algebra $D$ with $R(D)=0$ is zero in $\mathcal{B}^G$ by \cite{HigsonKasparov} and \cite[Theorem~4.7]{MN}. Thus
    \cite[Theorem 3.22]{MeyerHom} shows that $\mathcal{B}^G$ is generated
    by the induced algebras. Since $\mathcal B$ is generated by $\C$ and
    induction preserves exact triangles and countable direct sums, the $G$-C*-algebra
    $A$ belongs to the localizing subcategory generated by
    $C_0(G)$ with translation.

    For $C_0(G)$ in the first variable, the adjunction in
    \cite[equation (20)]{MN} identifies the maps in (1) with the maps $K_j(f)$, for all $j=0,1$.
    Since the class of first variables for which both maps are isomorphisms is
    closed under suspensions, exact triangles, retracts, and countable direct
    sums, this proves (1).

    For (2), first suppose that $B$ is separable, and regard $G$ as a groupoid over a point. $G$ has the Haagerup property and is therefore strongly $K$-amenable by \cite[Section 2, after Definition 2.1]{Maghfoul}. Since $A$ is nuclear, the identity correspondence of $A$ is nuclear and represents the identity in equivariant KK-theory (see \cite[Definition 3.2]{Maghfoul}). The last assertion of \cite[Theorem 0.1]{Maghfoul}, applied to $A$ and $0\to I\to B\to C\to0$, gives the displayed exact sequence. For arbitrary $B$, take the direct limit over separable $G$-invariant subextensions as in the proof of part~(v) of \cite[Proposition B.9]{CGSTW}.
\end{proof}

For $x\in\KK^G(A,B)$, we write $K_0(x)\colon K_0(A)\to K_0(B)$ for the
induced map. When $A$ and $B$ are unital, $x$ is said to \emph{preserve the
unit} if $K_0(x)([1_A])=[1_B]$.

\section{Absorption and relative lifting}\label{sec:absorption}

In this section, we give a criterion for a cocycle representation to absorb
another one (\autoref{prop:abstractabsorption}). We apply the criterion to
lifts in the trace kernel extension in \autoref{prop:traceabsorption},
and use the result to obtain existence and uniqueness of lifts with a
prescribed restriction in \autoref{thm:relative-subalgebra}. Since the trace
kernel ideal is nonseparable, we first need to construct separable stable
subextensions in order to apply extension theory. There is a technical point
that will come up later and that we need to deal with in this section:
the cone homomorphisms in \autoref{prop:abstractabsorption} must be full in the corona of the chosen ideal,
and we must fix the ideal before we use extension theory to obtain the
representation to be absorbed. This forces us to adjoin lifts of the elements
giving fullness when we construct the subextension in \autoref{prop:traceabsorption}.
Order zero copies of Bernoulli shifts in relative commutants (to be constructed in \autoref{prop:relative-bernoulli}) will allow us to use the coefficients of amenability to average the isometries obtained from fullness.

\subsection{Order zero copies of the Bernoulli shift}
For a countable group $G$, we write $\beta_G\colon G\to\Aut(\mathcal Z)$ for
the Bernoulli shift with base $\mathcal Z$, and we write
$\overline{\beta}_G\colon G\to\Aut(\mathcal R)$ for the Bernoulli shift with
base $\mathcal R$. Denote by $\mathcal R_{\mathcal Z} (\cong \mathcal{R})$ the weak closure
of $\mathcal Z$ in the GNS representation of its unique trace. 

\begin{prop}\label{prop:relative-bernoulli}
Let $G$ be a countable group, let $A$ be a simple, separable, unital, stably finite,
nuclear, $\mathcal{Z}$-stable C*-algebra, and let
$\alpha\colon G\to\Aut(A)$ be a tracially amenable, strongly outer action. Let $S\subseteq A_\infty$
be a separable selfadjoint $G$-invariant subset. Then there
is an equivariant completely positive contractive map of order zero
\[
\varphi\colon(\mathcal{Z},\beta_G)\to(A_\infty\cap S',\alpha_\infty)
\]
such that $1-\varphi(1)\in J_A$. Moreover,
$q_{A_\infty}\circ\varphi$ extends to a unital equivariant homomorphism
$\overline\rho\colon \mathcal R_{\mathcal Z}\to A^\infty$ satisfying
\begin{equation}\label{eq:bernoulli-trace}
\tau(\overline\rho(z)s)=\tau_{\mathcal Z}(z)\tau(s)
\end{equation}
for all $z\in \mathcal R_{\mathcal Z}$, all $s\in C^*(1,q_{A_\infty}(S))$, and all
$\tau\in T(A^\infty)$.
\end{prop}
\begin{proof}
Fix a free ultrafilter $\omega$ on $\N$. Most of the proof
consists in proving that there is a unital equivariant homomorphism
$(\mathcal Z,\beta_G)\to(A^\omega\cap A',\alpha^\omega)$.
This is noticeably easier when $G$ is amenable, and in this case the
homomorphism can be obtained using the orbit von Neumann algebras from
\cite[Theorem~4.10 and Corollary~3.9]{SWMcDuff}.
For a tracially amenable action, we use an amenable action on an
auxiliary compact space.
	
By \cite[Proposition~3.2 and its proof]{GZ}, there are a compact
metrizable space $X$ and a topologically amenable action of $G$ on $X$, such that, setting $C=C(X)\otimes A$ with the diagonal action $\gamma$, there is
a unital equivariant homomorphism $\theta\colon (C,\gamma)\to (A^\omega,\alpha^\omega)$ satisfying  \begin{equation}\label{eq:theta}\theta(a\otimes1)=\iota^\omega(a)\end{equation} for all $a\in A$. 
We will now
embed $(\mathcal Z,\beta_G)$ into the relative commutant of each orbit
von Neumann algebra in its tracial ultrapower, so that we can apply
\cite[Theorem~5.5]{GZ} using the central copy of $C(X)$.

Fix $\tau\in T(C)$ and positive numbers $c_g>0$, for $g\in G$, with
$\sum_{g\in G}c_g=1$, and set
\[\tau_c=\sum_{g\in G}c_g\tau\circ\gamma_{g^{-1}} \ \mbox{ and } \
\mathcal N_\tau=\pi_{\tau_c}(C)''.\] 
Abbreviate $Y=\partial_eT(C)$, and identify $Y$ canonically as $Y=X\times\partial_eT(A)$.
Then the measure $\mu$ on $Y$ which represents $\tau_c$ is quasi-invariant, and thus
$\gamma$ extends normally to $\mathcal N_\tau$ (see
\cite[Notation~4.4]{SWGamma}). By \cite[Lemma~10]{Ozawa}, we may
identify the center of $\mathcal N_\tau$ with $L^\infty(Y,\mu)$	so that, for $\mu$-almost every $y=(\tau,x)$, the trace on the
fiber restricts to $\tau\otimes\mathrm{ev}_x$ on $C$. Thus the
corresponding fiber is $\mathcal M_y=\pi_\tau(A)''\cong\mathcal R$,
and $\gamma$ induces the diagonal action on $Y$. By
\cite[Theorem~1.5]{GreschonigSchmidt}, 
there is a standard probability space $(T,\nu)$ such that
$\mu$ can be disintegrated over $T$ as $\mu=\int_T\mu_t\,d\nu(t)$, with $\mu_t$ being a quasi-invariant ergodic measure for $t\in T$. Denote the direct
integral of the fibers for $\mu_t$ by $\mathcal N_t$ and the corresponding (integrated) trace by $\tau_t$.
	
Let
$\mathcal P=\overline{\bigotimes}_{n\in\N}\mathcal R_{\mathcal Z}$
with the product trace and the action
$\delta=\bigotimes_{n\in\N}\overline\beta_G$. For $g\in G$, write $\gamma_{g,y}\colon\mathcal M_y\to\mathcal M_{gy}$
for the isomorphism induced by $\gamma_g$ at $y$.

\begin{claim}
There are a $\nu$-conull subset $Y_0\subseteq Y$ and a measurable family $\Phi=(\Phi_y)_{y\in Y_0}$ of trace-preserving normal isomorphisms
$\Phi_y\colon\mathcal M_y\to\mathcal M_y\overline\otimes\mathcal P$, for $y\in Y_0$.
\end{claim}
\begin{claimproof}
Since $G\curvearrowright X$ is amenable, it follows that the discrete measured groupoid
$G\ltimes(Y,\mu_t)$ is amenable for $\nu$-almost every $t\in T$. Given
$y=(\tau,x) \in Y$, it follows from strong
outerness that the action on $\mathcal M_y$ induced by the stabilizer $G_y\subseteq G$ is outer. 
Use \cite[Theorem~2.2]{TW} to find an isomorphism
$\psi\colon A\to A\otimes\mathcal Z$ which is approximately unitarily equivalent to the
first-factor embedding, so that
$(\tau\otimes\tau_{\mathcal Z})\circ\psi=\tau$ for every $\tau\in T(A)$.
Fix an isomorphism
$\rho\colon\mathcal R_{\mathcal Z}\to\mathcal P$ and set
$\pi_{\mathcal P}=\rho\circ\pi_{\tau_{\mathcal Z}}$.
For $y=(\tau,x)\in Y$, there is thus a isomorphism
$\Phi_y\colon\mathcal M_y\to\mathcal M_y\overline\otimes\mathcal P$
determined by $\Phi_y\circ\pi_\tau=(\pi_\tau\otimes\pi_{\mathcal P})\circ\psi$.
For $a\in A$ and $f\in C(X)$, the section
corresponding to $f\otimes a$ has value $f(x)\pi_\tau(a)$ at $y$,
and its image has value $f(x)(\pi_\tau\otimes\pi_{\mathcal P})(\psi(a))$.
These images are measurable in $y$, since $\psi(a)$ is a norm limit
of finite sums of elementary tensors. Thus $(\Phi_y)_{y\in Y}$
identifies the two measurable fields over the identity on $Y$.
\end{claimproof}

Let $\Phi=(\Phi_y)_{y\in Y_0}$ be as in the previous claim. 
Given $y\in Y$, write $\gamma_{g,y}\colon\mathcal M_y\to\mathcal M_{g\cdot y}$ for the
isomorphism induced by $g\in G$. Given $g\in G$ and $y\in Y_0$, it is immediate that the formula
\[
\widetilde\gamma_{g,y}=
\Phi_{g\cdot y}^{-1}\circ(\gamma_{g,y}\overline\otimes\delta_g)\circ\Phi_y
\]
defines an action $G\ltimes Y_0\curvearrowright^{\widetilde{\gamma}}(\mathcal M_y)_{y\in Y_0}$
which is conjugate to the tensor product action
$G\ltimes Y_0\curvearrowright^{\gamma\overline\otimes\delta}(\mathcal M_y\overline\otimes\mathcal P)_{y\in Y_0}$ via $\Phi$

The following claim verifies that the actions of $G\ltimes(Y_0,\mu_t)$
induced by $\gamma$ and $\widetilde\gamma$ are cocycle conjugate over
the identity on $Y_0$ for $\mu$-almost every $t\in T$.

\begin{claim}
There is a $\nu$-conull subset $T_0\subseteq T$ with the following property.
For every $t\in T_0$, there are a $\mu_t$-measurable family $\Psi=(\Psi_y)_{y\in Y}$ of approximately inner automorphisms
$\Psi_y\in\Aut(\mathcal M_y)$ and a $\mu_t$-measurable family $u=(u_{g,y})_{(g,y)\in G\ltimes Y_0}$ of unitaries
$u_{g,y}\in\U(\mathcal M_{g\cdot y})$ satisfying
\[
\begin{aligned}
	\Psi_{g\cdot y}\circ\gamma_{g,y}\circ\Psi_y^{-1}
	&=\Ad(u_{g,y})\circ\widetilde\gamma_{g,y}
	\ \mbox{ and } \ u_{gh,y}=u_{g,h\cdot y}\,\widetilde\gamma_{g,h\cdot y}(u_{h,y})
\end{aligned}
\]
for all $g,h\in G$ and $\mu_t$-almost every $y\in Y_0$.
\end{claim}
\begin{claimproof}
We will use \cite[Theorem~2.3]{Masuda}, so we verify its hypotheses.
Set $T_0=\{t\in T\colon \mu_t(Y_0)=1\}$, and note that $T_0$ is $\nu$-conull. 
Moreover, for $y\in Y_0$ and
$g\in G_y$, since $\Phi_y$ conjugates the fiber
automorphism $\widetilde\gamma_{g,y}$ to
$\gamma_{g,y}\overline\otimes\delta_g$, it follows that $\widetilde{\gamma}_{g,y}$ is outer. 
The Connes--Takesaki modules of $\gamma$ and $\widetilde{\gamma}$ agree
because the fiber isomorphisms preserve the normalized traces, and one can also check that both characteristic invariants are trivial. The result thus follows from \cite[Theorem~2.3]{Masuda}. \end{claimproof}

With $\Phi$ and $\Psi$ as in the last two claims,
for every $t\in T_0$, we define a trace-preserving isomorphism $\Theta_t\colon \mathcal N_t\to \mathcal N_t\overline\otimes\mathcal P$ by
\[
\Theta_t=\int_{Y_0}^{\oplus}(\Phi_y\circ\Psi_y)\,d\mu_t(y).
\]
For $t\in T_0$, denote by $\gamma_t\in\Aut(\mathcal N_t)$
the action induced by $\gamma$. 

We can now construct equivariant homomorphisms from $(\mathcal{Z},\beta_G)$.

\begin{claim}
For every $t\in T_0$, there is a unital equivariant homomorphism $\eta_{\tau,t}\colon
(\mathcal Z,\beta_G)\to
(\mathcal N_t^\omega\cap\mathcal N_t',\gamma_t^\omega)$.
\end{claim}
\begin{claimproof}
For $g\in G$ and $t\in T_0$, let
	$v_g\in\U(\mathcal N_t\overline\otimes\mathcal P)$ be the unitary
	whose value at $g\cdot y$ is $\Phi_{g\cdot y}(u_{g,y})$. Then the identity in the
	previous claim gives
	\[
	\Theta_t\circ\gamma_{t,g}\circ\Theta_t^{-1}
	=\Ad(v_g)\circ(\gamma_{t,g}\overline\otimes\delta_g).
	\]	
	For $n\in\N$, denote by $\iota_n\colon\mathcal Z\to\mathcal P$ the
	inclusion of $\mathcal Z\subseteq\mathcal R_{\mathcal Z}$ into the
	$n$-th tensor factor, and define a unital homomorphism
	$\eta_{n,t}\colon\mathcal Z\to\mathcal N_t$ by
	$\eta_{n,t}(z)=\Theta_t^{-1}(1\otimes\iota_n(z))$ for $z\in\mathcal Z$. Then 
	$\lim_{n\to\infty}\|[1\otimes\iota_n(z),b]\|_2=0$ for every
	$b\in\mathcal N_t\overline\otimes\mathcal P$, and taking $b=\Theta_t(a)$ gives
	$\lim_{n\to\infty}\|[\eta_{n,t}(z),a]\|_{2,\tau_t}=0$ for every
	$a\in\mathcal N_t$. Since $\delta_g\circ\iota_n=\iota_n\circ\beta_{G,g}$,
	the same estimate with $b=v_g$ gives
	\[
	\lim_{n\to\infty}\|\gamma_{t,g}(\eta_{n,t}(z))-\eta_{n,t}(\beta_{G,g}(z))\|_{2,\tau_t}
	=\lim_{n\to\infty}\|[v_g,1\otimes\iota_n(\beta_{G,g}(z))]\|_2
	=0 .
	\]
	It follows that $\eta_{\tau,t}=[(\eta_{n,t})_{n\in\N}]$ is the desired homomorphism.
\end{claimproof}

Arguing as in \cite[proof of Theorem~3.3, pp.~102--103]{FarahGhasemi}, it follows that we can glue the homomorphisms of the previous claim and obtain
a unital equivariant homomorphism \[\eta_\tau\colon
		(\mathcal Z,\beta_G)\to
		(\mathcal N_\tau^\omega\cap\mathcal N_\tau',\gamma^\omega).\]

\begin{claim}
	There is a unital homomorphism
	$\rho\colon (\mathcal Z,\beta_G)\to
	(A^\infty\cap q_{A_\infty}(S)',\alpha^\infty)$.
\end{claim}

\begin{claimproof}
Fix $\sigma\in\overline{T_\omega(C)}^{w^*}$. As in Claim~2 in the
proof of \cite[Proposition~5.7]{GZ}, the weak closure of the image
of the constant copy of $C$ in the orbit von Neumann algebra of
$\sigma$ is canonically identified with $\mathcal N_{\sigma|_C}$, and thus
$\eta_{\sigma|_C}$ gives a local solution of the relations for
a unital equivariant homomorphism from $(\mathcal Z,\beta_G)$ whose
range commutes with $C$. Since $C$ is $\mathcal Z$-stable and the
action on its central copy of $C(X)$ is amenable,
\cite[Theorem~5.5]{GZ} gives a homomorphism $\eta\colon (\mathcal{Z},\beta_G)\to (C^\omega\cap C',\gamma^\omega)$.

Recall the map $\theta\colon (C,\gamma)\to (A^\omega,\alpha^\omega)$ from \eqref{eq:theta}.
Fix a countable dense $G$-invariant unital $\Q(i)$-$*$-subalgebra
$D\subseteq \mathcal Z$. For each $d\in D$,
choose sequences $(c_k)_{k\in\N}$ and $(a_{k,\ell})_{\ell\in\N}$, for $k\in\N$ in $C$ and $A$, of norm at most $\|d\|$, with
\[
\eta(d)=[(c_k(d))_{k\in\N}]
\ \ \mbox{ and } \ \ 
\theta(c_k(d))=[(a_{k,\ell}(d))_{\ell\in\N}].
\]
Choose bounded representatives $(s_{j,n})_n$ for a dense sequence in $S$.
Write $G=\bigcup_{n\in\N}K_n$ and $\Q(i)=\bigcup_{n\in\N}Q_n$ as
increasing unions of finite sets. 
Choose an enumeration $D=\{d_1,d_2,\ldots\}$ of $D$.
Since $\eta$ is a unital equivariant
homomorphism whose range commutes with $C$, for each $n\in\N$ there is $k_n\in\N$ such that the following norms are at most $1/n$:
\[
	\|c_{k_n}(1_{\mathcal Z})-1_C\|_{2,u}, \ \ 	\|c_{k_n}(r d_i+d_j)-r c_{k_n}(d_i)-c_{k_n}(d_j)\|_{2,u}, \ \ \|[c_{k_n}(d_i),1\otimes s_{j,n}]\|_{2,u} \]
\[\|c_{k_n}(d_id_j^*)- c_{k_n}(d_i)c_{k_n}(d_j)^*\|_{2,u},  \ \  \mbox{ and } \ \ \|\gamma_g(c_{k_n}(d_i))-c_{k_n}(\beta_{G,g}(d_i))\|_{2,u}, \ \ \]
for all $i,j=1,\ldots,n$, all $r\in Q_n$, and all $g\in K_n$.
By \eqref{eq:theta}, for every $n\in\N$ there is $\ell_n\in\N$ such that $d\mapsto a_{k_n,\ell_n}(d)$ satisfies the same
estimates in $A$ with tolerance $1/n$ and with $s_{j,n}$ in place of
$1\otimes s_{j,n}$. It follows that the assignment $d\mapsto[(a_{k_n,\ell_n}(d))_{n\in\N}]$ extends
to a unital equivariant homomorphism
$\rho\colon(\mathcal Z,\beta_G)\to
(A^\infty\cap q_{A_\infty}(S)',\alpha^\infty)$.
\end{claimproof}

A map $\varphi$ as in the statement exists thanks to the previous
claim and \autoref{prop:prelim-sigmaideal}.
In order to finish the proof, fix $s\in C^*(1,q_{A_\infty}(S))$ and $\tau\in T(A^\infty)$.
Since $s$ commutes with $\rho(\mathcal Z)$, applying
\autoref{lem:commuting-traces} to $\rho\colon\mathcal Z\to A^\infty$
gives $\tau(\rho(z)s)=\tau_{\mathcal Z}(z)\tau(s)$ for all
$z\in\mathcal Z$. Taking $s=1$ shows that $\rho$ is isometric for
the uniform $2$-norms, so $\rho$ extends to a unital equivariant
homomorphism $\overline\rho\colon\mathcal R_{\mathcal Z}\to A^\infty$,
which satisfies \eqref{eq:bernoulli-trace} because $\tau$ is
continuous for the uniform $2$-norm on bounded sets.
\end{proof}

We next construct positive contractions in $A_\infty$ whose translates are orthogonal and
whose images in $A^\infty$ have full spectrum. In the last
assertion of the following lemma, note that $\beta_G$ is not tracially amenable when $G$ is not amenable.

\begin{lma}\label{lem:markers}
Let $G$ be a countable group, let $A$ be a simple, separable, unital, stably finite, nuclear, $\mathcal Z$-stable C*-algebra, and let $\alpha\colon G\to\Aut(A)$ be tracially amenable and strongly outer. Let $L\subseteq G$ be finite, and let $S\subseteq A_\infty$ be separable. Then there is a positive contraction $b\in A_\infty\cap S'$ satisfying the following.
\begin{enumerate}
\item For every $\tau\in T(A^\infty)$, the spectral measure $\mu_{b}$ of $q_{A_\infty}(b)$ with respect to $\tau$ has full support on $[0,1]$ and is independent of $\tau$.
\item We have $\mu_b(\{1\})>0$. In particular,
\[
\inf_{m\in\N}\inf_{\tau\in T_\infty(A)}\tau(q_{A_\infty}(b)^m)>0.
\]
\item We have $\alpha_{\infty,k}(b)\alpha_{\infty,\ell}(b)=0$ for all distinct $k,\ell\in L$.
\item For all $\tau\in T(A^\infty)$, all $s\in C^*(1,q_{A_\infty}(S))$, and all $f\in C([0,1])$, we have
\[
\tau\big(f(q_{A_\infty}(b))s\big)=\Bigl(\int_{[0,1]}f\,d\mu_b\Bigr)\tau(s).
\]
\end{enumerate}
Finally, even if $G$ is not amenable, the Bernoulli shift $(\mathcal Z,\beta_G)$ also satisfies \textup{(1)}--\textup{(4)} for $S=\{1\}$, and the contraction
$b$ can be chosen in $\iota_\infty(\mathcal Z)$.
\end{lma}
\begin{proof}
    Choose a positive contraction $z_0\in\mathcal{Z}$ with
    $\spec(z_0)=[0,1]$, and define continuous functions
    $h_0,h_1\colon[0,1]\to[0,1]$ by the following graphs.
    \begin{center}
    \begin{tikzpicture}[x=6.6cm,y=1.25cm,baseline]
    \draw[->] (-.04,0) -- (1.09,0) node[right] {$t$};
    \draw[->] (0,-.07) -- (0,1.25);
    \draw[gray,densely dashed] (1/3,0) -- (1/3,1) (2/3,0) -- (2/3,1)
      (1,0) -- (1,1);
    \draw[thick,blue] (0,1) -- (1/3,1) -- (1/2,0) -- (1,0);
    \draw[thick,red] (0,0) -- (1/2,0) -- (2/3,1) -- (1,1);
    \node[above,blue] at (.09,1) {$h_0$};
    \node[above,red] at (.93,1) {$h_1$};
    \node[left] at (0,1) {$1$};
    \foreach \x/\lab in {0/0,{1/3}/{\frac13},{1/2}/{\frac12},{2/3}/{\frac23},1/1}
      \draw (\x,.035) -- (\x,-.035) node[below] {$\lab$};
    \end{tikzpicture}
    \end{center}

    Set $d_j=h_j(z_0)$ for $j=0,1$, and note that $\spec(d_j)=[0,1]$ and $d_0d_1=0$.
    Since $\tau_{\mathcal Z}$ is faithful and each $h_j$ is equal to $1$ on some open interval, the spectral measures $\mu_{d_0}$ and $\mu_{d_1}$ with respect to $\tau_{\mathcal Z}$ have full support and satisfy $\mu_{d_j}(\{1\})>0$ for $j=0,1$.
    Set $K=L^{-1}L\cup\{1\}$ and
    \[
    d=d_0\otimes\bigotimes_{g\in K\setminus\{1\}}d_1
    \otimes\bigotimes_{g\in G\setminus K}1
    \in\bigotimes_{g\in G}\mathcal Z\cong\mathcal Z.
    \]
    Thus the spectral measure $\mu_d$ of $d\in\mathcal{Z}$ has full support and satisfies $\mu_d(\{1\})>0$.
    For distinct $k,\ell\in L$, the $k$th coordinates of $\beta_{G,k}(d)$
    and $\beta_{G,\ell}(d)$ are $d_0$ and $d_1$, respectively, and therefore
    $\beta_{G,k}(d)\beta_{G,\ell}(d)=0$. Since $\tau\circ\iota^\infty=\tau_{\mathcal Z}$ for every
    $\tau\in T(\mathcal Z^\infty)$, taking $b=\iota_\infty(d)$ proves
    the last assertion.

    Without loss of generality, we may assume that $S$ is self-adjoint and $G$-invariant.
    Use \autoref{prop:relative-bernoulli} to choose an equivariant completely
    positive contractive order zero map $\varphi\colon\mathcal Z\to A_\infty\cap S'$
    such that $q_{A_\infty}\circ\varphi$ is unital,
    and set $b=\varphi(d)$. Using that $\varphi$ has order zero, we get
    \[
    \alpha_{\infty,k}(b)\alpha_{\infty,\ell}(b)
    =\varphi(\beta_{G,k}(d))\varphi(\beta_{G,\ell}(d))=0
    \]
    for all $k,\ell\in L$ with $k\ne\ell$, proving (3). Applying \autoref{lem:commuting-traces} to $q_{A_\infty}\circ\varphi$, we get
    \[
    \tau(f(q_{A_\infty}(b))s)\overset{\eqref{eq:commuting-traces}}{=}
    \tau_{\mathcal Z}(f(d))\tau(s)=\Bigl(\int_{[0,1]}f\,d\mu_d\Bigr)\tau(s)
    \]
    for all $f\in C([0,1])$, all $s\in C^*(1,q_{A_\infty}(S))$, and all $\tau\in T(A^\infty)$. Taking $s=1$ gives $\mu_{\tau,b}=\mu_d$ for every $\tau\in T(A^\infty)$, proving (1) and (4). Since $\tau(q_{A_\infty}(b)^m)\geq\mu_d(\{1\})>0$ for all $m\in\N$ and all $\tau\in T(A^\infty)$, this also proves (2).
\end{proof}

\subsection{Comparison and separable subextensions}
Next, we use equivariant property (SI) to prove that a stability property for the fixed point algebra of the trace kernel ideal. Although equivariant 
property (SI) is usually formulated in $A_\omega$, one obtains an equivalent
definition if one uses $A_\infty$ instead, as can be seen using the 
argument in \cite[Remark~2.7]{MatuiSatoII}. 

\begin{prop}\label{lem:fixedstable}
Let $G$ be a countable group, let $A$ be a simple, separable, unital, infinite-dimensional, stably finite, nuclear C*-algebra with strict comparison, and let
$\alpha\colon G\to\Aut(A)$ be an amenable action. Then every separable subset of $J_A^{\alpha_\infty}$ is contained
in a separable and stable subalgebra of $J_A^{\alpha_\infty}$.
\end{prop}
\begin{proof}
\textbf{Claim:} \emph{Let $a\in J_A^{\alpha_\infty}$ be positive. Then there exists $s\in J_A^{\alpha_\infty}$ such that $s^*s=a$ and $as=0$.}
Without loss of generality, assume that $a$ is a contraction. Apply part~(1) of \autoref{prop:prelim-sigmaideal} to $D=C^*(A,a)\subseteq A_\infty$ to find a positive contraction $e\in(J_A\cap D')^{\alpha_\infty}$ such that $ea=a$.
Both $e$ and $1-e$ belong to $(A_\infty\cap A')^{\alpha_\infty}$.
   Since $q_{A_\infty}(e)=0$ and $q_{A_\infty}(1-e)=1$, applying
   \cite[Corollary~3.3]{SzaboSIII} to $e$ and $1-e$ gives a contraction
   $t\in(A_\infty\cap A')^{\alpha_\infty}$ satisfying $t^*t=e$ and
   $et=0$. Set $s=ta^{1/2}\in J_A^{\alpha_\infty}$. Using $ea=ae=a$,
   one readily checks that $s^*s=a$ and $as=0$, as desired.
\vspace{.2cm}

The claim shows the fixed point algebra $J_A^{\alpha_\infty}$
    satisfies the criterion for stability of Hjelmborg--R{\o}rdam; see \cite[Theorem 2.1]{HR}.
    The last assertion now follows from \cite[Proposition 6.10]{CGSTW}.
\end{proof}

We now construct the separable subextensions to which we will apply
\autoref{prop:abstractabsorption}.

\begin{prop}\label{prop:hulls}
Let $G$ be a countable group, let $A$ be a simple, separable, unital, stably finite,
nuclear, $\mathcal{Z}$-stable C*-algebra, and let
$\alpha\colon G\to\Aut(A)$ be an amenable action. Let $S\subseteq A_\infty$
be a separable subset. Then there is a separable $G$-invariant unital subalgebra
$E\subseteq A_\infty$ containing $S$ such that, with $I=E\cap J_A$, the following hold.
\begin{enumerate}
\item The algebras $E$ and $I$ are $\mathcal{Z}$-stable.
\item The action $\gamma\colon G\to\Aut(I)$ induced by $\alpha_\infty$ is amenable and strongly stable.
\end{enumerate}
\end{prop}
\begin{proof}
    Choose a separable
    $G$-invariant unital subalgebra $E_1\subseteq A_\infty$ containing $S$
    and some nonzero element of $J_A$, and set $F_0=\{0\}$. Proceeding inductively, given $E_n$ and
    $F_{n-1}$, set $I_n=E_n\cap J_A$. Part~(1) of \autoref{prop:prelim-sigmaideal} applied to $E_n$ gives a
    positive contraction $e_n\in(J_A\cap E_n')^{\alpha_\infty}$ satisfying
    $e_nx=x$ for all $x\in I_n$. Since $A$ is $\mathcal Z$-stable, it $A$ is infinite-dimensional and has strict comparison by \cite[Corollary 4.6]{Rordam}. Applying \autoref{lem:fixedstable} to $F_{n-1}\cup\{e_n\}$, we obtain a separable stable subalgebra
    $F_n\subseteq J_A^{\alpha_\infty}$ containing $F_{n-1}$ and $e_n$. Use \cite[Theorem 2.2]{TW}
    and a reindexing argument to
    choose a unital homomorphism $\rho_n\colon\mathcal Z\to A_\infty\cap E_n'$,
    whose range we will include in $E_{n+1}$. Since $\alpha$ is amenable and $A$ is unital, $G$ is exact by \cite[Corollary~3.6]{OzawaSuzuki}, and thus part~(5) of \cite[Theorem~4.4]{OzawaSuzuki} gives amenability of $\alpha_\infty$. Fix a countable dense subset $E_n^{(0)}$ of the unit ball of $E_n$. For each finite subset $F_E\subseteq E_n^{(0)}$, each finite $K\subseteq G$, and each $r\in\mathbb{Q}_+$, choose a finitely supported contraction $\xi=\xi_{F_E,K,r}\in \ell^2(G,A_\infty$ satisfying
    \[
    \begin{aligned}
    	\max_{a\in F_E}\Big\|\sum_{h\in G}[a,\xi(h)]^*[a,\xi(h)]\Big\|
    	<r^2 \ \mbox{ and }  \
    	\max_{g\in K}\Big\|\sum_{h\in G}\xi(h)^*
    	\alpha_{\infty,g}\big(\xi(g^{-1}h)\big)-1\Big\|
    	<r,
    \end{aligned}
    \]
    as provided by \cite[Definition~2.11 and Theorem~3.2]{OzawaSuzuki}.
    Now let $E_{n+1}$ be the $G$-invariant C*-algebra generated by
\[E_n\cup F_n\cup \rho_n(\mathcal{Z})\cup\{\xi_{F_E,K,r}(g)\colon F_E\subseteq E_n^{(0)}, K\subseteq G, r\in\mathbb{Q}_+,g\in G\}
\]   
   Set $E=\overline{\bigcup_{n\in\N}E_n}$ and
    $F=\overline{\bigcup_{n\in\N}F_n}$. The maps $\rho_n$ give a unital
    homomorphism $\mathcal Z\to E_\infty\cap E'$, so $E$ and its ideal
    $I=E\cap J_A$ are $\mathcal Z$-stable by \cite[Theorem 2.2 and Corollary 3.3]{TW}.
    By construction, for $x\in I$ and $y\in E_n$, we have
    $\operatorname{dist}(y,I_n)=\|q_{A_\infty}(y)\|\leq\|y-x\|$, and therefore
    $I=\overline{\bigcup_{n\in\N}I_n}$. Since $e_n\in F$ acts as the identity on
    $I_n$ for every $n\in\N$, the inclusion $F\hookrightarrow I$ is nondegenerate,
    and its strict extension $M(F)\to M(I)$ is unital and has range contained in $\M(I)^\gamma$ because $F\subseteq J_A^{\alpha_\infty}$.
    Since $F=\overline{\bigcup_{n\in\N}F_n}$ and each $F_n$ is stable, it follows that $F$ is stable
    by \cite[Theorem 2.1 and Proposition 2.2]{HR}. Choose isometries
    $s_m\in\M(F)$, for all $m\in\N$, with orthogonal ranges satisfying
    $\sum_{m\in\N}s_ms_m^*=1$ strictly. Then the images in $\M(I)^\gamma$ of
    these isometries witness the fact that $\gamma$ is strongly stable. It is also clear that the induced actions on $M_2(I)$ and $M_2(I\otimes\mathcal K_G)$ are also amenable and strongly stable. 
\end{proof}

\subsection{Absorption of cocycle representations}

For a C*-algebra $A$, we denote by $A^\dagger$ its \emph{forced unitization},
obtained by adjoining a new unit even if $A$ is already unital. In particular,
if $A$ is unital, then $A^\dagger\cong A\oplus\C$.

Let $A$ be a C*-algebra, let $B$ be a unital C*-algebra, and let
$\varphi\colon A\to B$ be a linear map. We denote by
$\varphi^\dagger\colon A^\dagger\to B$ the unital extension of $\varphi$, which is given by
$\varphi^\dagger(a+\lambda1_{A^\dagger})=\varphi(a)+\lambda1_B$ for all $a\in A$ and all
$\lambda\in\C$. Note that $\varphi^\dagger$ is a homomorphism
if $\varphi$ is. An element $b\in B$ is said to be \emph{full} if the linear span of $BbB$ is dense
in $B$, and a completely positive map $\varphi\colon A\to B$ is said to be \emph{full} if
$\varphi(a)$ is full for every nonzero $a\in A_+$. Moreover, $\varphi$ is said to be
\emph{unitizably full} if $\varphi^\dagger$ is full.

\begin{prop}\label{prop:abstractabsorption}
Let $G$ be a countable group, let $A$ be a separable unital, nuclear C*-algebra, and let
$I$ be a separable $\mathcal{Z}$-stable C*-algebra. Let $\alpha\colon G\to\Aut(A)$ and
$\gamma\colon G\to\Aut(I)$ be actions, and suppose that $\gamma$ is amenable and strongly stable. Let
$\varphi\colon A\to\M(I)$ be a unital completely positive map such that
$\rho=\pi_I\circ\varphi\colon A\to\Ca(I)$ is an equivariant homomorphism. Suppose that, for
every finite $L\subseteq G$, there is a positive contraction $b\in\M(I)\cap\varphi(A)'$ with the
following properties.
\begin{enumerate}
\item We have $\gamma_\ell(b)\gamma_k(b)=0$ for all $\ell,k\in L$ with $\ell\neq k$.
\item The homomorphism $\rho_b\colon C_0((0,1])\otimes A\to\Ca(I)$, defined by
\[
\rho_b(f\otimes a)=f(\pi_I(b))\rho(a)
\]
for all $f\in C_0((0,1])$ and all $a\in A$, is unitizably full.
\end{enumerate}
Let $D\subseteq A$ be either $A$ or a $G$-invariant ideal of $A$ with $A=D^\dagger$, let $(\psi,\mathbbmss{v})$ be a cocycle representation of $(D,\alpha|_D)$ on
$(I,\gamma)$, and assume that $\psi$ is unital if $D=A$. Then there is a unitary
$w\in\M(I)$ such that
\[
\Ad(\pi_I(w))\cdot\big((\rho|_D,\mathbbm{1})\oplus(\pi_I)_*(\psi,\mathbbmss{v})\big)=(\rho|_D,\mathbbm{1}).
\]
In particular, if $(\Phi,\mathbbmss{w})$ lifts $(\rho|_D,\mathbbm{1})$, then
$(\Phi,\mathbbmss{w})\allowbreak\oplus(\psi,\mathbbmss{v})
\allowbreak\sim_{\mathrm{asymp}}(\Phi,\mathbbmss{w})$.
\end{prop}

\begin{proof}
    We first prove the result for $D=A$, using (2) to obtain isometries intertwining the homomorphisms,
    and (1) to average their translates using amenability of the cocycle perturbation of $\gamma$.
    Choose isometries $(t_n)_{n\in\N}$ in $\M(I)^\gamma$ with orthogonal
    ranges and $\sum_{n\in\N}t_nt_n^*=1$ strictly, and use these isometries
    to form the infinite repeat $(\psi^\infty,\mathbbmss{v}^\infty)$ as in \autoref{def:cocycle-representation}.

    \begin{claim}
    Let $P=\{(a,m)\in A\oplus\M(I)\colon\pi_I(m)=\rho(a)\}$. Given a finite subset $F_P\subseteq P$, finite sets $K\subseteq G$ and $F_I\subseteq I$, a contraction $x\in I$, and $\varepsilon>0$, there is a contraction $y\in I$ satisfying
    \[
    \|y^*my-x^*\psi(a)x\|<\varepsilon,\quad
    \|y^*\gamma_g(y)-x^*\mathbbmss v_g\gamma_g(x)\|<\varepsilon,
    \quad\text{and}\quad \|cy\|<\varepsilon
    \]
    for all $(a,m)\in F_P$, all $g\in K$, and all $c\in F_I$.
    \end{claim}
    \begin{claimproof}
    Let $\gamma^{\mathbbmss{v}}\colon G\to\Aut(I)$ denote the cocycle perturbation of $\gamma$, and note that $\gamma^{\mathbbmss{v}}$ is amenable. Let $\widetilde{\gamma}^{\mathbbmss{v}}$ denote the diagonal action on $C_c(G,I)\subseteq \ell^2(G,I)$.
    By \cite[Definition~2.11 and Theorem~3.2]{OzawaSuzuki}, there is a net 
    $(\xi_j)_{j\in J}$ in $C_c(G,I)$ such that $\big(\big\langle \xi_j,\widetilde{\gamma}^{\mathbbmss{v}}(\xi_j)\big\rangle\big)_{j\in J}$ converges strictly to the unit in $M(I)$, and with $\lim_{j\in J}\|\xi_j d-d\xi_j\|=0$ for all $d\in I$. For $d\in\M(I)$ and the element $x\in I$ from the claim, it follows that $\lim_{j\in J}\|(d\xi_j-\xi_j d)x\|= 0$. Taking $g=1$ in the strict convergence, we deduce that $\lim_{j\in J}\big\|x^*\langle\xi_j,d\xi_j\rangle x- x^*dx\big\|=0$.

    Fix $j_0\in J$, to be determined later, and set $S=\operatorname{supp}(\xi_{j_0})$. Choose $b$ as in (1) and (2) for $L=S\cup KS$, and let $\Psi\colon C_0((0,1])\otimes A\to\M(I)$ be the homomorphism given
    by $\Psi(f\otimes a)=f(1)\psi^\infty(a)$ for all $f\in C_0((0,1])$
    and all $a\in A$. Since $\rho_b$ absorbs $\pi_I\circ\Psi$ by (2) and
    \cite[Theorem 5.15]{CGSTW}, we can find $w\in\U(\M(I))$ satisfying
    \begin{equation}\label{eq:WconjRhob}
    \Ad(\pi_I(w))\circ(\rho_b\oplus(\pi_I\circ\Psi))=\rho_b.
    \end{equation}
    Let $v_2\in\M(I)$ be the isometry used for the second summand of the
    Cuntz sum in \eqref{eq:WconjRhob}, and set $r=wv_2\in\M(I)$. Then $r$ is an isometry satisfying
    \begin{equation}\label{eq:rhob}\rho_b(f\otimes a)\pi_I(r)=\pi_I(r\Psi(f\otimes a))\end{equation} 
    for every $f\in C_0((0,1])$ and every $a\in A$.
    Taking $f(t)=t$ for all $t\in (0,1]$ in \eqref{eq:rhob}, first with $a=1_A$ and then with arbitrary $a\in A$, we get
    \[
    (b-1)r\in I \ \ \text{and}\ \ \varphi(a)r-r\psi^\infty(a)\in I
    \]
    for all $a\in A$. For $n\in\N$, set $r_n=rt_n$. Since $\lim_{n\to\infty}\|xt_n\|=0$ for all
    $x\in I$, we have $\lim_{n\to\infty}\|(1-b)r_n\|=0$, as well as
    \begin{equation}\label{eq:absorption-intertwiners}
    \lim_{n\to\infty}\|\varphi(a)r_n-r_n\psi(a)\|=0
    \quad\text{and}\quad \lim_{n\to\infty}\|xr_n\|=0
    \end{equation}
    for all $a\in A$ and all $x\in I$.
    Since $\lim_{n\to \infty}\|(1-b)r_n\|=0$, it follows that the elements $r_n^*b^2r_n$ converge to $1$.
    For sufficiently large $n$, set $z_n=br_n(r_n^*b^2r_n)^{-1/2}\in\M(I)$.
    Then $z_n$ is an isometry and $\|z_n-r_n\|\to0$. For $\ell\in L$ set
    $z_{\ell,n}=\gamma_\ell(z_n)\mathbbmss{v}_\ell^*\in\M(I)$.
    By condition (1) in the statement, these isometries have orthogonal ranges.
    Since $\varphi(a)-\gamma_\ell(\varphi(\alpha_{\ell^{-1}}(a)))\in I$,
    covariance and \eqref{eq:absorption-intertwiners} give
    \[
    \lim_{n\to\infty}\|\varphi(a)z_{\ell,n}-z_{\ell,n}\psi(a)\|=0=\lim_{n\to\infty}\|xz_{\ell,n}\|
    \]
    for all $a\in A$ and all $x\in I$. For $n\in\N$, set $T_n=\sum_{s\in S}z_{s,n}\xi_{j_0}(s)\in I$. Orthogonality gives $T_n^*T_n=\langle\xi_{j_0},\xi_{j_0}\rangle$, so $T_n$ is a contraction. Since $\gamma_g(z_{s,n})=z_{gs,n}\mathbbmss v_g$, orthogonality also gives
    \[
    T_n^*\gamma_g(T_n)=\sum_{s\in G}\xi_{j_0}(s)^*\gamma^{\mathbbmss{v}}_g(\xi_{j_0}(g^{-1}s))\mathbbmss v_g
    =\langle\xi_{j_0},\widetilde\gamma^{\mathbbmss{v}}_g\xi_{j_0}\rangle\mathbbmss v_g
    \]
    for all $g\in K$. Thus, for the fixed $j_0\in J$ we chose, we deduce that
    \[
    \lim_{n\to\infty}\big\|T_n^*mT_n-\langle\xi_{j_0},\psi(a)\xi_{j_0}\rangle\big\| =0 = \lim_{n\to\infty} \|cT_n\|
    \]
    for all $(a,m)\in F_P$ and all $c\in F_I$.    
    We now choose $j_0\in J$ so that
    \[\big\|x^*\langle\xi_{j_0},\psi(a)\xi_{j_0}\rangle x-x^*\psi(a)x\big\|<\ep \ \ \mbox{ and } \ \  \big\| x^*\langle\xi_{j_0},\widetilde\delta_g\xi_{j_0}\rangle\mathbbmss v_g\gamma_g(x)-x^*\mathbbmss v_g\gamma_g(x)\big\|<\ep\] 
    for all $(a,m)\in F_P$ and all $g\in K$. Then for sufficiently large $n$, the contraction $y=T_nx$ satisfies the claim.
    \end{claimproof}

    \begin{claim}
    There is a unitary $w\in\M(I)$ with
    \[
    \Ad(\pi_I(w))\cdot((\rho,\mathbbm{1})\oplus(\pi_I)_*(\psi,\mathbbmss{v}))=(\rho,\mathbbm{1}).
    \]
    \end{claim}
    \begin{claimproof}
    Equip the pullback $P$ with the diagonal action, and denote its coordinate maps by $q\colon P\to A$
    and $\eta\colon P\to\M(I)$. The pullback $P$ is separable, being an extension of $A$ by $I$. Applying the preceding claim with $C=\{x^*\}$ gives containment of $(\psi\circ q,\mathbbmss{v})$ in $(\eta,\mathbbm{1})$ at infinity in the sense of \cite[Definition~3.5]{GS}.
    By parts~(i) and~(iv) of \cite[Lemma 3.11]{GS}, we deduce that
    $(\eta,\mathbbm{1})$ absorbs the infinite repeat of $(\psi\circ q,\mathbbmss{v})$, and thus also absorbs $(\psi\circ q,\mathbbmss{v})$ itself. Let
    $W\colon[0,\infty)\to\U(\M(I))$ implement the asymptotic unitary
    equivalence \[(\eta,\mathbbm{1})\oplus (\psi\circ q,\mathbbmss{v})\sim_u(\eta,\mathbbm{1}).\] Applying
    \autoref{def:absorption-prelim} with $t=0$, we get
    \[
    \Ad(\pi_I(W_0))\big(\pi_I(m)\oplus\pi_I(\psi(a))\big)=\pi_I(m)\quad\text{and}\quad
    \pi_I\big(W_0(1\oplus\mathbbmss{v}_g)\gamma_g(W_0^*)\big)=1
    \]
    for all $(a,m)\in P$ and all $g\in G$. Since $q$ is surjective and
    $\pi_I(m)=\rho(a)$ for all $(a,m)\in P$, the unitary $w=W_0$ satisfies
    the desired identity.
    \end{claimproof}

    Finally, let $(\Phi,\mathbbmss{w})$ lift $(\rho,\mathbbm{1})$. For $a\in A$ and
    $g\in G$, we have $\Phi(a)-\varphi(a)\in I$ and $\mathbbmss w_g-1\in I$. Fix a finite subset $E\subseteq A$, a finite subset $K\subseteq G$,
    a contraction $x\in I$, and $\varepsilon>0$, and set 
    \[
    F=\{(a,\Phi(a))\colon a\in E\}\subseteq P
    \ \ \text{and}\ \ 
    C=\{x^*\}\cup\{\mathbbmss{w}_g^*-1\colon g\in K\}\subseteq I.
    \]
    Since $\pi_I\circ\Phi=\rho$
    and $\pi_I(\mathbbmss{w}_g)=1$ for every $g\in G$, applying the first
    claim we obtain a contraction $y\in I$ satisfying $\|y^*x\|=\|x^*y\| <\varepsilon$ as well as
    \[
    \begin{aligned}
    	\|y^*\Phi(a)y-x^*\psi(a)x\| <\varepsilon, \ \ 
    	\|y^*\gamma_g(y)-x^*\mathbbmss{v}_g\gamma_g(x)\|<\varepsilon \ \mbox{ and } \     	\|(\mathbbmss{w}_g^*-1)y\| <\varepsilon  
    	    \end{aligned}
    \]
    for all $a\in E$ and $g\in K$. 
    Moreover, for every $g\in K$ we have
    \[
    \begin{aligned}
    	&\|y^*\mathbbmss{w}_g\gamma_g(y)-x^*\mathbbmss{v}_g\gamma_g(x)\|
    	\leq \|(\mathbbmss{w}_g^*-1)y\|
    	+\|y^*\gamma_g(y)-x^*\mathbbmss{v}_g\gamma_g(x)\|
    	<2\varepsilon.
    \end{aligned}
    \]
    Thus $(\psi,\mathbbmss{v})$ is contained in $(\Phi,\mathbbmss{w})$
    at infinity in the sense of \cite[Definition~3.5]{GS}.
    Parts~(i) and~(iv) of \cite[Lemma 3.11]{GS} now show that
    $(\Phi,\mathbbmss{w})$ absorbs $(\psi,\mathbbmss{v})$.

    Now suppose that $A=D^\dagger$. Since $\psi^\dagger(d)=\psi(d)$ for all $d\in D$, applying the previous case to $(\psi^\dagger,\mathbbmss{v})$ gives a unitary $w\in\M(I)$ satisfying
    $\Ad(\pi_I(w))\cdot((\rho|_D,\mathbbm{1})\oplus(\pi_I)_*(\psi,\mathbbmss{v}))=(\rho|_D,\mathbbm{1})$.
    Moreover, if $(\Phi,\mathbbmss{w})$ lifts $(\rho|_D,\mathbbm{1})$, then
    $(\Phi^\dagger,\mathbbmss{w})$ lifts $(\rho,\mathbbm{1})$. Since $\Phi^\dagger(d)=\Phi(d)$
    for all $d\in D$, the path implementing absorption for the unital extensions also implements
    $(\Phi,\mathbbmss{w})\oplus(\psi,\mathbbmss{v})\sim_{\mathrm{asymp}}(\Phi,\mathbbmss{w})$.
\end{proof}

\subsection{The trace kernel extension}

We will apply \autoref{prop:abstractabsorption} to separable subextensions of trace kernel
extensions. Since fullness does not pass to an arbitrary separable subextension, we use
\autoref{lem:fullness-subextension} to choose a countable set in the quotient and include
lifts of its matrix coefficients when applying \autoref{prop:hulls}.

For positive elements $a,b$ in a
C*-algebra $A$, we say that $a$ is \emph{Cuntz subequivalent} to $b$, written
$a\precsim b$, if there is a sequence $(d_n)_{n\in\N}$ in $A$ satisfying
$\lim_{n\to\infty}\|d_n^*bd_n-a\|=0$. We refer the reader to
\cite[Section 2]{GP} for background on Cuntz subequivalence and strict comparison. Note that if $a\precsim b$ and $a$ is full, then $b$ is full too.
The following easy observation will be needed to deduce fullness.

\begin{lma}\label{lem:countable-comparison}
Let $A$ be a separable C*-algebra. Then there is a sequence
$(x_n)_{n\in\N}$ of nonzero positive elements of $A$ such that for every
nonzero $x\in A_+$ there is $n\in\N$ with $x_n\precsim x$.
\end{lma}
\begin{proof}
    Choose en enumeration $(d_j)_{j\in\N}$ of a countable dense subset in $A_+$, and enumerate the
    nonzero elements of $\{(d_j-r)_+\colon j\in\N,\ r\in\Q,\ r>0\}$ as
    $(x_n)_{n\in\N}$. Given $x\in A_+\setminus\{0\}$, choose $j\in \N$ and $r\in \Q_+$ such that $\|d_j-x\|<r<\|d_j\|$.
    Then $(d_j-r)_+\ne0$ and thus $(d_j-r)_+\precsim x$ by \cite[Lemma 2.5]{GP}.
\end{proof}

\begin{lma}\label{lem:fullness-subextension}
Let $A$ be a nonzero separable C*-algebra, let $B$ be a C*-algebra, let
$\Psi\colon A\to\M(B)$ be a homomorphism, and let $(p_m)_{m\in\N}$ be projections
in $B$. Suppose that for every nonzero $x\in A_+$ there are $m,r\in\N$ and
$y_1,\ldots,y_r\in p_mBp_m$ satisfying
\begin{equation}\label{eq:fullness-witness}
\sum_{j=1}^r y_j^*p_m\Psi(x)p_my_j=p_m.
\end{equation}
Then there is a countable subset $Y\subseteq\bigcup_{m\in\N}p_mBp_m$ with the
following properties.
\begin{enumerate}
\item The algebra $C^*(Y)$ contains $p_m$ and $p_m\Psi(A)p_m$
for all $m\in\N$.
\item Let $C$ be a unital C*-algebra, and let
$\mu\colon C^*(Y)\to C$ and $\rho\colon A\to C$ be homomorphisms.
If every $\mu(p_m)$ is full in $C$ and
\begin{equation}\label{eq:fullness-compression}
\mu(p_m\Psi(a)p_m)=\mu(p_m)\rho(a)\mu(p_m)
\end{equation}
for all $a\in A$ and all $m\in\N$, then $\rho$ is full.
\end{enumerate}
\end{lma}
\begin{proof}
    Use \autoref{lem:countable-comparison} to choose positive elements $x_n\in A_+$
    such that for every $x\in A_+$ there is $n\in\N$ with $x_n\precsim x$.
    For each $n\in\N$, choose $m_n,r_n\in\N$ and $y^{(n)}_1,\ldots,y^{(n)}_{r_n}\in p_{m_n}Bp_{m_n}$ satisfying \eqref{eq:fullness-witness} for $x_n$. Let $S\subseteq A$ be a countable dense subset, and set
    \[
    Y=\{y^{(n)}_j\colon n\in\N,\ 1\leq j\leq r_n\}
    \cup\{p_m,p_m\Psi(a)p_m\colon m\in\N,\ a\in S\}.
    \]
    Given $\mu$ and $\rho$ as in (2), fix $n\in\N$ and abbreviate $m=m_n$, $r=r_n$, and $y_j=y^{(n)}_j$ for $j=1,\ldots, r$.
    Since $p_my_j=y_j$ for all $j=1,\ldots,r$, we have
    \[
    \sum_{j=1}^r\mu(y_j)^*\rho(x_n)\mu(y_j)
    \overset{\eqref{eq:fullness-compression}}{=}
    \mu\Big(\sum_{j=1}^r y_j^*p_m\Psi(x_n)p_my_j\Big)
    \overset{\eqref{eq:fullness-witness}}{=}\mu(p_m).
    \]
    Since $\mu(p_m)$ is full, so is $\rho(x_n)$. Finally, given $x\in A_+$,
    choose $n$ such that $x_n\precsim x$. Then $\rho(x_n)\precsim\rho(x)$,
    and therefore $\rho(x)$ is full, as desired.
\end{proof}

We denote the standard matrix units of $M_2$ by $e_{j,k}$, for $j,k=1,2$. For convenience, we will use a superscript $(2)$ on a map or action to denote its tensor product with $\id_{M_2}$.
For an ideal $I$ in a unital C*-algebra $E$, we will use the usual multiplication homomorphism $\mu\colon E\to M(I)$ and Busby map $\overline{\mu}\colon E/I\to Q(I)$.

\begin{prop}\label{prop:traceabsorption}
Let $G$ be a countable group, let $B$ be a simple, separable, unital, stably finite,
nuclear, $\mathcal{Z}$-stable C*-algebra, and let $\beta\colon G\to\Aut(B)$
be amenable and strongly outer. Let $A$ be a simple, separable, unital, nuclear C*-algebra, let
$\alpha\colon G\to\Aut(A)$ be an action, and let
$\theta\colon(A,\alpha)\to(B^\infty,\beta^\infty)$ be a unital equivariant homomorphism. Let
$\widetilde{\theta}\colon A\to B_\infty$ be a unital equivariant completely positive lift for $\theta$, and let
$C_0\subseteq B_\infty$ be a separable subset. Then there is a separable $G$-invariant
unital subalgebra $E\subseteq B_\infty$ containing $C_0\cup\widetilde{\theta}(A)$ such that, with $I=E\cap J_B$, we have the following properties.
\begin{enumerate}
\item The ideal $I$ is $\mathcal{Z}$-stable.
\item The action $\gamma\colon G\to\Aut(I)$ induced by $\beta_\infty$ is amenable and strongly stable.
\item Define
$\kappa\colon A\to\Ca(I^{(2)})$ by $\kappa(a)=\begin{psmallmatrix}
	\overline{\mu}\circ\theta)(a) & 0 \\ 0 & 0
\end{psmallmatrix}\oplus0$ for all $a\in A$,
and let $(\psi,\mathbbmss{v})\colon(A,\alpha)\to(\M(I^{(2)}),\gamma^{(2)})$ be a
cocycle representation. Then there is a unitary $w\in\U(\M(I^{(2)}))$ satisfying
\[
\Ad(\pi_{I^{(2)}}(w))\cdot
\bigl((\kappa,\mathbbm{1})\oplus(\pi_{I^{(2)}})_*(\psi,\mathbbmss{v})\bigr)=(\kappa,\mathbbm{1}).
\]
\item Every cocycle representation
$(\Phi,\mathbbmss{w})\colon(A,\alpha)\to(\M(I^{(2)}),\gamma^{(2)})$
lifting $(\kappa,\mathbbm{1})$ satisfies
$(\Phi,\mathbbmss{w})\allowbreak\oplus(\psi,\mathbbmss{v})\allowbreak\sim_{\mathrm{asymp}}(\Phi,\mathbbmss{w})$.

\end{enumerate}

Finally, let $A_0$ be a separable unital nuclear C*-algebra, let
$\alpha_0\colon G\to\Aut(A_0)$ be an action, and let $i_0\colon(A_0,\alpha_0)\to(A,\alpha)$ be a
unital equivariant embedding. Set $\kappa_0=\kappa\circ i_0$. Then every cocycle lift of $(\kappa_0,\mathbbm{1})$ is absorbing (see \autoref{def:absorption-prelim}). 
\end{prop}
\begin{proof}
    For each finite set $L\subseteq G$, apply \autoref{lem:markers} to $(B,\beta)$ and
    $\widetilde\theta(A)$ to obtain a positive contraction $b_L\in B_\infty\cap\widetilde\theta(A)'$
    satisfying the following conditions.
    \begin{enumerate}
    \item[(i)] With $\overline{b}_L=q_{B_\infty}(b_L)\in B^\infty$ and for $\tau\in T(B^\infty)$,
    the spectral measure $\mu_L$ of $\overline{b}_L$ with respect to $\tau$ has full support on $[0,1]$
    and is independent of $\tau$.
    \item[(ii)] We have $\mu_L(\{1\})>0$, and in particular,
$\inf_{m\in\N}\inf_{\tau\in T_\infty(B)}\tau(\overline{b}_L^{\,m})>0$.

    \item[(iii)] For all distinct $k,\ell\in L$, we have
    $\beta_{\infty,k}(b_L)\beta_{\infty,\ell}(b_L)=0$.
    \item[(iv)] For all $\tau\in T(B^\infty)$, all $a\in A$, and all $f\in C([0,1])$, we have
    \[
    \tau(f(\overline{b}_L)\theta(a))=\Bigl(\int_{[0,1]}f\,d\mu_L\Bigr)\tau(\theta(a)).
    \]
    \end{enumerate}
    Set $C=(C_0((0,1])\otimes A^\dagger)^\dagger$, and note that the unital
    extension of $\theta\oplus0\colon A\to M_2(B^\infty)$ to $A^\dagger$ is
    injective. Using that $A^\dagger\cong A\oplus\C$, we will identify
    \[
    C\cong\bigl\{(\xi_A,\xi_{\C})\in C([0,1],A)\oplus C([0,1])\colon
    \xi_A(0)=\xi_{\C}(0)1_A\bigr\}.
    \]
    Since $\overline{b}_L$ commutes with $\theta(A)$, there is a unital homomorphism
    $\Theta_L\colon C([0,1])\otimes A\to B^\infty$ defined by
    $\Theta_L(f\otimes a)=f(\overline{b}_L)\theta(a)$ for all $f\in C([0,1])$ and all $a\in A$.
    Define a unital homomorphism $\Psi_L\colon C\to M_2(B^\infty)$ by
    \[
    \Psi_L(\xi_A,\xi_{\C})=
    \begin{pmatrix}\Theta_L(\xi_A)&0\\0&\xi_{\C}(\overline{b}_L)\end{pmatrix}
    \]
    for all $(\xi_A,\xi_{\C})\in C$.

    \begin{claim}
    For every nonzero $\xi\in C_+$, the element $\Psi_L(\xi)$ is full in $M_2(B^\infty)$. In particular, $\Psi_L$ is faithful.
    \end{claim}
    \begin{claimproof}
    We have
    \begin{equation}\label{eq:fullness-traces}
    (\tau\circ\Theta_L)(f\otimes a)
    \stackrel{\mathrm{(iv)}}{=}\Bigl(\int_{[0,1]}f\,d\mu_L\Bigr)\tau(\theta(a))
    \end{equation}
    for all $f\in C([0,1])$, all $a\in A$, and all $\tau\in T_\infty(B)$.
    For $\xi=(\xi_A,\xi_\C)\in C_+$ with $\xi\neq 0$, set
    $a_\xi=\int_{[0,1]}(\xi_A(t)+\xi_\C(t)1_A)\,d\mu_L(t)$.
    Then $a_\xi$ is positive, and it is not zero by (i). Moreover, since
every trace on $A$ is faithful, the minimum
    $\delta:=\min_{\sigma\in T(A)}\sigma(a_\xi)$ is positive. Denote the unnormalized
    trace on $M_2$ by $\operatorname{Tr}_2$. For $\tau\in T_\infty(B)$, we get
    \[
    (\operatorname{Tr}_2\otimes\tau\otimes\operatorname{Tr})(\Psi_L(\xi))
    \overset{\eqref{eq:fullness-traces}}{=}(\tau\circ\theta)(a_\xi)\geq\delta>0.
    \]
    Since the convex hull of $T_\infty(B)$ is weak-$*$ dense in
    $T(B^\infty)$ by \autoref{rem:tracial-completions}, we have
    $\overline{\delta}:=\inf_{\tau\in T(B^\infty)}(\tau\otimes\operatorname{Tr}_2)(\Psi_L(\xi))>0$. 
    Find $n\in\N$ with $n\overline{\delta}> 2\|\psi_L(\xi)\|$. Since $M_2(B^\infty)$ has strict comparison by part~(ii) of \cite[Proposition 6.3]{CGSTW}, we have $1_{M_2(B^\infty)}\precsim \Psi_L(\xi)^{\oplus n}$. It follows that
    $\Psi_L(\xi)$ is full, as desired.
    \end{claimproof}

    For each finite $L\subseteq G$ and each nonzero $x\in C_+$, the claim
    gives $y_1,\ldots,y_r\in M_2(B^\infty)$ with $\sum_{j=1}^r y_j^*\Psi_L(x)y_j=1$.
    Apply \autoref{lem:fullness-subextension} to $\Psi_L\colon C\to M_2(B^\infty)$
    with $p_m=1$ for all $m$ to choose a countable set $Y_L\subseteq M_2(B^\infty)$ as in its conclusion.
    Let $\widetilde{Y}_L\subseteq M_2(B_\infty)$ be a countable subset satisfying $q^{(2)}_{B_\infty}(\widetilde{Y}_L)=Y_L$, and denote by $\widehat{Y}_L\subseteq B_\infty$ all matrix coefficients of elements of $\widetilde{Y}_L$. Set 
    \[S=C_0\cup\widetilde{\theta}(A)\cup \bigcup_{L\subseteq G \mbox{ finite}}\widehat{Y}_L\cup\{b_L\}.\] 
    Use \autoref{prop:hulls} to find a separable $G$-invariant
    unital subalgebra $E\subseteq B_\infty$ containing $S$ such that $I=E\cap J_B$
    is $\mathcal Z$-stable and $\gamma=\beta_\infty|_I$ is strongly stable, thus proving (1) and (2).

    Set $\rho=\mu\circ\widetilde{\theta}\colon A\to M(I)$ and let $\varphi\colon A^\dagger\to\M(I^{(2)})$ be the unital equivariant completely positive map given by
    \[
    \varphi(a+\lambda1_{A^\dagger})=\begin{psmallmatrix}
    	\rho&0 \\ 0 &0\end{psmallmatrix}^\dagger(a+\lambda1_{A^\dagger})=
    \begin{pmatrix}\rho(a)&0\\0&0\end{pmatrix}
    +\lambda1_{\M(I^{(2)})}
    \]
    for all $a\in A$ and all $\lambda\in\C$. Then $\pi_{I^{(2)}}\circ\varphi=\rho$. For finite $L\subseteq G$, set
    \[
    b=\begin{pmatrix}\mu(b_L)&0\\0&\mu(b_L)\end{pmatrix}
    \in\M(I^{(2)})\cap\varphi(A^\dagger)'.
    \]
    Then $\gamma_k^{(2)}(b)\gamma_\ell^{(2)}(b)=0$ for all $k,\ell\in L$
    with $k\ne\ell$. Consider the homomorphism
    $\rho_b\colon C_0((0,1])\otimes A^\dagger\to\Ca(I^{(2)})$, given by
    \[
    \rho_b(f\otimes a)=f(\pi_{I^{(2)}}(b))\,\pi_{I^{(2)}}(\varphi(a))=f(\pi_{I^{(2)}}(b))\,\rho(a)
    \]
    for all $f\in C_0((0,1])$ and all $a\in A^\dagger$. 

    \begin{claim}
    	The map $\rho_b^\dagger$ is full.
     \end{claim}
    \begin{claimproof}
    By the choice of $S$, we have
    $\Psi_L(C)\subseteq C^*(Y_L)\subseteq M_2(q_{B_\infty}(E))$, and the unital extension of $\rho_b$ is
    $\rho_b^\dagger=\overline\mu^{(2)}\circ\Psi_L\colon C\to\Ca(I^{(2)})$. Since $\overline\mu^{(2)}(1)=1$ and $\rho_b^\dagger=\overline\mu^{(2)}\circ\Psi_L$, \autoref{lem:fullness-subextension} applied to $\overline\mu^{(2)}$ on $C^*(Y_L)$ and $\rho_b^\dagger$ shows that $\rho_b^\dagger$ is full.\end{claimproof}
    
    Parts (3) and (4) now follow from \autoref{prop:abstractabsorption}.

    For the last assertion in the statement, note that $i_0^\dagger\colon A_0^\dagger\to A^\dagger$ is an embedding. Tensoring with $C_0((0,1])$ and taking forced unitizations gives an embedding
    \[
    J\colon(C_0((0,1])\otimes A_0^\dagger)^\dagger
    \to (C_0((0,1])\otimes A^\dagger)^\dagger.
    \]
    Note that if $c\in\Big(\big(C_0((0,1])\otimes A_0^\dagger\big)^\dagger\Big)_{\!+}$ is
    nonzero, then $J(c)\ne0$, so $\rho_b^\dagger(J(c))$ is full. Thus $\rho_b\circ(\id_{C_0((0,1])}\otimes i_0^\dagger)$ is unitizably full.
    Moreover, $b$ commutes with $(\varphi\circ i_0^\dagger)(A_0^\dagger)$
    and satisfies $\gamma_k^{(2)}(b)\gamma_\ell^{(2)}(b)=0$ for all
    $k,\ell\in L$ with $k\ne\ell$. Since
    $\pi_{I^{(2)}}(\varphi(i_0(a)))=\kappa_0(a)$ for all $a\in A_0$, \autoref{prop:abstractabsorption} gives a unitary
    $w_0\in\M(I^{(2)})$ satisfying
    \[
    \Ad(\pi_{I^{(2)}}(w_0))\cdot
    \big((\kappa_0,\mathbbm{1})\oplus(\pi_{I^{(2)}})_*(\psi_0,\mathbbmss{v}_0)\big)=(\kappa_0,\mathbbm{1}).
    \]
    By the last assertion of \autoref{prop:abstractabsorption} applied to the same maps, every cocycle representation lifting $(\kappa_0,\mathbbm{1})$ absorbs
    $(\psi_0,\mathbbmss{v}_0)$, as desired.
\end{proof}

\subsection{Relative lifting and uniqueness}\label{sec:lifting}

In this subsection, we will use the last assertion in \autoref{prop:traceabsorption} to lift homomorphisms through
$q_{B_\infty}\colon B_\infty\to B^\infty$, with a prescribed lift on a subalgebra; see \autoref{thm:relative-subalgebra}.

\begin{prop}\label{lem:equivariantCP}
Let $G$ be a countable group, let $(A,\alpha)$ and $(B,\beta)$ be unital $G$-C*-algebras, and assume that $B$ has traces and that $\beta$ is amenable. Let $\theta\colon(A,\alpha)\to(B^\infty,\beta^\infty)$
be a unital equivariant homomorphism with separable image. Then $\theta$ has a unital equivariant completely positive
lift to $B_\infty$.
\end{prop}
\begin{proof}
    Apply \autoref{prop:prelim-sigmaideal} with
    $D=\C1_{B_\infty}$ to obtain an equivariant completely
    positive contractive order zero map $\psi\colon A\to B_\infty$ satisfying
    $q_{B_\infty}\circ\psi=\theta$ and $1-\psi(1)\in J_B$.
    Set $e=1-\psi(1)$, and fix a state $\lambda$ on $A$.
    Denote by $\widetilde{\beta}$ the diagonal action on $\ell^2(G,B)$, given by $(\widetilde\beta_g\xi)(s)=\beta_g(\xi(g^{-1}s))$ for all $\xi\in\ell^2(G,B)$ and all $g,s\in G$.
    Since $B$ is unital and $\beta$ is amenable, \cite[Theorem~3.2]{OzawaSuzuki} gives finitely supported contractions $\xi_n\in\ell^2(G,B)$ such that $\lim_{n\to\infty}\langle\xi_n,\xi_n\rangle=1$ and $\lim_{n\to\infty}\|\widetilde{\beta_g}(\xi_n)-\xi_n\|=0$ for every $g\in G$. Averaging $\lambda$ against the vectors $\xi_n$ as in
    \cite[proof of Proposition~4.1]{OzawaSuzuki} gives a unital
    equivariant completely positive map $\eta\colon A\to B_\infty$. Since $e$ is fixed and belongs to $J_B$, the map
    $\Theta\colon A\to B_\infty$ given by  $\Theta(a)=\psi(a)+e^{1/2}\eta(a)e^{1/2}$ for all $a\in A$, is a unital equivariant completely positive lift of $\theta$.
\end{proof}

To use the isomorphism $\Ext^{G,\mathrm{t}}(A,I)\cong\KK_1^G(A,I)$ from \autoref{prop:prelim-thomsen} in the
proofs of \autoref{thm:relative-subalgebra} and \autoref{thm:realization},
we need to know that the twisted extensions constructed there represent
invertible classes. In both cases, the cocycle is trivial, and the
following result allows us to deduce invertibility from the existence
of an equivariant completely positive contractive lift for the homomorphism.

The nonequivariant case of the next proposition is contained in
\cite[Theorem~15.7.1]{Blackadar}, and we will only describe the 
modification needed in our setting.

\begin{prop}\label{lem:invertibleextension}
Let $G$ be a countable group, let $(A,\alpha)$ and $(I,\gamma)$ be separable $G$-C*-algebras, with $\gamma$ strongly
stable. Let $\psi\colon A\to\Ca(I)$ be an equivariant homomorphism.
If $\psi$ admits an equivariant completely positive contractive lift
$L\colon A\to\M(I)$, then the class of the twisted extension $(\psi,\mathbbm{1})$ is invertible and thus belongs to $\Ext^{G,\mathrm{t}}(A,I)$.
\end{prop}

   \begin{proof}
   Following \cite[Exercise~13.7.2(b)--(d)]{Blackadar}, write the
   Stinespring module of the unital extension
   $L^\dagger\colon A^\dagger\to\M(I)$ as $I\oplus\mathcal E$,
   identifying $I$ with $1_{A^\dagger}\otimes I$. Since $L^\dagger$
   is equivariant, the diagonal action on $A^\dagger\odot I$ extends
   to $I\oplus\mathcal E$. This action agrees with $\gamma$ on the first summand by construction, and makes the Stinespring representation
   equivariant.
   Equip $\mathcal E\oplus\ell^2(I)$ with the induced action $\gamma'$,
   using $\gamma$ on each coordinate of $\ell^2(I)$. Use
   \cite[Theorem~13.6.2]{Blackadar} and part~(3) of
   \autoref{prop:strong-stability} to choose a Hilbert $I$-module unitary
   $U\colon\mathcal E\oplus\ell^2(I)\to I$, and define a $\gamma$-cocycle
   $\mathbbmss{v}\colon G\to\U(\M(I))$ by
   \[
   \mathbbmss{v}_g=U\circ\gamma'_g\circ U^*\circ\gamma_g^{-1}
   \]
for all $g\in G$. Extend the Stinespring representation of $A$ by zero on $\ell^2(I)$, and conjugate by $\id_I\oplus U$ to obtain a cocycle representation
\[
\Big(
\begin{psmallmatrix} \rho_{1,1} & \rho_{1,2} \\
\rho_{2,1} & \rho_{2,2} \end{psmallmatrix},\begin{psmallmatrix} 1 & 0 \\
0 & \mathbbmss{v} \end{psmallmatrix}
\Big) \colon (A,\alpha)\to \big(\M(I)^{(2)}, \gamma^{(2)}\big).\] 
As in the proof of
   \cite[Theorem~15.7.1]{Blackadar}, the homomorphism $\rho$ lifts
   $\begin{psmallmatrix} \psi & 0 \\
   0 & \pi_I\circ\rho_{2,2} \end{psmallmatrix}$. Using the invariant
   isometries defining the Cuntz sum to identify $I\oplus I$ with $I$,
   we conclude that $(\psi,\mathbbm{1})\oplus(\pi_I\circ\rho_{2,2},\mathbbmss{v})$
   is split, as desired.
\end{proof}

We recall the pullback description of an extension, which we will use in
\autoref{thm:relative-subalgebra}. Let $A$ be a C*-algebra and let
$I\subseteq A$ be an ideal. Set $B=A/I$ with quotient map $q_I\colon A\to B$, and write $\mu\colon A\to\M(I)$ for the homomorphism given by left
multiplication, and $\overline{\mu}\colon B\to\Ca(I)$ for the Busby map.
Then the following diagram is commutative:
\[
\begin{tikzcd}
	0\arrow[r]& I\arrow[r]\arrow[d,equal]&A\arrow[r,"q_I"]\arrow[d,"\mu"]&B\arrow[r]\arrow[d,"\overline\mu"]&0\\
	0\arrow[r]& I\arrow[r]&\M(I)\arrow[r,"\pi_I"']&\Ca(I)\arrow[r]&0.
\end{tikzcd}
\]
Let
$M(I)\times_{Q(I)} B=\{(m,b)\in\M(I)\oplus B\colon\pi_I(m)=\overline{\mu}(b)\}$ be the associated pullback,
endowed with the induced diagonal action of $G$.
By \cite[Example 15.3.2(a)]{Blackadar}, the map $\Psi\colon A\to M(I)\times_{Q(I)} B$
given by $\Psi(a)=(\mu(a),q_I(a))$ for all $a\in A$, is an equivariant
isomorphism.

We now prove a relative lifting theorem with a prescribed lift on a
subalgebra. A prescribed lift on the scalars ensures unitality, and we will also need to prescribe a left inverse on the image of an embedding when proving classification.

\begin{prop}\label{thm:relative-subalgebra}
Let $G$ be a countable group, let $B$ be a simple, separable, unital, stably finite,
nuclear, $\mathcal{Z}$-stable C*-algebra, and let $\beta\colon G\to\Aut(B)$
be amenable and strongly outer. Let $A_0,A_1$ be separable unital nuclear C*-algebras,
with $A_1$ simple, let
$\alpha_i\colon G\to\Aut(A_i)$ be actions for $i=0,1$, and let
$\varphi\colon(A_0,\alpha_0)\to(A_1,\alpha_1)$ be a unital equivariant embedding. Suppose that for every separable $\mathcal Z$-stable C*-algebra $I$ and every amenable, strongly
stable action $\gamma\colon G\to\Aut(I)$, precomposition with $\varphi$ induces an isomorphism
\[
\KK_j^G(\varphi)\colon\KK_j^G(A_1,I)\to\KK_j^G(A_0,I)
\]
for $j=0,1$.
Let $\theta\colon(A_1,\alpha_1)\to(B^\infty,\beta^\infty)$ and
$\psi_0\colon(A_0,\alpha_0)\to(B_\infty,\beta_\infty)$ be unital equivariant homomorphisms
such that $q_{B_\infty}\circ\psi_0=\theta\circ \varphi$, as in the diagram
\[
\begin{tikzcd}
A_0 \arrow[r,"\psi_0"] \arrow[d,"\varphi"'] & B_\infty \arrow[d,"q_{B_\infty}"] \\
A_1 \arrow[ur,dashed,"\psi"] \arrow[r,"\theta"']  & B^\infty .
\end{tikzcd}
\]
Then the following hold.
\begin{enumerate}
\item There is a unital equivariant homomorphism
$\psi\colon(A_1,\alpha_1)\to(B_\infty,\beta_\infty)$ satisfying
$q_{B_\infty}\circ\psi=\theta$ and $\psi\circ \varphi=\psi_0$.
\item If $\psi$ and $\psi'$ are two maps as in (1), then there is a unitary
$u\in\U(1+J_B)^{\beta_\infty}$ commuting with $\psi_0(A_0)$ such that $\Ad(u)\circ\psi=\psi'$.
\end{enumerate}
\end{prop}
\begin{proof}
    For (1), use \autoref{lem:equivariantCP} to choose a unital equivariant
    completely positive lift $L$ of $\theta$. Apply \autoref{prop:traceabsorption}
    to find a separable, $G$-invariant unital subalgebra $E\subseteq B_\infty$ containing $\psi_0(A_0)\cup L(A_1)$, and satisfying the conclusion of said 
    proposition.
    Set $D=M_2(E)$ and $I=M_2(E\cap J_B)$, with induced action $\gamma$ on $I$, and denote the multiplication and Busby maps for $I\subseteq D$ by $\mu$ and
    $\overline{\mu}$, respectively. Set 
    \[\Theta=\overline{\mu}\circ 
   \begin{psmallmatrix}
   	\theta & 0 \\ 0 & 0
   \end{psmallmatrix} \colon A_1\to Q(I), \ \mbox{ and } \ 
   \Psi_0=\mu\circ \begin{psmallmatrix}
   	\psi_0 & 0 \\ 0 & 0
   \end{psmallmatrix}\colon A_0\to M(I).
    \]

    \begin{claim}
    There is an absorbing cocycle representation
    $S_0\colon(A_1,\alpha_1)\to(\M(I),\gamma)$ lifting $(\Theta,\mathbbm{1})$.
    \end{claim}
    \begin{claimproof}
    Since $\mu\circ \begin{psmallmatrix}
    	L & 0 \\ 0 & 0
    \end{psmallmatrix}$ is an equivariant completely positive lift
    of $\Theta$, the twisted extension $(\Theta,\mathbbm{1})$ is invertible by
    \autoref{lem:invertibleextension}. Since $\pi_I\circ\Psi_0=\Theta\circ \varphi$ on $A_0$, injectivity of
    $\KK_1^G(\varphi)$ and \autoref{prop:prelim-thomsen} give $[(\Theta,\mathbbm{1})]=0$.
    Using \autoref{prop:traceabsorption}, we deduce that
    $(\Theta,\mathbbm{1})$ absorbs every split twisted extension up to strong unitary equivalence and that
    every cocycle representation lifting $(\Theta,\mathbbm{1})$ is absorbing. The claim now follows from
    \autoref{cor:absorbing-extension-lift}.
    \end{claimproof}

    \begin{claim}
    There is a unital equivariant lift $\psi\colon A_1\to B_\infty$ of $\theta$ satisfying $\psi\circ \varphi=\psi_0$.
    \end{claim}
    \begin{claimproof}
    By \autoref{prop:prelim-cuntz}, precomposition with $\varphi$ also induces
    an isomorphism
    \[
    \Pcal^G(\varphi)\colon\Pcal^G(A_1,I)\to\Pcal^G(A_0,I).
    \]
    Apply
    part~(1) of \autoref{prop:range-uniqueness}
    to choose an absorbing cocycle representation $S_1=(\Phi,\mathbbmss{w})$
    satisfying
    \[
    [S_1,S_0]=-\Pcal^G(\varphi)^{-1}\big([S_0\circ \varphi,(\Psi_0,\mathbbm{1})]\big).
    \]
    Then $S_1$ also lifts $(\Theta,\mathbbm{1})$. Moreover,  
    \[
    [S_1\circ \varphi,(\Psi_0,\mathbbm{1})]
    =\Pcal^G(\varphi)[S_1,S_0]+[S_0\circ \varphi,(\Psi_0,\mathbbm{1})]=0.
    \]
    In particular, the pair
    $(S_1\circ \varphi,(\Psi_0,\mathbbm{1}))$ is anchored and has zero KK$^G$-class.
    Moreover, the representations $S_1\circ \varphi$ and $(\Psi_0,\mathbbm{1})$ are absorbing
    by the assertion about $A_0$ in \autoref{prop:traceabsorption}. By
    part~(2) of \autoref{prop:range-uniqueness}, there is a path
    $U\colon[0,\infty)\to\U(1+I)$ satisfying
    \begin{equation}\label{eq:relative-path}
    \lim_{t\to\infty}\|U_t\Phi(\varphi(a))U_t^*-\Psi_0(a)\|=0
    \quad\text{and}\quad
    \lim_{t\to\infty}\|U_t\mathbbmss{w}_g\gamma_g(U_t^*)-1\|=0
    \end{equation}
    for all $a\in A_0$ and all $g\in G$.

    Denote the action of $G$ on $D$ by $\delta$. Using the equivariant identification
    \[D\cong \big\{(m,x)\in M(I)\oplus M_2(q(E))\colon \pi_I(m)=\overline{\mu}(x)\big\}\] 
    described before this proposition, define $(\widehat\Phi,\mathbbmss z)\colon(A_1,\alpha_1)\to(D,\delta)$ by
    $\widehat\Phi=\Big(\Phi,\begin{psmallmatrix}
    	\theta & 0 \\ 0 & 0
    \end{psmallmatrix}\Big)$ and $\mathbbmss z=(\mathbbmss w,\mathbbm{1})$.
    Regarding $U_t$ as the unitary $(U_t,1)$ in the
    pullback, we obtain
    \[
    \lim_{t\to\infty}\Big\|U_t\widehat\Phi(\varphi(a))U_t^*-\begin{psmallmatrix}
    	\psi_0(a) & 0 \\ 0 & 0
    \end{psmallmatrix}\Big\|=0
    \quad\text{and}\quad
    \lim_{t\to\infty}\|U_t\mathbbmss{z}_g\delta_g(U_t^*)-1\|=0
    \]
    for all $a\in A_0$ and all $g\in G$. Since $U_t-1\in I$, unitary
    representatives of $U_t$ in $M_2(B)$ converge to $1$ in uniform
    $2$-norm, and a diagonal argument gives a unitary $u\in\U(1+M_2(J_B))$ satisfying
    \begin{equation}\label{eq:relative-exact}
    u\widehat\Phi(\varphi(a))u^*=\begin{psmallmatrix}
    	\psi_0(a) & 0 \\ 0 & 0
    \end{psmallmatrix}
    \quad\text{and}\quad
    u\mathbbmss{z}_g\beta_{\infty,g}^{(2)}(u^*)=1
    \end{equation}
    for all $a\in A_0$ and all $g\in G$. Taking $a=1$ gives
    $u\widehat\Phi(1)u^*=e_{1,1}$. Identifying the corner $e_{1,1}M_2(B_\infty)e_{1,1}$ with $B_\infty$, define a unital homomorphism $\psi\colon A_1\to B_\infty$ by $\psi(a)=e_{1,1}u\widehat\Phi(a)u^*e_{1,1}$ for all $a\in A_1$.
    Then \eqref{eq:relative-exact}
    shows that $\psi\circ \varphi=\psi_0$ and that $\psi$ is equivariant.
    Since $q_{B_\infty}^{(2)}(u)=1$ and $q_{B_\infty}^{(2)}\circ\widehat\Phi=\begin{psmallmatrix}
    	\theta & 0 \\ 0 & 0
    \end{psmallmatrix}$,
    we also have $q_{B_\infty}\circ\psi=\theta$.
    \end{claimproof}

    For (2), apply \autoref{prop:traceabsorption} to find a separable, $G$-invariant unital subalgebra $E\subseteq B_\infty$ containing $\psi'(A_1)\cup \psi(A_1)$ and satisfying the conclusion of said proposition. Set $D=M_2(E)$ and $I=M_2(E\cap J_B)$,
    and denote by $\mu\colon D\to\M(I)$ and $\overline\mu\colon D/I\to\Ca(I)$
    the multiplication and Busby maps, respectively.
    
   Note that the cocycle representations
    $T=\Big(\mu\circ \begin{psmallmatrix}
    	\psi & 0 \\ 0 & 0
    \end{psmallmatrix},\mathbbm{1}\Big)$ and $T'=\Big(\mu\circ \begin{psmallmatrix}
    \psi' & 0 \\ 0 & 0
    \end{psmallmatrix},\mathbbm{1}\Big)$ form
    a Cuntz pair. Since Both lift $\Theta$,
    it follows from part~(4) of \autoref{prop:traceabsorption} that $T$ and $T'$ are absorbing, and the pait $(T,T')$ is clearly anchored.
    
    Now $\psi\circ\varphi=\psi'\circ\varphi=\psi_0$, so
    $T\circ\varphi=T'\circ\varphi$. In particular,
    \[
    \KK^G(\varphi)\big([T,T']\big)=[T\circ\varphi,T'\circ\varphi]=0
    \quad\text{in}\ \KK^G(A_0,I). 
    \]
    By the choice of $E$, the ideal $I$ is separable and $\mathcal Z$-stable
    and its induced action is strongly stable. Since $\KK^G(\varphi)$ is injective, we deduce that $[T,T']=0$ in
    $\KK^G(A_1,I)$.
    
    Applying part~(2) of \autoref{prop:range-uniqueness}
    we obtain a norm-continuous path $w\colon [0,\infty)\to\mathcal{U}(1+I)$ with $w_0=1$ and satisfying $\lim_{t\to\infty} \Ad(w_t)\circ T=T'$.
    Since the cocycles in $T$ and $T'$ are trivial, we get
    $\|\beta_{\infty,g}^{(2)}(w_t)-w_t\|\to0$ for all $g\in G$.
    Note that for each $a\in A_1$, the difference $w_t\begin{psmallmatrix}
    	\psi(a) & 0 \\ 0 & 0
    \end{psmallmatrix}w_t^*-\begin{psmallmatrix}
    \psi'(a) & 0 \\ 0 & 0
    \end{psmallmatrix}$ belongs to
    $I$, on which $\mu$ is isometric, so that the norm of this difference goes to zero.
    A diagonal argument now gives a unitary
    $v\in\U(1+M_2(J_B))^{\beta_\infty^{(2)}}$ satisfying $\Ad(v)\circ \begin{psmallmatrix}
    	\psi & 0 \\ 0 & 0
    \end{psmallmatrix}=\begin{psmallmatrix}
    \psi' & 0 \\ 0 & 0
    \end{psmallmatrix}$. 
    
    Note that $v$ commutes
    with $e_{1,1}$. Identifying $e_{1,1}M_2(B_\infty)e_{1,1}$ with
    $B_\infty$, we obtain a unitary $u=e_{1,1}ve_{1,1}$ in
    $\U(1+J_B)^{\beta_\infty}$ satisfying $\Ad(u)\circ\psi=\psi'$.
    Thus $\Ad(u)\circ\psi_0=\psi_0$,
    so $u$ commutes with $\psi_0(A_0)$, as desired.
\end{proof}

\section{Maps into tracial ultrapowers}\label{sec:tracial}

The goal of this section is to prove existence and uniqueness results for
equivariant homomorphisms into uniform tracial ultrapowers and sequence
algebras; see \autoref{prop:tracialEU}. We use these results to construct
cocycle conjugacies of the uniform tracial completions in
\autoref{prop:tracialCC} and to define tracial compatibility in
\autoref{def:TC}.

\subsection{Cocycle conjugacy on uniform tracial completions}

For amenable groups, the W*-Rokhlin towers of \cite[Proposition~7.7]{GHV} allow us to average homomorphisms with orthogonal projections. For amenable actions, we will use instead a single partition indexed by a finite subset of $G$. For each of the group elements under consideration, we need the two resulting partitions to agree away from a projection of small uniform $2$-norm, which is the content of the next lemma.

\begin{lma}\label{lem:tracial-towers}
Let $G$ be a countable group, let $A$ be a simple, separable, unital, stably finite,
nuclear, $\mathcal{Z}$-stable C*-algebra, and let
$\alpha\colon G\to\Aut(A)$ be tracially amenable and strongly outer. Let $\omega$ be either $\infty$ or a free ultrafilter on $\N$. Let $S\subseteq A^\omega$ be a separable subset, let $K\subseteq G$
be finite, and let $\varepsilon>0$. Then there are a finite set $F\subseteq G$ and orthogonal projections $p_g\in A^\omega\cap S'$, for $g\in F$, such that, setting $p_g=0$ for $g\notin F$, the following hold:
\begin{enumerate}
\item We have $\sum_{g\in G}p_g=1$;
\item For $g,h,k\in G$, we have $[\alpha^\omega_g(p_h),p_k]=0$;
\item For $k\in K$, the projection $q_k:=1-\sum_{g\in G}p_g\alpha_k^\omega(p_{k^{-1}g})$ satisfies
\begin{equation}\label{eq:tower-boundary}
\|q_k\|_{2,u}^2=\sup_{\tau\in T_\omega(A)}\tau(q_k)<\varepsilon.
\end{equation}
\end{enumerate}
\end{lma}
\begin{proof}
Apply \cite[Lemma~3.1]{GZ} and a reindexing argument to find a unital equivariant homomorphism $\pi\colon C(X)\to A^\omega\cap S'$. Apply \autoref{prop:relative-bernoulli} with a separable selfadjoint $G$-invariant subset of $A_\infty$ containing lifts of dense subsets of $S$ and $\pi(C(X))$ under $p^\omega\circ q_{A_\infty}$ to find, in particular, a unital equivariant homomorphism $\overline{\rho}\colon (\mathcal{R}_{\mathcal{Z}},\overline{\beta}_G)\to (A^\infty,\alpha^\infty)$ as in its statement. Set $\rho=p^\omega\circ\overline{\rho} \colon\mathcal R_{\mathcal Z}\to A^\omega$, and note that the image of $\rho$ commute both with $S$ and $\pi(C(X))$. By \autoref{lem:commuting-traces}, for every $\tau\in T_\omega(A)$ we have
\begin{equation}\label{eq:tower-trace-factor}
\tau(\pi(f)\rho(z))=\tau(\pi(f))\tau_{\mathcal Z}(z)
\end{equation}
for all $f\in C(X)$ and all $z\in\mathcal R_{\mathcal Z}$.

We will borrow an argument from \cite{AngelSpinka} to produce projections
as in the statement in $L^\infty([0,1]^G)$ first. With a slight abuse of notation, we also write $\overline{\beta}_G$ for the Bernoulli shift on 
$L^\infty([0,1]^G)$, and we write $m$ for the Lebesgue measure.

\begin{claim}
For every finitely supported probability measure $\mu\in \mathrm{Prob}(G)$, 
there are projections $e_g(\mu)\in L^\infty([0,1]^G)$, for $g\in G$, with the following properties:
\begin{enumerate}\item[(a)] We have $e_g(\mu)=0$ if $g\notin \supp(\mu)$ and $\sum_{g\in G}e_g(\mu)=1$.
	\item[(b)] For all $g,h\in G$, we have 
	$\overline\beta_{G,h}(e_g(\mu))=e_{hg}(h\cdot \mu)$. 
\item[(c)] If $\nu\in \mathrm{Prob}(G)$ is also finitely supported, then
for all $g\in G$ we have
\begin{equation}\label{eq:tower-partition-overlap}
	\|e_g(\mu)-e_g(\nu)\|_{2}^2
	\leq \int_{[0,1]^G}\Big(1-\sum_{h\in G}e_h(\mu)e_h(\nu)\Big)dm
	\leq \|\mu-\nu\|_1.
\end{equation}
\end{enumerate}
\end{claim}
\begin{claimproof}
Let $\mu\in\mathrm{Prob}(G)$ be a finitely supported probability
measure, and set $F_\mu=\supp(\mu)$.
For $g\in G$, define a subset $B_g(\mu)\subseteq [0,1]^G$ by setting $B_g=\emptyset$ if $g\notin F_\mu$, and otherwise  
\[
B_g(\mu)=
\Big\{
z=(z_h)_{h\in G}\in[0,1]^G\colon z_g^{1/\mu(\{g\})}>z_h^{1/\mu(\{h\})}
\mbox{ for every }h\in F_\mu\setminus\{g\}\Big\},
\]
when $g\in F_\mu$. It is easy to see that the 
family $\{B_g(\mu)\colon g\in G\}$ is a measurable
partition of $[0,1]^G$ (up to null sets). Given $g\in G$,
set $e_g(\mu)=\mathbbm{1}_{B_g(\mu)}\in L^\infty([0,1]^G)$. Then $e_g(\mu)=0$ if $g\notin F_\mu$ and $\sum_{g\in G}e_g(\mu)=1$, giving (a). Moreover,
since we clearly have 
$h\cdot B_g(\mu)=B_{hg}(h\cdot\mu)$ for all $g,h\in G$,
taking characteristic functions gives~(b).

Let $\nu\in\mathrm{Prob}(G)$ be another finitely supported
probability measure. 
Set 
\[B(\mu,\nu)=\bigcup_{\substack{g\in F_\mu,\ h\in F_\nu, g\neq h}}
\bigl(B_g(\mu)\cap B_h(\nu)\bigr)\subseteq [0,1]^G,\]
and note that
$1-\sum_{h\in G}e_h(\mu)e_h(\nu)=\mathbbm{1}_{B(\mu,\nu)}$.
In particular, this projection dominates $(e_g(\mu)-e_g(\nu))^2$ for
every $g\in G$. For $h\in G$, write $a_h=\mu(\{h\})$ and $b_h=\nu(\{h\})$.
Fix $g\in F_\mu\cap F_\nu$ and $t\in(0,1)$. Then a point
$z=(z_h)_{h\in G}\in[0,1]^G$ with $z_g=t$ belongs to
$B_g(\mu)\cap B_g(\nu)$ exactly when
$z_h<t^{\max\Big\{\frac{a_h}{a_g},\frac{b_h}{b_g}\Big\}}$ for every
$h\in(F_\mu\cup F_\nu)\setminus\{g\}$. Integrating the product of
these interval lengths over $t$ gives
\[
m\big(B_g(\mu)\cap B_g(\nu)\big)
=\Big(\sum_{h\in G}\max\Big\{\frac{a_h}{a_g},\frac{b_h}{b_g}\Big\}\Big)^{-1}.
\]
Set $d=\|\mu-\nu\|_1/2$. By \cite[Proposition~6, equation~(5)]{AngelSpinka},
the sum of these (Lebesgue) measures over $g\in F_\mu\cap F_\nu$ is at least
$1-2d/(1+d)$. We conclude that
\[m\big(B(\mu,\nu)\big)\leq \frac{2d}{1+d}\leq\|\mu-\nu\|_1,\]
proving~(c). 
\end{claimproof}

Fix a trace-preserving, equivariant embedding 
$L^\infty([0,1]^G)\hookrightarrow \mathcal{R}_{\mathcal{Z}}$, which we 
use to regard $L^\infty([0,1]^G)$ as a subalgebra of $\mathcal{R}_{\mathcal{Z}}$.
Use amenability of $G\curvearrowright X$ to choose a finite set
$F\subseteq G$ and a continuous map $\mu\colon X\to\mathrm{Prob}(F)\subseteq \ell^1(G)$ satisfying
\[\sup_{x\in X}\|\mu(x)-k\cdot \mu(k^{-1}\cdot x)\|_1<\varepsilon\] 
for all $k\in K$. For $g\in G$, set
$P_g(x)=e_g(\mu(x))$. By \eqref{eq:tower-partition-overlap}, each
$P_g$ belongs to the algebra $C_\sigma(X,D)$ of bounded $2$-norm
continuous functions from $X\to D$.

By \eqref{eq:tower-trace-factor}, the homomorphism $\Phi\colon C(X, D)\to A^\omega$
given by $\Phi(f\otimes z)=\pi(f)\rho(z)$ satisfies
$\|\Phi(v)\|_{2,u}\leq\sup_{x\in X}\|v(x)\|_{2,\tau_{\mathcal Z}}$.
As in \cite[proof of Proposition~6.7, (6.27)--(6.29)]{CCEGSTW},
$\Phi$ therefore extends to a unital equivariant homomorphism
$C_\sigma(X,D)\to A^\omega$ whose range commutes with $S$.
Set $p_g=\Phi(P_g)$ for $g\in G$, noting that $p_g=0$ if $g\notin F$. 
Then $\sum_{g\in G}p_g=1$ and moreover $[\alpha^\omega_g(p_h),p_k]=0$ for all $g,h,k\in G$ since $C_\sigma(X,D)$ is
abelian. 

Finally, for $k\in K$, let $f_k\in C_\sigma(X,D)$ be given by 
\[f_k(x)=1-\sum_{g\in G}
e_g(\mu(x))e_g(k\cdot \mu(k^{-1}\cdot x))\] 
for all $x\in X$. Then
$q_k=\Phi(f_k)$ and thus \eqref{eq:tower-partition-overlap} gives
$\|q_k\|_{2,u}^2\leq\sup_{x\in X}\|\mu(x)-k\mu(k^{-1}x)\|_1
<\varepsilon$, as required.
\end{proof}

We now use the projections constructed above to obtain an equivariant 
version of the classification \cite[Theorem A (and erratum)]{CETW} of
homomorphisms into uniform tracial ultrapowers by traces by
Castillejos, Evington, Tikuisis, and White.

\begin{thm}\label{prop:tracialEU}
Let $G$ be a countable group, let $A$ be a separable unital nuclear C*-algebra, let $B$ be a simple, separable, unital, stably finite, nuclear, $\mathcal Z$-stable C*-algebra, and let
$\alpha\colon G\to\Aut(A)$ and $\beta\colon G\to\Aut(B)$ be actions, with
$\beta$ tracially amenable and strongly outer. Let $\omega$ be either $\infty$ or a free ultrafilter
on $\N$, so that $B^\omega$ denotes either the uniform tracial sequence algebra or
the uniform tracial ultrapower.
\begin{enumerate}
\item (Existence.) Let $\eta\colon T(B)\to T(A)$ be an equivariant continuous affine map.
Then there exists a unital equivariant homomorphism $\varphi\colon A\to B^\omega$ such that
$\tau\circ\varphi=\eta(\tau|_B)$ for every $\tau\in T_\omega(B)$.
\item (Uniqueness.) Let $(\varphi_0,\mathbbmss{u}_0),(\varphi_1,\mathbbmss{u}_1)
\colon(A,\alpha)\to(B^\omega,\beta^\omega)$ be unital cocycle morphisms
such that $\tau\circ\varphi_0=\tau\circ\varphi_1$ for every
$\tau\in T_\omega(B)$. Then there is a unitary
$w\in B^\omega$ satisfying
\[
\Ad(w)\cdot(\varphi_0,\mathbbmss{u}_0)
=(\varphi_1,\mathbbmss{u}_1).
\]
If $\varphi_0$ and $\varphi_1$ agree on a subalgebra $A_0\subseteq A$,
then $w$ commutes with every element in $\varphi_0(A_0)$. If $\mathbbmss{u}_0=\mathbbmss{u}_1=1$, then $w$ is $G$-invariant.
\end{enumerate}
\end{thm}
\begin{proof}
(1). Define $\widehat\eta\colon T(B^\infty)\to T(A)$ by
$\widehat\eta(\tau)=\eta(\tau|_B)$ for all $\tau\in T(B^\infty)$, and 
apply \cite[Theorem A and erratum]{CETW} to obtain a homomorphism
$\varphi_0\colon A\to B^\infty$ satisfying
$\tau\circ\varphi_0=\eta(\tau|_B)$ for all $\tau\in T(B^\infty)$.
Since every limit trace vanishes on the projection $1-\varphi_0(1)$, we have $\varphi_0(1)=1$.
When $\omega$ is a free ultrafilter, we denote also by $\varphi_0\colon A\to B^\omega$ the composition
of $\varphi_0\colon A\to B^\infty$ with the quotient map $B^\infty\to B^\omega$.
For $g\in G$, set $\psi_g=\beta_g^\omega\circ\varphi_0\circ\alpha_{g^{-1}}\colon A\to B^\omega$, and note that $\tau\circ\psi_g=\tau\circ\varphi_0$ for every $\tau\in T(B^\omega)$. Applying \cite[Theorem~A, footnote~1, and erratum]{CETW}, for each $g\in G$ choose a unitary $v_g\in B^\omega$ such that $\psi_g=\Ad(v_g)\circ\varphi_0$. Let $S\subseteq B^\omega$ be the separable $G$-invariant subalgebra generated by $\varphi_0(A)$ and the unitaries $v_g$, for $g\in G$.

Fix a finite $K\subseteq G$ and $\varepsilon>0$, and choose $F\subseteq G$ and projections $p_g\in B^\omega\cap S'$, for $g\in F$ as in \autoref{lem:tracial-towers}. Define a unital homomorphism $\varphi_\varepsilon\colon A\to B^\omega$ by $\varphi_\varepsilon(a)=\sum_{h\in F}p_h\psi_h(a)$ for all $a\in A$. Using that $p_h$ commutes with $v_h$ for every $h\in F$ at the first step, we get
\begin{equation}\label{eq:tower-average-trace}
\tau(\varphi_\varepsilon(a))
=\sum_{h\in F}\tau(p_h\varphi_0(a))
=\tau(\varphi_0(a))=\eta(\tau|_B)(a)
\end{equation}
for all $a\in A$ and all $\tau\in T_\omega(B)$. For $k\in K$ and $h\in G$,
using that $\beta_g^\omega\circ\psi_{g^{-1}h}=\psi_h\circ\alpha_g$ we deduce that 
\[ p_h\beta_k^\omega(p_{k^{-1}h})\Big(\beta_k^\omega\circ\varphi_\varepsilon-
\varphi_\varepsilon\circ\alpha_k\Big)=0.    
\]
Let $q_k=1-\sum_{h\in G}p_h\alpha_k^\omega(p_{k^{-1}h})$ be the projection in \autoref{lem:tracial-towers}.
Since $q_k$ acts as a unit on $\beta_k^\omega(\varphi_\varepsilon(a))-\varphi_\varepsilon(\alpha_k(a))$, we have
\[
\|\beta_k^\omega(\varphi_\varepsilon(a))-\varphi_\varepsilon(\alpha_k(a))\|_{2,u}
\leq 2\|a\|\sup_{\tau\in T_\omega(B)}\tau(q_k)^{1/2}
\overset{\eqref{eq:tower-boundary}}{\leq}2\|a\|\sqrt{\varepsilon}
\]
for all $a\in A$ and all $k\in K$.
Use \cite[Theorem 3.10]{CE} to choose completely positive contractive maps
$\varphi_{\varepsilon,n}\colon A\to B$, for all $n\in\N$, satisfying
$[(\varphi_{\varepsilon,n}(a))_{n\in\N}]=\varphi_\varepsilon(a)$
for all $a\in A$.
Fix $a\in A$. For $n\in\N$, compactness of $T(B)$ allows us to find $\tau_n\in T(B)$ such that 
\[|\tau_n(\varphi_{\varepsilon,n}(a))-\eta(\tau_n)(a)|=\max_{\tau\in T(B)}|\tau(\varphi_{\varepsilon,n}(a))-\eta(\tau)(a)|\]
Suppose first that $\omega$ is a free ultrafilter, and let $\sigma\in T_\omega(B)$ be
the limit trace associated to $(\tau_n)_{n\in\N}$. Since $\sigma|_B=\lim_{n\to\omega}\tau_n$,
continuity of $\eta$ gives
\[
\lim_{n\to\omega}\sup_{\tau\in T(B)}
\big|\tau(\varphi_{\varepsilon,n}(a))-\eta(\tau)(a)\big|
=\big|\sigma(\varphi_\varepsilon(a))-\eta(\sigma|_B)(a)\big|
\overset{\eqref{eq:tower-average-trace}}{=}0.
\]
for all $a\in A$. When $\omega=\infty$, the same computation applies to the limit trace
defined by $(\tau_n)_{n\in\N}$ along every free ultrafilter. 
Finally, a diagonal argument over finite subsets of $G$ and $A$ now gives a unital equivariant homomorphism $\varphi\colon A\to B^\omega$ inducing $\eta$, as desired.

(2). Since $B$ is exact and $\mathcal Z$-stable, the convex hull of $T_\infty(B)$ is weak-$*$ dense in $T(B^\infty)$ by \autoref{rem:tracial-completions}. When $\omega$ is a
free ultrafilter, \cite[Theorem 8]{Ozawa} gives weak-$*$ density of
the limit traces in $T(B_\omega)$, and thus the limit traces are weak-$*$ dense in $T(B^\omega)$ as well. In either case, the assumption
in the uniqueness part of the statement gives $\tau\circ\varphi_0=\tau\circ\varphi_1$ for all
$\tau\in T(B^\omega)$. Apply
\cite[Theorem A, footnote 1, and erratum]{CETW} to obtain a unitary
$u\in B^\omega$ satisfying $u\varphi_0(a)u^*=\varphi_1(a)$ for all
$a\in A$. For $g\in G$, define a map $T_g\colon B^\omega\to B^\omega$ by
$T_g(b)=\mathbbmss{u}_{1,g}\beta_g^\omega(b)\mathbbmss{u}_{0,g}^*$ for all
$b\in B^\omega$. Then the cocycle identities give $T_g\circ T_h=T_{gh}$ for all
$g,h\in G$, and covariance of $(\varphi_j,\mathbbmss{u}_j)$, for $j=0,1$, gives
$T_g(u)\varphi_0(a)=\varphi_1(a)T_g(u)$ for all $g\in G$ and all $a\in A$.

Let $K\subseteq G$ be a finite subset and let $\varepsilon>0$, and denote by $S$ the
smallest $\beta^\omega$-invariant C*-subalgebra of $B^\omega$ containing $u$, the unitaries $\mathbbmss{u}_{j,g}$ for $j=0,1$ and all $g\in G$, and the sets $\varphi_j(A)$ for $j=0,1$.
Use \autoref{lem:tracial-towers} to find a finite subset $F\subseteq G$ and projections $p_g\in B^\omega\cap S'$, for $g\in F$, as in the conclusion of said lemma, and set $p_g=0$ for $h\notin F$.
Using that each $T_g(u)$ is a unitary in $S$ intertwining $\varphi_0$ and
$\varphi_1$, one checks that the unitary
$w_\varepsilon=\sum_{g\in F}p_gT_g(u)\in B^\omega$ satisfies $w_\varepsilon\varphi_0(a)w_\varepsilon^*=\varphi_1(a)$ for
all $a\in A$. For $k\in K$ and $g\in G$, set $r_{k,g}=p_g\beta_k^\omega(p_{k^{-1}g})$. Since the projections $p_g$ and their translates commute with $S$, the identity $T_k\circ T_{k^{-1}g}=T_g$ gives
\[
r_{k,g}T_k(w_\varepsilon)=r_{k,g}T_g(u)=r_{k,g}w_\varepsilon.
\]
For $k\in K$, the projection $q_k$ in part~(3) of \autoref{lem:tracial-towers} is $q_k=1-\sum_{g\in G}r_{k,g}$.
Since $(1-q_k)(T_k(w_\varepsilon)-w_\varepsilon)=0$ for all $k\in K$, we have
\[
\|T_k(w_\varepsilon)-w_\varepsilon\|_{2,u}
\leq 2\sup_{\tau\in T_\omega(B)}\tau(q_k)^{1/2}
\overset{\eqref{eq:tower-boundary}}{\leq}2\sqrt{\varepsilon}.
\]

A diagonal argument (increasing $K$ and decreasing $\ep$) now gives a unitary $w\in B^\omega$
satisfying
\[
w\varphi_0(a)w^*=\varphi_1(a)
\quad\text{and}\quad w\mathbbmss{u}_{0,g}\beta_g^\omega(w^*)=\mathbbmss{u}_{1,g}
\]
for all $a\in A$ and all $g\in G$.
If $\varphi_0|_{A_0}=\varphi_1|_{A_0}$, then $w$ automatically commutes with
$\varphi_0(A_0)$, and if $\mathbbmss{u}_0=\mathbbmss{u}_1=1$, then
$w\beta_g^\omega(w^*)=1$ for all $g\in G$, so $w$ is $G$-invariant.
\end{proof}

Next, we use \autoref{prop:tracialEU} to obtain cocycle conjugacies of the
uniform tracial completions. Recall (see \autoref{Subs:TrCompl}) that if $A$ is a C*-algebra with traces, then $\mathcal M_A$ denotes the completion of $A$
on bounded sets for the uniform $2$-norm associated with $T(A)$, and that we identify traces on $A$ with their extensions to $\mathcal M_A$.

\begin{prop}\label{prop:tracialCC}
Let $G$ be a countable group, and let $A$ and $B$ be simple, separable, unital, stably
finite, nuclear, $\mathcal Z$-stable C*-algebras. Let $\alpha\colon G\to\Aut(A)$ and $\beta\colon
G\to\Aut(B)$ be tracially amenable and strongly outer actions, and let $h\colon T(B)\to T(A)$ be an equivariant affine
homeomorphism.
Then there exists a cocycle conjugacy $(\Theta,\mathbbmss{w})\colon(\mathcal M_A,\alpha)\to(\mathcal M_B,\beta)$
such that $(\tau\circ\Theta)|_A=h(\tau)$ for all $\tau\in T(B)$.
\end{prop}
\begin{proof}
    For $D=A,B$, the pair $(\mathcal M_D,T(D))$ is an amenable factorial tracially
    complete C*-algebra of type $\mathrm{II}_1$ with complemented partitions
    of unity and property $\Gamma$ by \cite[Corollary 4.10,
    Propositions 5.17 and 5.22, and Theorem 1.4]{CCEGSTW}.
    Apply part~(ii) of \cite[Theorem 9.13]{CCEGSTW} to obtain an
    isomorphism $\Lambda\colon \mathcal M_A\to \mathcal M_B$ satisfying
    $(\tau\circ\Lambda)|_A=h(\tau)$ for all $\tau\in T(B)$.
    Use part~(1) of \autoref{prop:tracialEU} to find a unital equivariant homomorphism
    $\varphi\colon A\to B^\infty$ such that
    $\tau\circ\varphi=h(\tau|_B)$ for all $\tau\in T_\infty(B)$.
    Define $\lambda\colon A\to B^\infty$ by
    $\lambda(a)=\Lambda(a)\in \mathcal M_B\subseteq B^\infty$ for all $a\in A$.
    Since $\lambda$ and $\varphi$ induce the same map on traces,
    we can apply \cite[Theorem A and erratum]{CETW} to find a unitary $v\in B^\infty$ such that
    $v\Lambda(a)v^*=\varphi(a)$ for all $a\in A$.
    Use \cite[Corollary 7.12]{CCEGSTW} to find a sequence $(v_n)_{n\in\N}$ of unitaries in $\mathcal M_B$ representing $v$, and define $\varphi_n\colon A\to \mathcal M_B$ by
    $\varphi_n(a)=v_n\Lambda(a)v_n^*$ for all $a\in A$ and all $n\in\N$.
    Then $[(\varphi_n)_{n\in\N}]=\varphi$ in $B^\infty$, and we have
    \[
    \tau(\varphi_n(a))=h(\tau)(a)
    \quad\text{and}\quad
    \lim_{n\to\infty}\|\beta_g(\varphi_n(a))-\varphi_n(\alpha_g(a))\|_{2,u}=0
    \]
    for all $a\in A$, all $g\in G$, and all $\tau\in T(B)$.

\begin{claim}
    Let $F$ be a finite subset of the unit ball of $A$, let $K\subseteq G$
be finite, and let $\varepsilon>0$. 
Then there exists
$n_0\in\N$ such that for all $m,n\geq n_0$ there is a
unitary $z\in\mathcal{U}(\mathcal M_B)$ satisfying
\[
	\max_{a\in F}\|z\varphi_m(a)z^*-\varphi_n(a)\|_{2,u}<\varepsilon
	\quad\text{and}\quad
	\max_{g\in K}\|\beta_g(z)-z\|_{2,u}<\varepsilon.
\]
\end{claim}
\begin{claimproof}
In order to reach a contradiction,
    suppose that there are increasing sequences $(m_k)_{k\in\N}$ and
    $(n_k)_{k\in\N}$ such that no unitary $z\in \mathcal M_B$ satisfies
    \[
    \max_{a\in F}\|z\varphi_{m_k}(a)z^*-\varphi_{n_k}(a)\|_{2,u}<\varepsilon
    \quad\text{and}\quad
    \max_{g\in K}\|\beta_g(z)-z\|_{2,u}<\varepsilon
    \]
    for any $k\in\N$.
    Define $\psi_0,\psi_1\colon A\to B^\infty$ by
    $\psi_0(a)=[(\varphi_{m_k}(a))_{k\in\N}]$ and
    $\psi_1(a)=[(\varphi_{n_k}(a))_{k\in\N}]$ for all $a\in A$.
    Both maps are equivariant and satisfy
    $\tau\circ\psi_0=\tau\circ\psi_1=h(\tau|_B)$ for
    all $\tau\in T_\infty(B)$, so by part~(2) of \autoref{prop:tracialEU}
    there is a unitary $z\in(B^\infty)^{\beta^\infty}$ with
    $z\psi_0(a)z^*=\psi_1(a)$ for all $a\in A$.
    Use \cite[Corollary 7.11]{CCEGSTW} to find a sequence
    $(z_k)_{k\in\N}$ of unitaries in $\mathcal M_B$ representing $z$.
    Then
    \[
    \lim_{k\to\infty}\|z_k\varphi_{m_k}(a)z_k^*-\varphi_{n_k}(a)\|_{2,u}=0
    \quad\text{and}\quad
    \lim_{k\to\infty}\|\beta_g(z_k)-z_k\|_{2,u}=0
    \]
    for all $a\in A$ and all $g\in G$, contradicting the choice of $m_k$ and $n_k$, and proving the claim.\end{claimproof} 

    Choose increasing sequences $(F_k)_{k\in\N}$ of finite subsets of the
    unit ball of $A$ with dense union and $(K_k)_{k\in\N}$ of finite
    subsets of $G$ with union $G$.
    Use the claim above to find increasing indices
    $n_k$ and unitaries $z_k\in \mathcal M_B$ satisfying
    \[
    \max_{a\in F_k}\|z_k\varphi_{n_{k+1}}(a)z_k^*-\varphi_{n_k}(a)\|_{2,u}
    <\frac{1}{2^k}
    \quad\text{and}\quad
    \max_{g\in K_k}\|\beta_g(z_k)-z_k\|_{2,u}<\frac{1}{2^k}.
    \]
    Set $w_1=1$ and $w_{k+1}=w_kz_k$ for all $k\in\N$.
    Define a cocycle morphism $(\theta,\mathbbmss{u})\colon (A,\alpha)\to (\mathcal M_B,\beta)$ by setting
    \[
    \theta(a)=\lim_{k\to\infty}w_k\varphi_{n_k}(a)w_k^*
    \quad\text{and}\quad
    \mathbbmss{u}_g=\lim_{k\to\infty}w_k\beta_g(w_k^*)
    \]
for all $a\in A$ and all $g\in G$, with limits taken in the uniform $2$-norm. Since $\theta$ induces the surjection $h\colon
    T(B)\to T(A)$, the homomorphism $\theta$ is isometric for the uniform $2$-norm and therefore
    extends to a homomorphism $\theta\colon\mathcal M_A\to\mathcal M_B$. 
  
    Apply part~(1) of \autoref{prop:tracialEU} to $h^{-1}$ to obtain a unital equivariant
    homomorphism $\psi\colon B\to A^\infty$ satisfying
    $\sigma\circ\psi=h^{-1}(\sigma|_A)$ for all $\sigma\in T_\infty(A)$.
    Since $\psi$ is isometric
    for the uniform $2$-norms, it extends to a homomorphism $\psi\colon \mathcal M_B\to A^\infty$.

    \begin{claim}
    Let $F_A\subseteq(\mathcal M_A)_1$, let $F_B\subseteq(\mathcal M_B)_1$ and $K\subseteq G$ be
    finite sets, and let $\varepsilon>0$. Then there are a unitary $v\in \mathcal M_B$ and contractions $c_b\in \mathcal M_A$, for $b\in F_B$, such that
    \begin{enumerate}[label=\textup{(\roman*)}]
    \item $\|v\theta(a)v^*-\theta(a)\|_{2,u}<\varepsilon$ for all $a\in F_A$.
    \item $\|v\mathbbmss{u}_g\beta_g(v^*)-\mathbbmss{u}_g\|_{2,u}<\varepsilon$ for all $g\in K$.
    \item $\|v\theta(c_b)v^*-b\|_{2,u}<\varepsilon$ for all $b\in F_B$.
    \end{enumerate}
    \end{claim}
    \begin{claimproof}
    Note that if a limit trace $\tau\in T_\infty(B)$ is represented by a sequence $(\tau_n)_{n\in\N}$,
    then $\tau\circ\theta^\infty$ is represented by $(h(\tau_n))_{n\in\N}$. Since $\psi$ induces $h^{-1}$, the maps
    $\psi\circ\theta|_A$ and $\theta^\infty\circ\psi|_B$ agree on limit
    traces with $\iota^\infty_A\colon A\to A^\infty$ and $\iota^\infty_B\colon B\to B^\infty$, respectively.
    Apply part~(2) of \autoref{prop:tracialEU} first to $(\psi\circ\theta|_A,\psi(\mathbbmss{u}))$ and $(\iota^\infty_A,\mathbbm{1})$, and then to
    $(\theta^\infty\circ\psi|_B,\mathbbmss{u})$ and $(\iota^\infty_B,\mathbbm{1})$, to obtain
    unitaries $z\in A^\infty$ and $w\in B^\infty$ satisfying
    \begin{equation}\label{eq:tracial-sequence-compositions}
    \begin{aligned}
    z\psi(\theta(x))z^*&=x      &\quad\text{and}\quad&
    z\psi(\mathbbmss{u}_g)\alpha_g^\infty(z^*)=1,\\
    w\theta^\infty(\psi(y))w^*&=y &\quad\text{and}\quad&
    w\mathbbmss{u}_g\beta_g^\infty(w^*)=1
    \end{aligned}
    \end{equation}
    for all $x\in \mathcal M_A$, all $y\in \mathcal M_B$, and all $g\in G$.
    Set $W=w\theta^\infty(z)^*\in \mathcal M_B^\infty$, and note that
    $W^*yW=\theta^\infty(z\psi(y)z^*)$ for all $y\in \mathcal M_B$ by \eqref{eq:tracial-sequence-compositions}.
    Taking $y=\theta(x)$ gives $W^*\theta(x)W=\theta(x)$ for all $x\in \mathcal M_A$.
    By covariance of $\theta$, we have
    \[
    \begin{aligned}
    W\mathbbmss{u}_g\beta_g^\infty(W^*)
      =w\theta^\infty(z^*\alpha_g^\infty(z))\mathbbmss{u}_g\beta_g^\infty(w^*)
      \overset{\eqref{eq:tracial-sequence-compositions}}{=}
      w\theta^\infty(\psi(\mathbbmss{u}_g))w^*
      \overset{\eqref{eq:tracial-sequence-compositions}}{=}\mathbbmss{u}_g
    \end{aligned}
    \]
    for all $g\in G$. Apply \cite[Corollary 7.12]{CCEGSTW} to $W$ to obtain unitaries $v_k\in \mathcal M_B$, for $k\in\N$,
    representing $W$. For each $b\in F_B$, choose contractions $c_{b,k}\in \mathcal M_A$, for $k\in\N$,
    representing $z\psi(b)z^*$. Since $F_A$, $F_B$ and $K$ are finite, the
    preceding identities give the inequalities in the statement with $v=v_k$ and
    $c_b=c_{b,k}$ for sufficiently large $k\in\N$.
    \end{claimproof}

    The proof is finished by implementing the same one-sided intertwining argument from the proof of
    \cite[Proposition 4.3 and Remark 4.7]{SCat} in the uniform $2$-norm. We omit the details.
\end{proof}

\subsection{Tracial compatibility in equivariant KK-theory}\label{sec:compatibility}

For a unital
C*-algebra $A$ with traces, we say that unitary $z\in A$ is a \emph{Haar unitary} 
if $\tau(z^k)=0$ for all $k\in\Z\setminus\{0\}$ and all $\tau\in T(A)$.

\begin{lma}\label{lem:haar-logarithm}
	Let $(\mathcal A,T)$ be a tracially complete C*-algebra, let $\mathcal A_0\subseteq \mathcal A$ be a unital subalgebra which is $\|\cdot\|_{2,T}$-closed on bounded sets, and let $z\in\U(\mathcal A_0)$ be a Haar unitary.
	Then there exists $b\in \mathcal A_0$ selfadjoint with $z=e^{ib}$.
\end{lma} 
\begin{proof}
	Let $m$ denote normalized Haar measure on $\T$. 
	Since $\tau(z^k)=0$ for all $k\in\Z\setminus\{0\}$ and all $\tau\in T$, given $f\in C(\T)$ and approximating it with trigonometric polynomials we have  
	$\tau(f(z))=\int_{\T}f\,dm$ for all $\tau\in T$. 
	Using that $\mathcal A_0$ is $\|\cdot\|_{2,T}$-closed
	on bounded sets, \cite[Propositions~3.21 and~3.25]{CCEGSTW} give a
	unital homomorphism $\varphi\colon L^\infty(\T,m)\to\mathcal A_0$
	extending continuous functional calculus at $z$. Let
	$h\in L^\infty(\T,m)$ be given by $h(e^{it})=t$ for $-\pi<t\leq\pi$.
	Then $b=\varphi(h)$ is selfadjoint and satisfies
	$e^{ib}=\varphi(e^{ih})=z$.
\end{proof}

We now construct the algebra in which we will compare the KK$^G$-class with the map on traces.

\begin{nota}\label{nota:Q}
Let $G$ be a countable group, and let $A$ be a unital C*-algebra with $T(A)\ne\emptyset$.
Suppose that $\|\cdot\|_{2,u}$ is a norm on $A$, and let $\alpha\colon G\to\Aut(A)$ be an action. Set
$A_{\mathcal Z}=A\otimes\mathcal Z^{\otimes\N}$ and
$\gamma_A=\alpha\otimes\beta_G^{\otimes\N}$.
For $n\in\N$, identify $A\otimes\mathcal Z^{\otimes n}$ with a
subalgebra of $A\otimes\mathcal Z^{\otimes\N}$ using the inclusion
into the first factors, and set
\[
\mathcal{Q}_A=\overline{\bigcup_{n\in\N}\mathcal M_{A\otimes\mathcal Z^{\otimes n}}}^{\|\cdot\|}
\subseteq \mathcal M_{A_{\mathcal Z}}\subseteq (A_\mathcal{Z})^\infty.
\]
Denote by $\alpha^{\mathcal{Q}}\colon G\to\Aut(\mathcal{Q}_A)$ the induced action, denote by $\lambda_A\colon A\to \mathcal{Q}_A$
the canonical inclusion, and by $j_A\colon A\to A_{\mathcal Z}$ the first-factor embedding.
We abbreviate the quotient map $q_{(A_{\mathcal Z})_\infty}\colon(A_{\mathcal Z})_\infty\to(A_{\mathcal Z})^\infty$ to $q_{A,\mathcal Z}$,
and set $E_A=q_{A,\mathcal Z}^{-1}(\mathcal{Q}_A)\subseteq(A_{\mathcal Z})_\infty$. Since $\iota^\infty(A_{\mathcal Z})\subseteq \mathcal{Q}_A$,
we may also regard $\iota_\infty$ as a map from $A_{\mathcal Z}$ to $E_A$. We also write $q_{A,\mathcal Z}\colon E_A\to \mathcal{Q}_A$ for the restriction of $q_{A,\mathcal{Z}}$ to $E_A$.
\end{nota}

With the notation introduced above, the following diagram commutes:
\[
\begin{tikzcd}[column sep={5.3em,between origins},row sep=3.4em]
 A\arrow[r,hook,"j_A"]\arrow[d,hook]\arrow[drr,hook,"\lambda_A"'{pos=.43}] &
 A_{\mathcal Z}\arrow[r,hook,"\iota_\infty"]\arrow[dr,hook,"\iota^\infty"{pos=.53}] &
 E_A\arrow[rr,hook]\arrow[d,two heads,"q_{A,\mathcal Z}"] &&
 (A_{\mathcal Z})_\infty\arrow[d,two heads,"q_{A,\mathcal Z}"]\\
 \mathcal M_A\arrow[rr,hook] && \mathcal{Q}_A\arrow[r,hook] &
 \mathcal M_{A_{\mathcal Z}}\arrow[r,hook,"\iota^\infty"'] &
 (A_{\mathcal Z})^\infty .
\end{tikzcd}
\]

For a compact convex set $T$, we denote by $\Aff(T)$ the space of continuous
real affine functions on $T$.

\begin{prop}\label{prop:QK}
Let $(\mathcal N,T)$ be a factorial tracially complete C*-algebra of
type $\mathrm{II}_1$ with complemented partitions of unity. For $n\geq0$,
set $T_n=\{\tau\otimes\tau_{\mathcal Z}^{\otimes n}\colon\tau\in T\}$, let $\mathcal N_n$ be the uniform tracial completion of $\mathcal N\otimes\mathcal Z^{\otimes n}$ with respect to $T_n$, and denote by
$\mathcal{Q}_{\mathcal N,T}$ the norm inductive limit of the algebras $\mathcal N_n$ under the
first-factor inclusions. Then $K_0(\mathcal{Q}_{\mathcal N,T})\cong\Aff(T)$ via the trace pairing, and
$K_1(\mathcal{Q}_{\mathcal N,T})=0$.

In particular, if $A$ is a simple, separable, unital, stably finite, nuclear, $\mathcal Z$-stable C*-algebra, then the trace pairing gives 
\[
K_0(\mathcal{Q}_A)\cong\Aff(T(A))
\quad\text{and}\quad K_1(\mathcal{Q}_A)=0.
\]
\end{prop}
\begin{proof}
Note that $\mathcal N_n$ has property $\Gamma$ for all $n\geq1$,
    and hence complemented partitions of unity by
    \cite[Theorem 1.4]{CCEGSTW}. By \cite[Corollary 7.19]{CCEGSTW},
    the trace pairing induces an isomorphism
    $K_0(\mathcal N_n)\to\Aff(T_n)$ for every $n\geq0$.
    Identifying $T_n$ with $T$, the connecting maps induce the identity
    on $\Aff(T)$, and hence the assertion about $K_0$ follows by continuity.

    We now show that $K_1(\mathcal{Q}_{\mathcal N,T})=0$. For this, given $n\in\N$ we
    will show that the natural map $K_1(\mathcal N_n)\to K_1(\mathcal N_{n+1})$ vanishes.
    Fix $m\in\N$ and a unitary $v\in M_m(\mathcal N_n)$. Let $\mathcal R\subseteq M_m(\mathcal N_{n+1})$
    be the diagonal copy of $\mathcal R_{\mathcal Z}$ coming from the
    $(n+1)$-st tensor factor. Endow $\T$ with its normalized Haar measure and choose a unital
    trace-preserving embedding $\rho\colon L^\infty(\T)\to\mathcal R$. Set 
    $z=\rho(\id_{\T})$. Then $z$ is homotopic to $1_\mathcal{R}$ and $\tau_{\mathcal R}(z^k)=0$ for all $k\in\Z\setminus\{0\}$. Since $v$ commutes with $\mathcal R$, \autoref{lem:commuting-traces} gives $\sigma((vz)^k)=\tau_{\mathcal R}(z^k)\sigma(v^k)=0$ for
    all $k\in\Z\setminus\{0\}$ and all normalized matrix traces $\sigma$
    induced by $T_{n+1}$. Apply \autoref{lem:haar-logarithm} to find a selfadjoint element $b\in M_m(\mathcal N_{n+1})$ with $vz=e^{ib}$. Thus
    $[v]=[vz]=[e^{ib}]=0$ in $K_1(\mathcal N_{n+1})$, as desired.
    
    The last assertion follows since $\mathcal{Q}_{\mathcal M_A,T(A)}=\mathcal Q_A$.
\end{proof}

We next show that the class in $\KK^G(A,\mathcal{Q}_B)$ obtained from a cocycle conjugacy
between the actions on $\mathcal M_A$ and $\mathcal M_B$ depends only on its map on traces. In the following proof, when $G$ is torsion-free, the fact that $KK^G(i_\mathcal{Q})$ induces an isomorphism in $\KK^G(A,\cdot)$ follows immediately from 
part~(1) of \autoref{prop:bootstrap}. In order to deal with groups with torsion, we use the continuous W*-Rokhlin property for the restriction of $\overline{\beta}_G$ to finite subgroups to obtain the conclusion; this argument is largely inspired by the proof of 
\cite[Theorem~A]{Gar_continuous_2022}.

\begin{prop}\label{prop:canonicalclass}
Let $G$ be a countable group with the Haagerup property, let $(A,\alpha)$ and $(B,\beta)$ be simple,
separable, unital, stably finite, nuclear, $\mathcal{Z}$-stable $G$-C*-algebras, and
suppose that $A$ satisfies the UCT. Let $h\colon T(B)\to T(A)$ be a continuous affine map, and let
\[(\Theta_0,\mathbbmss{w}_0),(\Theta_1,\mathbbmss{w}_1)\colon(\mathcal M_A,\alpha)\to(\mathcal M_B,\beta)\] 
be cocycle
conjugacies inducing $h$.
Then $[\Theta_0|_A,\mathbbmss{w}_0]=[\Theta_1|_A,\mathbbmss{w}_1]$ in
$\KK^G(A,\mathcal{Q}_B)$.
\end{prop}
\begin{proof}
Set $\Lambda=\Theta_1\circ\Theta_0^{-1}\in\Aut(\mathcal M_B)$. Then 
$\Lambda$ fixes every trace on $\mathcal M_B$ and 
    \begin{equation}\label{eq:sigma-covariance}
    \Lambda\circ\Ad(\mathbbmss{w}_{0,g})\circ\beta_g
    =\Ad(\mathbbmss{w}_{1,g})\circ\beta_g\circ\Lambda
    \end{equation}
    for all $g\in G$.
We will now construct a tracially complete algebra containing $\mathcal M_B$ in which the two cocycle morphisms are unitarily equivalent. Let $\beta_{\Z}$ denote the Bernoulli shift on $\mathcal Z$, and set  \[\delta=\Lambda\otimes\beta_{\Z,1}\in\Aut(\mathcal M_B\otimes\mathcal Z) \ \mbox{ and } \ P=(\mathcal M_B\otimes\mathcal Z)\rtimes_\delta\Z,\] 
with canonical unitary $v\in \mathcal{U}(P)$ implementing $\delta$.
Note that $\delta$ is strongly outer and acts trivially on traces. It follows that the restriction map $r\colon T(P)\to T(B)$ is an affine homeomorphism.

By \cite[Theorem 1.3]{Sato}, we have $\beta_{\Z}\cc\beta_{\Z}\otimes\id_{\mathcal Z}$, and thus $P\cong P\otimes\mathcal Z$. Set $T=T(P)$ and note that $T(\mathcal M_P)=T$ by \autoref{rem:tracial-completions}. Since $P$ is $\mathcal Z$-stable, the von Neumann algebra associated with every trace is of type $\mathrm{II}_1$, and $(\mathcal M_P,T)$ has complemented partitions of unity by \cite[Theorem 1.4]{CCEGSTW}. 

Using \eqref{eq:sigma-covariance} and the fact that $v$ implements $\delta$ in $P$, we have
    \[
    \Ad(\mathbbmss w_{1,g}^*v\mathbbmss w_{0,g})\big((\beta_g\otimes\id_{\mathcal Z})(b\otimes z)\big)
    =\beta_g(\Lambda(b))\otimes\beta_{\Z,1}(z)
    \]
    for all $b\in \mathcal M_B$, all $z\in\mathcal Z$, and all $g\in G$. Using the cocycle identities for $\mathbbmss{w}_0$ and $\mathbbmss{w}_1$, it follows that there is an action $\gamma\colon G\to\Aut(P)$ given by
    \begin{equation}\label{eq:action-on-implementer}
    \gamma_g(b\otimes z)=\beta_g(b)\otimes z
    \quad\text{and}\quad
    \gamma_g(v)=\mathbbmss{w}_{1,g}^*v\mathbbmss{w}_{0,g}
    \end{equation}
    for all $b\in \mathcal M_B$, all $z\in\mathcal Z$, and all $g\in G$. Inside $\mathcal M_P$, we have
    \begin{equation}\label{eq:canonical-homomorphisms}
    v\Theta_0(a)v^*=\Lambda(\Theta_0(a))=\Theta_1(a)
    \end{equation}
    for all $a\in \mathcal M_A$. It follows that
    \begin{equation}\label{eq:canonical-cocycles}
    v\mathbbmss{w}_{0,g}\gamma_g(v^*)
    \overset{\eqref{eq:action-on-implementer}}{=}
    v\mathbbmss{w}_{0,g}\mathbbmss{w}_{0,g}^*v^*\mathbbmss{w}_{1,g}
    =\mathbbmss{w}_{1,g}
    \end{equation}
    for all $g\in G$.
Let $\mathcal{Q}_{\mathcal M_P,T}$ be as in \autoref{prop:QK}. Note that the natural inclusion $i\colon \mathcal M_B\hookrightarrow \mathcal M_P$ preserves the uniform 2-norm and thus induces an
equivariant inclusion $i_{\mathcal{Q}}\colon \mathcal{Q}_B\hookrightarrow \mathcal{Q}_{\mathcal M_P,T}$.
Moreover, by equations \eqref{eq:canonical-homomorphisms} and
\eqref{eq:canonical-cocycles}, we have
\[
KK^G(i_{\mathcal{Q}})\big([\Theta_0|_A,\mathbbmss{w}_0]\big)
=KK^G(i_{\mathcal{Q}})\big([\Theta_1|_A,\mathbbmss{w}_1]\big).
\]
It follows that it suffices to show that $KK^G(i_{\mathcal{Q}}) \colon\KK^G(A,\mathcal{Q}_B)\to\KK^G(A,\mathcal{Q}_{\mathcal M_P,T})$ is injective since, if this is the case, the above identity implies
$[\Theta_0|_A,\mathbbmss{w}_0]=[\Theta_1|_A,\mathbbmss{w}_1]$, as desired. 
The rest of the proof consists in showing that 
$KK^H(i_{\mathcal{Q}})$ is an isomorphism whenever $H$ is a finite subgroup of $G$, and then using induction to deduce the same for $G$. 
We divide the argument into some claims. 

\begin{claim}
Let $H\leq G$ be a finite subgroup. 
Then there are norm-continuous paths
$p_h\colon[0,\infty)\to \mathcal Q_B$ of projections, for $h\in H$, with
$\lim_{t\to\infty}\|[p_h(t),b]\|=0$ for all $h\in H$
and all $b\in Q_{\mathcal M_P,T}$ and such that, for every
$t\in [0,\infty)$ and all $h,k\in H$, we have 
\[
\sum_{h\in H}p_h(t)=1_{\mathcal Q_B} \ \ \mbox{ and } \ \ \beta^{\mathcal Q}_k(p_h(t))=p_{kh}(t).
\]
\end{claim}
\begin{claimproof}
Let $\lambda_H\colon G\to\mathcal{U}(\ell^2(H))$ denote the left regular representation, and let $D=\bigotimes_{n\in\N}B(\ell^2(H))$ denote the UHF-algebra of type $|H|^{\infty}$. By Jones’ theorem, the outer action $\overline{\beta}_G|_H$ on $\mathcal R_{\mathcal Z}$ is conjugate to the weak extension of $\bigotimes_{n\in\N}\operatorname{Ad}(\lambda_H)$ on $D$. 
It follows that there is a unital, equivariant embedding 
$D\hookrightarrow \mathcal Q_B$, and we can choose this embedding
to map the $n$-th tensorial copy of $B(\ell^2(H))$ inside $D$ into the 
$n$-th tensorial copy of $\overline{\beta}_G$ in $\mathcal Q_B$.

Let $p_h\colon [0,\infty)\to D\subseteq \mathcal{Q}_B$, for $h\in H$, be 
the norm-continuous paths constructed in the proof of \cite[Lemma~3.4]{PhiVio_universal_2024}, and note that 
\[
\sum_{h\in H}p_h(t)=1_{\mathcal Q_B} \ \ \mbox{ and } \ \ \beta^{\mathcal Q}_k(p_h(t))=p_{kh}(t).
\]
for all $t\in [0,\infty)$ and all $k,h\in H$. It remains to check centrality 
in $Q_{\mathcal M_P,T}$. 
For every $n\geq 0$ and every $t\in[n,n+1]$, the formula in the proof
of \cite[Lemma~3.4]{PhiVio_universal_2024} shows that $p_h(t)$ belongs to the
subalgebra generated by the $(n+1)$-st and $(n+2)$-nd matrix factors.
Thus $p_h(t)$ commutes with the $n$-th stage of
$\mathcal Q_{\mathcal M_P,T}$ for all $t\geq n$, and since the union of these stages is norm dense in $\mathcal{Q}_{\mathcal M_P,T}$, we conclude that $\lim_{t\to\infty}\|[p_h(t),b]\|=0$ for all $h\in H$ and $b\in \mathcal{Q}_{\mathcal M_P,T}$, proving the claim.
\end{claimproof}

For a subgroup $H\leq G$, let $\mathcal B^H$ denote the full subcategory
of $\KK^H$ consisting of the $H$-C*-algebras whose underlying 
C*-algebra belongs
to the ordinary bootstrap category $\mathcal{B}$. 
We will identify $\mathcal Q_B$ with its image in 
$\mathcal Q_{\mathcal M_P,T}$ throughout.
Note that the $H$-algebras $C\in \mathcal{B}^H$ for which
\[\KK^H(i_{\mathcal{Q}})\colon\KK_*^H(C, \mathcal Q_{B})\to\KK_*^H(C, \mathcal Q_{\mathcal M_P,T})\] 
is an isomorphism form a localizing subcategory since exactness in the
first variable passes to the direct limit over separable $H$-C*-algebras, and this limit commutes with countable products
because the indexing set is countably directed. We write $\mathcal{L}^H$ for this subcategory. 
Since $i_{\mathcal{Q}}$ induces an isomorphism on K-theory by \autoref{prop:QK},
it follows that $\mathcal{L}^{\{1\}}$ contains $\C$ and hence all of $\mathcal B$. 

\begin{claim}
For every finite subgroup $H\leq G$, we have $\mathcal L^H=\mathcal B^H$.
\end{claim}
\begin{claimproof}
Let $H$ act on itself via left translation. With $Q$ denoting either $\mathcal Q_B$ or $\mathcal Q_{\mathcal M_P,T}$, equip $C(H,Q)$ with the diagonal action of $H$, and
denote by $\Delta_Q\colon Q\to C(H,Q)$ the inclusion as constant functions. 
For $t\in [0,\infty)$, let $R_t^Q\colon C(H,Q)\to Q$ be the completely positive contractive map given by 
\[
R_t^Q(f)=\sum_{h\in H}p_h(t)f(h)p_h(t).
\]
Then $R^Q=\big(R_t^Q\big)_{t\in [0,\infty)}$ is an asymptotic equivariant morphism with $R^Q\circ\Delta_Q=\mathrm{id}_Q$.
If $Q_0\subseteq Q$ is a separable $H$-invariant subalgebra containing
the ranges of the paths $p_h$, for $h\in H$, then $R^Q$ gives a $\KK^H$-left inverse
to $\Delta_{Q_0}$ by \cite[Theorem 4.9]{ThomsenAsym}. Since such subalgebras $Q_0$
are cofinal, and $R^{\mathcal Q_{\mathcal M_P,T}}$ restricts to $R^{\mathcal Q_{B}}$, we deduce that for $C\in\mathcal B^H$ the induced
splittings on $\KK_*^H(C,\cdot )$ commute with $i_{\mathcal Q}$. 
Note that 
$\KK_*(C,\mathcal Q_{B})\to\KK_*(C,\mathcal Q_{\mathcal M_P,T})$
is an isomorphism because $C$ belongs to $\mathcal{B}=\mathcal{L}^{\{1\}\}}$.
Using the natural identification $\KK_*^H(C,C(H,Q))\cong \KK_*(C,Q)$ from \cite[equation (19)]{MN}, it follows that for every $C\in\mathcal B^H$, the map
$KK^H(i_{\mathcal Q})\colon\KK_*^H(C,\mathcal Q_{B})\to\KK_*^H(C,\mathcal Q_{\mathcal M_P,T})$ is a retract
of the (nonequivariant) isomorphism $\KK_*(C,\mathcal Q_{B})\to\KK_*(C,\mathcal Q_{\mathcal M_P,T})$ and is
thus itself an isomorphism, as desired.
\end{claimproof}

Finally, note that induction from $H$ to $G$ takes $\mathcal B^H$ into
$\mathcal B^G$. On these categories, joint
restriction to the finite subgroups has the direct sum of the induction
functors as a left adjoint by \cite[equation (20)]{MN}. Since $G$ has the Haagerup property, joint restriction detects zero objects by \cite{HigsonKasparov} and \cite[Theorem~4.7]{MN}, and thus \cite[Theorem 3.22]{MeyerHom} shows that
the algebras $\operatorname{Ind}_H^G C$, with $H$ finite and
$C\in\mathcal B^H$, generate $\mathcal B^G$ as a localizing subcategory.
By the preceding claim and \cite[equation~(20)]{MN}, each of these generators belongs to
$\mathcal L^G$ and hence $\mathcal L^G=\mathcal B^G$. Since $A$ satisfies
the UCT, it follows that $(A,\alpha)$ belongs to $\mathcal L^G$, as desired.
\end{proof}

The previous proposition allows us to define tracial compatibility as follows.

\begin{df}\label{def:TC}
Let $G$ be a countable group with the Haagerup property, let $A$ and $B$ be simple,
separable, unital, stably finite, nuclear, $\mathcal{Z}$-stable C*-algebras, and
suppose that $A$ satisfies the UCT. Let $\alpha\colon G\to\Aut(A)$ and
$\beta\colon G\to\Aut(B)$ be amenable and strongly outer, and let
$h\colon T(B)\to T(A)$ be an equivariant affine homeomorphism. Use \autoref{prop:tracialCC} to choose a
cocycle conjugacy $(\Theta,\mathbbmss{w})\colon(\mathcal M_A,\alpha)\to\allowbreak(\mathcal M_B,\beta)$
such that $(\tau\circ\Theta)|_A=h(\tau)$ for all $\tau\in T(B)$, and define $\theta\colon A\to \mathcal{Q}_B$ by
$\theta(a)=\Theta(a)\in \mathcal M_B\subseteq \mathcal{Q}_B$ for all $a\in A$. We denote by
$\mathfrak t_{\alpha,\beta}(h)$ the class $[\theta,\mathbbmss{w}]$ in $\KK^G(A,\mathcal{Q}_B)$. A class $x\in\KK^G(A,B)$ is said to be \emph{tracially compatible
with $h$} if the canonical inclusion $\lambda_B\colon B\to \mathcal{Q}_B$ satisfies
$(\lambda_B)_*(x)=\mathfrak t_{\alpha,\beta}(h)$.
\end{df}

It is easy to check the class of a
cocycle conjugacy $(A,\alpha)\cc(B,\beta)$ is tracially compatible with the induced map on traces.
We record the relation with the usual pairing between traces and $K$-theory below.

\begin{lma}\label{lem:pairing}
Let $G$ be a countable group with the Haagerup property, let $A$ and $B$ be simple,
separable, unital, stably finite, nuclear, $\mathcal{Z}$-stable C*-algebras, and
suppose that $A$ satisfies the UCT. Let $\alpha\colon G\to\Aut(A)$ and
$\beta\colon G\to\Aut(B)$ be amenable and strongly outer. Let
$h\colon T(B)\to T(A)$ be an equivariant affine homeomorphism, and let
$x\in\KK^G(A,B)$ be tracially compatible with $h$.
Then the following
diagram commutes.
\[
\begin{tikzcd}[column sep=large, row sep=large]
	K_0(A) \arrow[r,"K_0(x)"] \arrow[d,"\rho_A"'] &
	K_0(B) \arrow[d,"\rho_B"] \\
	\Aff(T(A)) \arrow[r,"h^*"'] & \Aff(T(B)).
\end{tikzcd}
\]
\end{lma}
\begin{proof} 
Applying $K_0$ to the equality $(\lambda_B)_*(x)=[\theta,\mathbbmss{w}]$ (which is true by tracial compatibility), we obtain
    $K_0(\lambda_B)\circ K_0(x)=K_0(\theta)$. Using that the pairing map induces an isomorphism $K_0(\mathcal{Q}_B)\cong \Aff(T(B))$ by \autoref{prop:QK}, evaluation at
    $\tau\in T(B)$ gives $\tau_*(K_0(x)(z))=h(\tau)_*(z)$ for all $z\in K_0(A)$, as desired.
\end{proof} 

\section{Classification and consequences}\label{sec:classification-main}

This section contains the main results of this work. In
\autoref{sec:realization}, we realize a compatible equivariant KK-class by a cocycle morphism into the sequence algebra (see
\autoref{thm:realization}). Relative uniqueness, established in
\autoref{prop:regularized-uniqueness}, then allows us to compare this morphism
with its reparameterizations and obtain a cocycle embedding (see
\autoref{prop:reparametrization}). In \autoref{sec:classification}, we
use uniqueness to compare the two compositions in the intertwining with the
canonical inclusions into the sequence algebras, proving \autoref{thm:main} (here
reproduced as \autoref{thm:classification-restated}).

\subsection{Existence of cocycle morphisms}\label{sec:realization}

Let $G$ be a countable group, and let
$\lambda\colon G\to\U(\ell^2(G))$ be its left regular representation. Set
$\mathcal{K}_G=\mathcal{K}(\ell^2(G)\otimes\ell^2(\N))$, endowed with the
action $\operatorname{Ad}(\lambda\otimes1)$. Denote the standard matrix units in $\mathcal{K}_G\cong \mathcal{K}(\ell^2(G\times\N))$ by
$e_{(s,j),(h,k)}$ for all $s,h\in G$ and all $j,k\in\N$.

For a C*-algebra $A$ and an action $\alpha\colon G\to\Aut(A)$, set
$\alpha^\lambda=\alpha\otimes\operatorname{Ad}(\lambda\otimes1)$.
If $F=(\varphi,\mathbbmss{u})\colon(A,\alpha)\to(C,\gamma)$ is a
cocycle morphism, its \emph{regularization} is the equivariant homomorphism
$\varphi^{\mathbbmss{u}}\colon(A\otimes\mathcal{K}_G,\alpha^\lambda)\to
(C\otimes\mathcal{K}_G,\gamma^\lambda)$ given by
\begin{equation}\label{eq:regularization}
\varphi^{\mathbbmss{u}}(a\otimes e_{(s,j),(h,k)})
=\mathbbmss{u}_s^*\varphi(a)\mathbbmss{u}_h
\otimes e_{(s,j),(h,k)}
\end{equation}
for all $a\in A$, all $s,h\in G$, and all $j,k\in\N$.
The \emph{stabilization map} 
\[\mathrm{st}_G\colon \colon\KK^G(A,C)\to\KK^G(A\otimes\mathcal K_G,C\otimes\mathcal K_G)\] 
is the exterior Kasparov product with the identity class of $(\mathcal K_G,\Ad(\lambda\otimes1))$. Note that if $\psi\colon (A,\alpha)\to (C,\gamma)$ is an equivariant homomorphism, then st$_G([\psi])=[\psi\otimes\id_{\K_G}]$. More generally, for cocycle morphisms we have the following.

\begin{lma}\label{lem:regularization-class}
Let $G$ be a countable group, let $A$ be a separable C*-algebra, let $C$ be
a unital C*-algebra, let $\alpha\colon G\to\Aut(A)$ and
$\gamma\colon G\to\Aut(C)$ be actions, and let
$F=(\varphi,\mathbbmss{u})\colon(A,\alpha)\to(C,\gamma)$ be a cocycle
morphism. Then $
\mathrm{st}_G([F])=[\varphi^{\mathbbmss u}]$.
\end{lma}
\begin{proof}
Regard $C^{\mathbbmss{u}}=C$ as a right Hilbert $C$-bimodule with a left action of $A$ given by $\varphi$, and let $G$ act on it by
    $g\cdot\xi=\mathbbmss u_g\gamma_g(\xi)$ for all $g\in G$ and all $\xi\in C^{\mathbbmss{u}}$.
    The cocycle identity for $\mathbbmss u$ implies that $g\cdot(h\cdot \xi)=gh\cdot \xi$, and the
    covariance identity for $(\varphi,\mathbbmss u)$ implies that
    \[ 
    \begin{aligned}
    	g\cdot(\varphi(a)\xi)
    =\mathbbmss{u}_g\gamma_g(\varphi(a))\gamma_g(\xi)
    	=\varphi(\alpha_g(a))\mathbbmss{u}_g\gamma_g(\xi)
    	=\varphi(\alpha_g(a))(g\cdot\xi),
    \end{aligned}
    \]
    so that the left $A$-action
    equivariant. Note that left multiplication by $\varphi(a)$
    is simply the rank-one operator $\theta_{\varphi(a),1_C}\in \mathcal{K}(C^{\mathbbmss{u}})$ for every $a\in A$.
    Taking the exterior product with $[\id_{\mathcal K_G}]$ gives the right Hilbert
    module $C^{\mathbbmss{u}}\otimes\mathcal K_G$ with the left $A$-action $\varphi\otimes\id_{\mathcal K_G}$ and with the $G$-action given by $g\cdot\xi=(\mathbbmss u_g\otimes1)\gamma_g^\lambda(\xi)$ for all $g\in G$ and
    all $\xi\in C^{\mathbbmss{u}}\otimes\mathcal K_G$.

    Let $W\in\M(C\otimes\mathcal K_G)$ be the diagonal unitary with entry
    $\mathbbmss u_s$ at $(s,j)$ for all $s\in G$ and all $j\in\N$. By
    \eqref{eq:regularization}, we have
    $\Ad(W^*)\circ(\varphi\otimes\id_{\mathcal K_G})=\varphi^{\mathbbmss u}$.
    Moreover, the cocycle identity gives
    $\mathbbmss u_g\gamma_g(\mathbbmss u_{g^{-1}s})=\mathbbmss u_s$
    for all $g,s\in G$, and therefore
    $(\mathbbmss u_g\otimes1)\gamma_g^\lambda(W)=W$ for all $g\in G$.
    It follows that
    \[
    \begin{aligned}
    	W^*\big((\varphi\otimes\id_{\mathcal K_G})(x)\xi\big)
    	&= \varphi^{\mathbbmss{u}}(x)W^*\xi
    	\quad\text{and}\\
    	W^*\big((\mathbbmss{u}_g\otimes 1)\gamma_g^\lambda(\xi)\big)
    	&= \gamma_g^\lambda(W^*)\gamma_g^\lambda(\xi)
    	= \gamma_g^\lambda(W^*\xi)
    \end{aligned}
    \]
    for all $x\in A\otimes\mathcal K_G$, all $\xi\in C\otimes\mathcal K_G$,
    and all $g\in G$. Thus left multiplication by $W^*$ implements a unitary
    equivalence from
    $(C^{\mathbbmss{u}}\otimes\mathcal K_G,
    \varphi\otimes\id_{\mathcal K_G},0)$, which represents
    $\mathrm{st}_G([F])$, to
    $(C\otimes\mathcal K_G,\varphi^{\mathbbmss{u}},0)$, which represents
    $[\varphi^{\mathbbmss{u}}]$ by \cite[Definition~6.3]{SCat}. 
\end{proof}

The next lemma verifies the
hypothesis of \autoref{lem:fullness-subextension} for the regularizations
that we use below.

\begin{lma}\label{lem:finite-regular-corner}
Let $A$ be a simple unital C*-algebra, let $N$ be a unital C*-algebra
with nonempty trace space and strict comparison by traces, and let $\theta\colon A\to N$ be a
unital homomorphism. Let $v_s\in \mathcal{U}(N)$ be a unitary, for $s\in G$, and let
$b\in N$ be a positive contraction commuting with $\theta(A)$ and each $v_s$.
Let $\mu$ be a probability measure with full support on $[0,1]$
satisfying
\begin{equation}\label{eq:trace}\tau\big(f(b)\theta(a)\big)=\Big(\int f\,d\mu\Big)\tau(\theta(a))\end{equation} 
for all
$f\in C([0,1])$, all $a\in A$, and all $\tau\in T(N)$.
Set
\[
V=\sum_{s\in G}\sum_{j\in\N}v_s\otimes e_{(s,j),(s,j)}\in\M(N\otimes\mathcal K_G),
\]
where the sum converges strictly, and set
$\psi=\Ad(V^*)\circ(\theta\otimes\id_{\mathcal K_G})$ and
$D=(C_0((0,1])\otimes(A\otimes\mathcal K_G)^\dagger)^\dagger$.
Let $\Psi\colon D\to M_2(\M(N\otimes\mathcal K_G))$ be the unital homomorphism
determined by
\[
\Psi(f\otimes c)=
\begin{pmatrix}f(b)\otimes1&0\\0&f(b)\otimes1\end{pmatrix}
(\psi\oplus0)^\dagger(c)
\]
for $f\in C_0((0,1])$ and $c\in(A\otimes\mathcal K_G)^\dagger$.
Let $(P_m)_{m\in\N}$ be an increasing approximate unit for $\mathcal K_G$ consisting of diagonal projections (so that $P_m$ commutes with $1_N\otimes V$), and set $p_m=\begin{psmallmatrix} 1_N\otimes P_m & 0 \\ 0 & 1_N\otimes P_m\end{psmallmatrix}\in M_2(N\otimes\mathcal K_G)$.
Let $d\in D_+\setminus\{0\}$. Then there are $m,r\in\N$ and
$y_1,\ldots,y_r\in p_mM_2(N\otimes\mathcal K_G)p_m$ such that
$\sum\limits_{j=1}^r y_j^*p_m\Psi(d)p_my_j=p_m$.

Finally, if $A$ is separable, then there is a countable set $Y\subseteq\bigcup\limits_{m\in\N} p_mM_2(N\otimes\mathcal
K_G)p_m$ satisfying parts~(1) and~(2) of \autoref{lem:fullness-subextension} for $\Psi$ and
$(p_m)_{m\in\N}$.
\end{lma}
\begin{proof}
	We write
	$\operatorname{Tr}_2$ for the unnormalized trace on $M_2$.
	
\textbf{Claim:}\emph{ there is $m\in\N$ such that $\min_{\tau\in T(N)} (\tau\otimes\operatorname{Tr}_2)(p_m\Psi(d)p_m)$
		is strictly positive.}
    Let $\pi\colon(A\otimes\mathcal K_G)^\dagger\to\C$ be the canonical
    quotient, and let $f_d\in C([0,1])_+$ be given by
    $f_d(t)=\pi(d(t))$ for all $t\in[0,1]$.  

    Suppose first that $f_d\neq 0$, and take $m=1$. Note that the second diagonal
    entry of $p_1\Psi(d)p_1$ is $f_d(b)\otimes P_1$. Since $\mu$ has
    full support, for every $\tau\in T(N)$ we have
   \[\tau(f_d(b))\stackrel{\eqref{eq:trace}}{=}\int_{[0,1]}f_d\,d\mu>0.\]

    Suppose now that $f_d=0$, so that $d$ belongs to
    $C_0((0,1])\otimes A\otimes\mathcal K_G$. Choose $t_0\in(0,1]$ with
    $d(t_0)\ne0$. Since $(P_m)_{m\in\N}$ is an approximate unit for
    $\mathcal K_G$, there is $m\in\N$ such that
    $(1_A\otimes P_m)d(t_0)(1_A\otimes P_m)\ne0$. Set
    $d_m(t)=(1_A\otimes P_m)d(t)(1_A\otimes P_m)$ for all $t\in[0,1]$.
    Using that $V$ commutes with $1_N\otimes P_m$ and with $b\otimes1$, we obtain
    \[
    (\operatorname{Tr}_2\otimes\tau\otimes\operatorname{Tr})(p_m\Psi(d)p_m)
    \overset{\eqref{eq:trace}}{=}
    \int_{[0,1]}((\tau\circ\theta)\otimes\operatorname{Tr})(d_m(t))\,d\mu(t)
    \]
    for all $\tau\in T(N)$. Since
    $\tau\circ\theta$ is faithful, the integrand is strictly
    positive at $t_0$, and since $\mu$ has full support, the integral is
    strictly positive as well. Since $T(N)$ is compact, this proves the claim.
    \vspace{.2cm}

    Fix $m$ as in the claim. Set $c_0=p_m\Psi(d)p_m\in M_2(N\otimes\K_G)$ and $c=c_0/\|c_0\|$, and write $k=\operatorname{rank}(P_m)\in \N$. The corner
    $C_m=p_mM_2(N\otimes\mathcal K_G)p_m$ is isomorphic to $M_{2k}(N)$ and thus
    has strict comparison by traces.
    Using the claim on this algebra, find $n\in\N$ such that
    $\sigma(c)>\tfrac{2}{n}$ for all $\sigma\in T(C_m)$.
    Applying \cite[Lemma~2.2]{TWW} to $c$, we obtain contractions
    $w_1,\ldots,w_{n^2}\in C_m$ satisfying
    $\sum_{j=1}^{n^2}w_jc_0w_j^*=\|c_0\|p_m$.
    Taking $r=n^2$ and $y_j=\|c_0\|^{-1/2}w_j^*$ for $j=1,\ldots,r$,
    we obtain the desired identity. 
    
    Finally, if $A$ is separable, then $D$ is separable, and applying
    \autoref{lem:fullness-subextension} to $\Psi$ and $(p_m)_{m\in\N}$
    gives the required countable set $Y$.
\end{proof}

For a unital $G$-C*-algebra $(B,\beta)$ for which the uniform tracial seminorm is a norm, we will use the algebras and notation from
\autoref{nota:Q}.
Given a separable $G$-invariant unital subalgebra $E\subseteq E_B$,
set $I=E\cap J_{B_{\mathcal Z}}$ and $Q=q_{B,\mathcal Z}(E)$, and write
\[
\widetilde E=M_2(E\otimes\mathcal{K}_G),\qquad
\widetilde I=M_2(I\otimes\mathcal{K}_G),
\quad\text{and}\quad \widetilde Q=M_2(Q\otimes\mathcal{K}_G).
\]
We will equip these algebras with the induced actions, using the trivial
action on $M_2$, and denote the action on $I$ by $\gamma$ and the
action on $\widetilde I$ by $\widetilde\gamma$.
We write $\mu\colon E\to\M(I)$ for the multiplication homomorphism
associated with $I\subseteq E$, and we will denote the corresponding
multiplication homomorphism and Busby map by
$\widetilde\mu\colon\widetilde E\to\M(\widetilde I)$ and
$\widetilde{\overline\mu}\colon\widetilde Q\to\Ca(\widetilde I)$.

\begin{prop}\label{prop:pullback-absorption}
Let $G$ be a countable group, let $(A,\alpha)$ and $(B,\beta)$ be simple, separable, unital, nuclear $G$-C*-algebras, and suppose that $B$ is stably finite and $\beta$ is amenable. Let
$(\theta,\mathbbmss{w})\colon(A,\alpha)\to(\mathcal M_B,\beta)$ be a unital
cocycle morphism, and let $R\subseteq E_B$ be a separable subset.
Then there exists a separable $G$-invariant unital subalgebra
$E\subseteq E_B$ containing $R$ such that:
\begin{enumerate}[(1)]
\item The ideal $I=E\cap J_{B_{\mathcal Z}}$ is $\mathcal Z$-stable;
\item The induced action $\gamma$ on $I$ is amenable and strongly stable;
\item With $Q=q_{B,\mathcal{Z}}(E)$, we have $\theta^{\mathbbmss{w}}(A\otimes\mathcal{K}_G)\subseteq Q\otimes\mathcal{K}_G$.
\end{enumerate} 

Moreover, set $\kappa=\widetilde{\overline{\mu}}\circ \begin{psmallmatrix}
\theta^{\mathbbmss{w}} & 0 \\
0 & 0
\end{psmallmatrix}\colon A\otimes \K_G \to Q(\widetilde{I})$.
Then every cocycle representation of $(A\otimes\K_G,\alpha^\lambda)$ 
on $(\widetilde{I},\widetilde{\gamma})$ lifting $(\kappa,\mathbbm{1})$ is absorbing. Finally, for every cocycle representation
$S\colon (A\otimes\K_G,\alpha^\lambda)\to
(\M(\widetilde I),\widetilde\gamma)$, there is also a unitary
$u\in\M(\widetilde I)$ such that
\[
\Ad(\pi_{\widetilde I}(u))\cdot
\big((\kappa,\mathbbm{1})\oplus(\pi_{\widetilde I})_*(S)\big)
=(\kappa,\mathbbm{1}).
\]
\end{prop}
\begin{proof}
	Let $D\subseteq B^\infty$ be the $G$-invariant subalgebra generated by the images of $\theta$ and $\mathbbmss{w}$.
    Applying
    \cite[Theorem~3.2]{FGT} to the inclusion $D\hookrightarrow B^\infty$, and passing to a
    diagonal sequence, choose an equivariant completely
    positive contractive lift $T\colon A\otimes\mathcal K_G\to
    B_\infty\otimes\mathcal K_G$ of $\theta^{\mathbbmss{w}}$. Denote by 
  $j_{\mathcal Z}^{(2)}\colon(\mathcal Z,\beta_G)\to (B_{\mathcal Z},\gamma_B)$ 
   the equivariant embedding into the second factor. For each finite set $L_0\subseteq G$, apply the last assertion in \autoref{lem:markers} to obtain a positive
    contraction $d_{L_0}\in\mathcal Z$ whose $L_0$-translates are pairwise
    orthogonal and whose spectral measure $\mu_{L_0}$ with respect to
    $\tau_{\mathcal Z}$ has full support on $[0,1]$ and satisfies
    $\mu_{L_0}(\{1\})>0$. Set $b_{L_0}=j_{\mathcal Z}^{(2)}(d_{L_0})\in B_{\mathcal Z}$, and note that
    $(\gamma_B)_k(b_{L_0})(\gamma_B)_\ell(b_{L_0})=0$ for all distinct
    $k,\ell\in L_0$. Moreover, for $a\in A\otimes\mathcal K_G$, every matrix coefficient of $T(a)$ belongs to the canonical copy of $B_\infty$ in $(B_{\mathcal Z})_\infty$ and hence $T(a)b_{L_0}=b_{L_0}T(a)$.

    Set
    \[
    \mathcal N=\mathcal M_{B\otimes\mathcal Z}\subseteq \mathcal{Q}_B\quad\text{and}\quad
    \overline b_{L_0}=\iota^\infty(b_{L_0})\in1_B\otimes\mathcal Z\subseteq \mathcal N.
    \]
    Let $c$ be a matrix coefficient of an element of $\theta^{\mathbbmss w}(A\otimes\mathcal K_G)$, and note that $c$ belongs to $\mathcal M_B$. Applying \autoref{lem:commuting-traces} to the inclusion $\iota^\infty\circ j_{\mathcal Z}^{(2)}\colon\mathcal Z\to \mathcal N$, we obtain
    \begin{equation}\label{eq:pullback-trace}
    \sigma(f(\overline{b}_{L_0})c)
    \overset{\eqref{eq:commuting-traces}}{=}
    \Bigl(\int_{[0,1]}f\,d\mu_{L_0}\Bigr)\sigma(c)
    \end{equation}
    for all $f\in C([0,1])$ and all $\sigma\in T(\mathcal N)$.
    Set $C=(C_0((0,1])\otimes (A\otimes\mathcal{K}_G)^\dagger)^\dagger$, and write $\varphi\colon(A\otimes\mathcal K_G)^\dagger\to M_2(\M(\mathcal N\otimes\mathcal K_G))$ for the unital extension of 
    $\begin{psmallmatrix}\theta^{\mathbbmss w} & 0 \\ 0 & 0 \end{psmallmatrix}$. For each finite subset $L_0\subseteq G$, let
    $\Psi_{L_0}\colon C\to M_2(\M(\mathcal N\otimes\mathcal{K}_G))$ be the unital
    homomorphism determined by
    \[
    \Psi_{L_0}(f\otimes a)
    =\begin{pmatrix}f(\overline b_{L_0})\otimes1&0\\0&f(\overline b_{L_0})\otimes1\end{pmatrix}\varphi(a)
    \]
    for all $f\in C_0((0,1])$ and all $a\in (A\otimes\mathcal{K}_G)^\dagger$.
    Choose an increasing approximate unit $(P_m)_{m\in\N}$ in $\mathcal K_G$ consisting of finite-rank diagonal projections $P_m\in\mathcal K_G$, and set
    \[
    p_m=\begin{pmatrix}1_{\mathcal N}\otimes P_m&0\\0&1_{\mathcal N}\otimes P_m\end{pmatrix}.
    \]
    Using that $\mathcal N$ has strict comparison by \cite[Theorem D]{EvingtonTraces},
    for each finite subset $L_0\subseteq G$ apply \autoref{lem:finite-regular-corner} to obtain a countable set
    $Y_{L_0}\subseteq M_2(\mathcal N\otimes\mathcal K_G)$ satisfying
    parts~(1) and~(2) of \autoref{lem:fullness-subextension} for
    $\Psi_{L_0}$ and $(p_m)_{m\in\N}$. 

    For each finite $L_0\subseteq G$ and each matrix coefficient $y$ of an
    element of $Y_{L_0}$, choose $\widehat y\in E_B$ with $q_{B,\mathcal Z}(\widehat y)=y$. Choose a countable dense set $X\subseteq A\otimes\mathcal K_G$, and let $R_0$ be the (separable) $G$-invariant unital C*-subalgebra of $E_B$ generated by these lifts, $R$, the matrix coefficients of $T(a)$ for $a\in X$, and all $b_{L_0}$. 

    \begin{claim}
    There is a separable $G$-invariant unital subalgebra $E\subseteq(B_{\mathcal Z})_\infty$ containing $R_0$ such that
    \begin{enumerate}[label=\textup{(\roman*)}]
    \item we have $q_{B,\mathcal Z}(E)=q_{B,\mathcal Z}(R_0)$,
    \item the ideal $I=E\cap J_{B_{\mathcal Z}}$ is $\mathcal Z$-stable, and
    \item the action $\gamma=(\gamma_B)_\infty|_I$ is amenable and strongly stable.
    \end{enumerate}
    \end{claim}
    \begin{claimproof}
    Amenability of $\gamma_B$ follows immdiately from amenability of $\beta$. Apply \autoref{prop:hulls} to $(B_{\mathcal Z},\gamma_B)$ and $R_0$ to find a separable $G$-invariant unital subalgebra $D\subseteq(B_{\mathcal Z})_\infty$ containing $R_0$ such that $I=D\cap J_{B_{\mathcal Z}}$ is $\mathcal Z$-stable and $(\gamma_B)_\infty|_I$ is amenable and strongly stable. Set $E=(q_{B,\mathcal Z}|_D)^{-1}(q_{B,\mathcal Z}(R_0))=R_0+I$. Then $q_{B,\mathcal Z}(E)=q_{B,\mathcal Z}(R_0)$ and $E\cap J_{B_{\mathcal Z}}=I$, proving the claim.
    \end{claimproof}

    Since $q_{B,\mathcal Z}(R_0)\subseteq \mathcal{Q}_B$, we have $E\subseteq E_B$. Moreover, as the matrix coefficients of $T(a)$ belong to $E$ for all $a\in A\otimes\mathcal K_G$, we get $T(A\otimes\mathcal K_G)\subseteq E\otimes\mathcal K_G$. Since $(q_{B,\mathcal
    Z}\otimes\id_{\mathcal K_G})\circ T=\theta^{\mathbbmss w}$, we obtain $\theta^{\mathbbmss
    w}(A\otimes\mathcal K_G)\subseteq Q\otimes\mathcal K_G$, as required in (3).

    Define an equivariant unital completely positive map
    $\varphi\colon (A\otimes\mathcal{K}_G)^\dagger\to\M(\widetilde{I})$ by
    $\varphi(a+\lambda1)=\widetilde{\mu}(T(a)\oplus0)+\lambda1$ for
    all $a\in A\otimes\mathcal{K}_G$ and all $\lambda\in\C$. For each finite $L_0\subseteq G$, the multiplier
    \[
    b=\begin{pmatrix}\mu(b_{L_0})\otimes1&0\\0&\mu(b_{L_0})\otimes1\end{pmatrix}
    \in M(\widetilde{I})=M_2(M(I))\]
    commutes with $\varphi((A\otimes\mathcal{K}_G)^\dagger)$ and has
    orthogonal translates under $L_0$. Define
    $\rho_b\colon C_0((0,1])\otimes (A\otimes\mathcal{K}_G)^\dagger\to\Ca(\widetilde I)$ by
    $\rho_b(f\otimes a)=f(\pi_{\widetilde I}(b))\pi_{\widetilde I}(\varphi(a))$
    for all $f\in C_0((0,1])$ and all $a\in (A\otimes\mathcal{K}_G)^\dagger$, as in
    \autoref{prop:abstractabsorption}.

    \begin{claim}
    The map $\rho_b^\dagger$ is full.
    \end{claim}
    \begin{claimproof}
    By the choice of $R_0$, we have $Y_{L_0}\subseteq M_2(Q\otimes\mathcal K_G)$.
    For each $m\in\N$, set $\overline p_m=\widetilde{\overline\mu}(p_m)\in\Ca(\widetilde I)$.
    Since $I$ is stable, \cite[Theorem 4.23]{Brown} implies that $\overline p_m$ is equivalent to the unit, and is thus full in $\Ca(\widetilde I)$. By the definitions of $\Psi_{L_0}$ and $\rho_b$,
    we have
    \[
    \widetilde{\overline\mu}(p_m\Psi_{L_0}(x)p_m)=\overline p_m\rho_b^\dagger(x)\overline p_m
    \]
    for all $x\in C$ and all $m\in\N$. Thus \autoref{lem:fullness-subextension}
    shows that $\rho_b^\dagger$ is full.
    \end{claimproof}

    Note that $\widetilde\gamma$ is strongly stable because $\gamma$ is. The preceding claim and orthogonality of the translates of $b$ show that the assumptions of \autoref{prop:abstractabsorption} are satisfied by $\varphi$. Set $D=A\otimes\K_G$, and note that
    $(\pi_{\widetilde I}\circ\varphi)|_D=\kappa$.
    Given a cocycle representation $S$ as in the statement, apply
    \autoref{prop:abstractabsorption} to $\varphi\colon D^\dagger\to
    \M(\widetilde I)$ with $D\subseteq D^\dagger$ as the ideal and $S$
    as the representation to be absorbed. Then the first conclusion gives the
    required unitary $u$, and the last assertion shows that every cocycle
    representation lifting $(\kappa,\mathbbm{1})$ absorbs $S$.
\end{proof}

We now combine absorption in a separable subextension with the cancellation
argument from the proof of \cite[Theorem~7.10(ii)]{CGSTW} to realize the prescribed class by a unital cocycle morphism.

\begin{thm}[Realization]\label{thm:realization}
Let $G$ be a countable group with the Haagerup property, let $A$ and $B$ be simple, separable, unital, nuclear C*-algebras, and suppose that $B$ is stably finite. Let $\alpha$ and $\beta$ be actions of
$G$ on $A$ and $B$, respectively, with $\beta$ amenable. Equip $B_{\mathcal Z}=B\otimes\mathcal{Z}^{\otimes\N}$
with the action $\gamma_B=\beta\otimes\beta_G^{\otimes\N}$, and let
$\mathcal{Q}_B\subseteq (B_{\mathcal Z})^\infty$ be the algebra of \autoref{nota:Q}. Denote the
quotient map by $q_{B,\mathcal Z}\colon(B_{\mathcal Z})_\infty\to (B_{\mathcal Z})^\infty$ and set
$E_B=q_{B,\mathcal Z}^{-1}(\mathcal{Q}_B)$. Let
$(\theta,\mathbbmss{w})\colon(A,\alpha)\to(\mathcal M_B,\beta)$ be a unital
cocycle morphism, and let $\kappa\in\KK^G(A,E_B)$ be a class preserving
the unit.
If $(q_{B,\mathcal Z})_*(\kappa)=[\theta,\mathbbmss{w}]$ in $\KK^G(A,\mathcal{Q}_B)$,
then there is a unital cocycle morphism
$F\colon(A,\alpha)\to(E_B,(\gamma_B)_\infty)$ such that
\[
q_{B,\mathcal Z}\circ F=(\theta,\mathbbmss{w})
\quad\text{and}\quad [F]=\kappa.
\]
\end{thm}
\begin{proof}
    By the definition of $\KK^G(A,E_B)$ in \autoref{sec:prelim}, there are a
    separable $G$-invariant unital subalgebra $R_0\subseteq E_B$, a class
    $\kappa_{R_0}\in\KK^G(A,R_0)$ representing $\kappa$, and a separable
    $G$-invariant subalgebra $Q_0\subseteq \mathcal{Q}_B$ containing $q_{B,\mathcal Z}(R_0)$,
    $\theta(A)$ and each $\mathbbmss{w}_g$, such that
    $(q_{B,\mathcal Z}|_{R_0})_*(\kappa_{R_0})=[\theta,\mathbbmss{w}]$ in $\KK^G(A,Q_0)$.
    As in the beginning of the proof of \autoref{prop:pullback-absorption}, choose an equivariant completely
    positive contractive lift $T\colon A\otimes\mathcal K_G\to B_\infty\otimes\mathcal K_G$ of $\theta^{\mathbbmss{w}}$. Choose countable dense subsets $X\subseteq A\otimes\mathcal K_G$ and $Y\subseteq Q_0$, and for each $y\in Y$ choose $\widehat y\in E_B$ with $q_{B,\mathcal Z}(\widehat y)=y$. Let $S_T$ be the set of all matrix coefficients of $T(x)$ for $x\in X$, regarded as elements of $(B_{\mathcal Z})_\infty$. For each $x\in X$, the matrix coefficients of $\theta^{\mathbbmss w}(x)$
    belong to $Q_0$, and hence $q_{B,\mathcal Z}(S_T)\subseteq Q_0$. Set
    \[
    R=C^*\big(R_0,(\gamma_B)_{\infty,g}(\widehat y),(\gamma_B)_{\infty,g}(c)\colon
    y\in Y,\ c\in S_T,\ g\in G\big)\subseteq E_B.
    \]
    Since $Q_0$ is $G$-invariant and $Y$ is dense in $Q_0$, we have
    $q_{B,\mathcal Z}(R)=Q_0$. Moreover, $R$ is separable, unital, and $G$-invariant.
    Denote by $\kappa_R$ the image of $\kappa_{R_0}$ in $\KK^G(A,R)$. Then
    \[
    (q_{B,\mathcal Z}|_R)_*(\kappa_R)=[\theta,\mathbbmss{w}]
    \quad\text{in}\ \KK^G(A,q_{B,\mathcal Z}(R)).
    \]
    Applying \autoref{prop:pullback-absorption} to $(\theta,\mathbbmss w)$ and $R$, choose a separable $G$-invariant unital subalgebra $E\subseteq E_B$ containing $R$. Set $I=E\cap J_{B_{\mathcal Z}}$ and $Q=q_{B,\mathcal Z}(E)$. Then $I$ is $\mathcal Z$-stable, the induced action on $I$ is strongly stable, and $\theta^{\mathbbmss w}(A\otimes\mathcal K_G)\subseteq Q\otimes\mathcal K_G$. For the homomorphism $\rho=\widetilde{\overline\mu}\circ(\theta^{\mathbbmss w}\oplus0)$, the same proposition gives absorption of every split twisted extension by $(\rho,\mathbbm{1})$ up to strong unitary equivalence, and every cocycle representation lifting $(\rho,\mathbbm{1})$ is absorbing.

    Write $i\colon R\hookrightarrow E$ for the inclusion, and let $c\colon E\otimes\mathcal K_G\to\widetilde E=M_2(E\otimes\mathcal K_G)$ be the first-corner embedding. With $\mathrm{st}_G$ as in \autoref{lem:regularization-class}, set
    \[
    \widetilde\kappa=c_*\big(\mathrm{st}_G(i_*(\kappa_R))\big)
    \in\KK^G(A\otimes\mathcal K_G,\widetilde E).
    \]
    Denote by $\widetilde q\colon\widetilde E\to\widetilde Q$ the quotient map and
    by $\partial\colon\KK^G(A\otimes\mathcal K_G,\widetilde Q)\to
    \KK_1^G(A\otimes\mathcal K_G,\widetilde I)$ the boundary map of the
    extension $0\to\widetilde I\to\widetilde E\to\widetilde Q\to0$.
    Taking the exterior product of $(q_{B,\mathcal Z}|_R)_*(\kappa_R)=[\theta,\mathbbmss w]$
    with $[\id_{\mathcal K_G}]$, applying \autoref{lem:regularization-class} to
    $(\theta,\mathbbmss w)$, and including $q_{B,\mathcal Z}(R)\otimes\mathcal K_G$
    in the first corner of $\widetilde Q$, we obtain
    \[
    (\widetilde q)_*(\widetilde\kappa)=[\theta^{\mathbbmss w}\oplus0]
    \quad\text{in}\  \KK^G(A\otimes\mathcal K_G,\widetilde Q).
    \]
    Applying part~(2) of \autoref{prop:bootstrap}, we get
    \[
    \partial\big([\theta^{\mathbbmss{w}}\oplus0]\big)
    =\partial\bigl((\widetilde q)_*(\widetilde\kappa)\bigr)=0.
    \]
    For the homomorphism $\rho\colon A\otimes\mathcal K_G\to\Ca(\widetilde I)$ above, define an
    equivariant completely positive contractive map $L\colon A\otimes\mathcal K_G\to\M(\widetilde I)$
    by $L(a)=\widetilde\mu(T(a)\oplus0)$ for all $a\in A\otimes\mathcal K_G$,
    and note that $\pi_{\widetilde I}\circ L=\rho$.

    \begin{claim}
    There is a cocycle morphism $F_0\colon(A\otimes\mathcal K_G,\alpha^\lambda)
    \to\widetilde E^\dagger$ lifting $(\theta^{\mathbbmss{w}}\oplus0,\mathbbm{1})$
    such that $S_0=\widetilde\mu_*(F_0)$ is absorbing.
    \end{claim}
    \begin{claimproof}
    Since $L$ is an equivariant completely positive contractive lift of $\rho$, \autoref{lem:invertibleextension} shows that $(\rho,\mathbbm{1})$ is an invertible twisted extension. Consider
    \[
    P=\{(a,e)\in(A\otimes\mathcal K_G)\oplus\widetilde E\colon
    \theta^{\mathbbmss w}(a)\oplus0=\widetilde q(e)\}
    \]
    and the extension
    \[
    0\longrightarrow\widetilde I\xrightarrow{x\mapsto(0,x)}
    P\xrightarrow{(a,e)\mapsto a}A\otimes\mathcal K_G\longrightarrow0.
    \]
    The Busby map of this extension is $\rho$. Moreover, the extension
    admits an equivariant completely positive contractive section
    $\ell\colon A\otimes\mathcal K_G\to P$ given by
    $\ell(a)=(a,T(a)\oplus0)$ for all $a\in A\otimes\mathcal K_G$.
    Let $\partial_P\colon\KK^G(A\otimes\mathcal K_G,A\otimes\mathcal K_G)
    \to\KK_1^G(A\otimes\mathcal K_G,\widetilde I)$ be the associated
    boundary map. By \cite[Section 2.3]{MN}, the class of the extension
    agrees with $\partial_P[\id_{A\otimes\mathcal K_G}]$ up to sign. The maps $(a,e)\mapsto e$ and
    $a\mapsto\theta^{\mathbbmss{w}}(a)\oplus0$ give a homomorphism of
    extensions which is the identity on $\widetilde I$. By naturality,
    $\partial_P[\id_{A\otimes\mathcal K_G}]=\partial[\theta^{\mathbbmss{w}}\oplus0]=0$.
    Under the isomorphism of \autoref{prop:prelim-thomsen} for
    $A\otimes\mathcal K_G$ and $\widetilde I$, the class of the invertible
    twisted extension $(\rho,\mathbbm{1})$ corresponds to the class of the extension
    with middle algebra $P$. Hence $[(\rho,\mathbbm{1})]=0$ in
    $\Ext^{G,\mathrm{t}}(A\otimes\mathcal{K}_G,\widetilde I)$.

    By \autoref{prop:pullback-absorption} applied to $(\theta,\mathbbmss{w})$ and $R$,
    $(\rho,\mathbbm{1})$ absorbs every split twisted extension up to strong unitary equivalence. Apply
    \autoref{cor:absorbing-extension-lift} with domain $A\otimes\mathcal K_G$,
    ideal $\widetilde I$, and homomorphism $\rho$ to obtain a cocycle representation
    $S_0=(\Phi_0,\mathbbmss{w}_0)$ such that $\pi_{\widetilde I}\circ\Phi_0=\rho$ and
    $\pi_{\widetilde I}(\mathbbmss{w}_{0,g})=1$ for all $g\in G$.
    Since $S_0$ lifts $(\rho,\mathbbm{1})$, the last assertion of
    \autoref{prop:pullback-absorption} shows that $S_0$ is absorbing.
    Using the pullback description preceding \autoref{thm:relative-subalgebra} for
    $\widetilde I\subseteq\widetilde E$, and the corresponding
    identification of $\widetilde E^\dagger$,
    define a homomorphism $\Psi_0\colon A\otimes\mathcal K_G\to\widetilde E$
    and a cocycle $\mathbbmss{v}_0\colon G\to\U(\widetilde E^\dagger)$ by
    \[
    \Psi_0(a)=(\Phi_0(a),\theta^{\mathbbmss{w}}(a)\oplus0)
    \quad\text{and}\quad
    \mathbbmss{v}_{0,g}=(\mathbbmss{w}_{0,g},1)
    \]
    for all $a\in A\otimes\mathcal K_G$ and all $g\in G$. Then
    $F_0=(\Psi_0,\mathbbmss{v}_0)$ is a cocycle morphism into $\widetilde E^\dagger$,
    $\mathbbmss{v}_0$ takes values in $\U(1+\widetilde I)$ and $\widetilde\mu_*(F_0)=S_0$.
    Since $\Psi_0$ takes values in $\widetilde E$, the corresponding class
    $[F_0]$ belongs to $\KK^G(A\otimes\mathcal K_G,\widetilde E)$.
    \end{claimproof}

    \begin{claim}
    There is a cocycle morphism $F_1=(\Psi,\mathbbmss{V})$ lifting $(\theta^{\mathbbmss{w}}\oplus0,\mathbbm{1})$ with $[F_1]=\widetilde\kappa$ and $\mathbbmss{V}_g\in1+\widetilde I$ for every $g\in G$.
    \end{claim}
\begin{claimproof}
	Choose $F_0$ as in the preceding claim, and let
	$i_{\widetilde I}\colon\widetilde I\hookrightarrow\widetilde E$
	denote the inclusion. Since $(\widetilde q)_*[F_0]
	=[\theta^{\mathbbmss{w}}\oplus0]=(\widetilde q)_*(\widetilde\kappa)$,
	part~(2) of \autoref{prop:bootstrap} gives
	$y\in\KK^G(A\otimes\mathcal K_G,\widetilde I)$ with
	$(i_{\widetilde I})_*(y)=\widetilde\kappa-[F_0]$.
	Since $S_0=\widetilde\mu_*(F_0)$ is absorbing, part~(1) of
	\autoref{prop:range-uniqueness} gives a cocycle representation $S_1$
	such that $(S_1,S_0)$ is an anchored Cuntz pair representing $y$.
	
	Since $S_1$ and $S_0$ have the same corona image $(\rho,1)$,
	the pullback description before \autoref{thm:relative-subalgebra} gives a cocycle morphism
	$F_1=(\Psi,\mathbbmss{V})$ lifting $(\theta^{\mathbbmss{w}}\oplus0,1)$
	with $\widetilde\mu_*(F_1)=S_1$ and $\mathbbmss{V}_g\in1+\widetilde I$
	for all $g\in G$. By naturality of the equivariant Cuntz picture for
	$i_{\widetilde I}$ (compare \cite[equations~(7.6) and~(7.9)]{CGSTW}),
	we obtain
	\[
	[F_1]=[F_0]+(i_{\widetilde I})_*[S_1,S_0]
	=[F_0]+(i_{\widetilde I})_*(y)=\widetilde\kappa.
	\]
\end{claimproof}

    Choose $F_1=(\Psi,\mathbbmss{V})$ as in the claim above.
    Consider the stabilized extension
    \begin{equation}\label{eq:pullback-extension}
    0\longrightarrow J_{B_{\mathcal Z}}\otimes\mathcal{K}_G
    \longrightarrow E_B\otimes\mathcal{K}_G
    \longrightarrow \mathcal{Q}_B\otimes\mathcal{K}_G\longrightarrow0
    \end{equation}
    and its tensor product with $M_2$. Denote the action on
    $M_2(E_B\otimes\mathcal{K}_G)$ by $\Gamma$. For $s,h\in G$, set
    $e_{s,h}=e_{(s,1),(h,1)}$ and
    $f_{s,h}=\operatorname{diag}(1_{E_B}\otimes e_{s,h},0)$. Set
    $p_0=f_{1,1}$ and $p=\Psi(1_A\otimes e_{1,1})$.
    By \eqref{eq:regularization}, $p$ and $p_0$ have the same image in the
    quotient, and since $\kappa$ preserves the unit, their classes in
    $K_0(M_2(E_B\otimes\mathcal{K}_G))$ agree. Set
    $J=M_2(J_{B_{\mathcal Z}}\otimes\mathcal K_G)$ and
    $D=M_2((B_{\mathcal Z})_\infty\otimes\mathcal K_G)$. By part~(i) of
    \cite[Proposition 4.17]{CGSTW} applied to $B_{\mathcal Z}$, the norm sequence
    algebra $(B_{\mathcal Z})_\infty$ has stable rank one, and hence so does $D$.
    Since $p-p_0\in J$ and $[p]=[p_0]$ in $K_0(D)$, the argument at
    (7.18)--(7.20) in the proof of \cite[Theorem 7.10(ii)]{CGSTW}
    gives a unitary $U\in 1+J$ satisfying $UpU^*=p_0$. Conjugate $F_1$ by $U$, replacing $\Psi$ by
    $\Ad(U)\circ\Psi$ and $\mathbbmss{V}_g$ by
    $U\mathbbmss{V}_g\Gamma_g(U^*)$ for all $g\in G$. Since $U$ maps to the identity
    in the unitization of the quotient and unitary equivalence preserves
    the KK$^G$-class,
    we may assume that $p=p_0$. From now on we regard $F_1$ as a
    cocycle morphism with values in $M_2(E_B\otimes\mathcal K_G)^\dagger$.

    Identify $p_0M_2(E_B\otimes\mathcal{K}_G)p_0$ with $E_B$. Under this
    identification, the action on the coefficients satisfies
    $(\gamma_B)_{\infty,g}(x)=f_{1,g}\Gamma_g(x)f_{g,1}$ for every element
    $x$ of the corner and every $g\in G$. Define a
    homomorphism $\varphi\colon A\to E_B$ and a map
    $\mathbbmss{u}\colon G\to E_B$ by
    \[
    \varphi(a)=\Psi(a\otimes e_{1,1})
    \quad\text{and}\quad
    \mathbbmss{u}_g=\Psi(1_A\otimes e_{1,g})\mathbbmss{V}_gf_{g,1}
    \]
    for all $a\in A$ and all $g\in G$. Covariance of $\Psi$ gives
    $\Psi(1_A\otimes e_{g,g})=\mathbbmss{V}_gf_{g,g}\mathbbmss{V}_g^*$,
    so each $\mathbbmss{u}_g$ is a unitary in the corner. Using the formula for
    the action on the corner, multiplying the matrix units, and applying the
    cocycle identity for $\mathbbmss{V}$, we get
    \[
    \mathbbmss{u}_{gh}=\mathbbmss{u}_g(\gamma_B)_{\infty,g}(\mathbbmss{u}_h)
    \quad\text{and}\quad
    \varphi\circ\alpha_g
    =\Ad(\mathbbmss{u}_g)\circ(\gamma_B)_{\infty,g}\circ\varphi
    \]
    for all $g,h\in G$. Thus $F=(\varphi,\mathbbmss{u})$ is a unital cocycle
    morphism. The corner formulas and \eqref{eq:regularization} give
    $q_{B,\mathcal Z}\circ\varphi=\theta$ and
    $q_{B,\mathcal Z}(\mathbbmss{u}_g)=\mathbbmss{w}_g$ for all $g\in G$.

    To identify $[F]$, set $p_A=1_A\otimes e_{1,1}$ and let
    $X=((\ell^2(G)\otimes\ell^2(\N))\otimes E_B)^{\oplus2}$ be the standard
    Hilbert $E_B$-module, with diagonal action $\Gamma^X$ inducing $\Gamma$
    on its compact operators. The inverse Morita equivalence on the domain is the row module
    $p_A(A\otimes\mathcal K_G)$, with $G$-action given by $g\cdot x=(1_A\otimes
    e_{1,g})\alpha_g^\lambda(x)$ for all $g\in G$ and all $x\in p_A(A\otimes\mathcal K_G)$.
    Give $X$ the left action $\Psi$ and the $G$-action given by $g\cdot\xi=\mathbbmss
    V_g\Gamma^X_g(\xi)$ for all $g\in G$ and all $\xi\in X$. Define $\Omega\colon p_A(A\otimes\mathcal K_G)\otimes_\Psi
    X\to p_0X$ by $\Omega(x\otimes\xi)=\Psi(x)\xi$ for all $x\in p_A(A\otimes\mathcal K_G)$ and all
    $\xi\in X$. Then $\Omega$ is a unitary of Hilbert modules. Under $p_0X\cong E_B$, the left action
    is $\varphi$, and the induced action on a vector $\xi\in E_B$ is
    $\mathbbmss{u}_g(\gamma_B)_{\infty,g}(\xi)$ by the formula for
    $\mathbbmss{u}_g$ above. Thus the two Morita equivalences send $[F_1]$ to $[F]$.
    Since conjugation by $U$ preserves the KK$^G$-class, $[F_1]$ is
    the image of $\widetilde\kappa$ under the inclusion
    $\widetilde E\hookrightarrow M_2(E_B\otimes\mathcal K_G)$.
    By the definition of $\widetilde\kappa$, the same Morita equivalences
    send this image to $\kappa$, and therefore $[F]=\kappa$.
\end{proof}

\subsection{Relative uniqueness and reparameterization}\label{sec:reparametrization}

To pass from a cocycle morphism into $E_B$ to a cocycle embedding into
$B_{\mathcal Z}$, we will compare the morphism with each of its reparameterizations
(see \autoref{rem:tracial-completions}). We first show that vanishing of the
relative KK$^G$-class gives unitary equivalence.

\begin{prop}\label{prop:regularized-uniqueness}
Let $G$ be a countable group, and let $A$ and $C$ be simple,
separable, unital, nuclear C*-algebras. Suppose that $C$ is stably finite
and $\mathcal{Z}$-stable.
Let $\alpha\colon G\to\Aut(A)$ and $\gamma\colon G\to\Aut(C)$ be actions, with
$\gamma$ amenable and strongly outer. Let
$F_0=(\varphi_0,\mathbbmss{u}_0)$ and $F_1=(\varphi_1,\mathbbmss{u}_1)$
be unital cocycle morphisms from $(A,\alpha)$ to
$(C_\infty,\gamma_\infty)$ satisfying $q_{C_\infty}\circ F_0=q_{C_\infty}\circ F_1$. If
\[
[\varphi_0^{\mathbbmss{u}_0},\varphi_1^{\mathbbmss{u}_1}]=0
\quad\text{in}\ 
\KK^G(A\otimes\mathcal{K}_G,J_C\otimes\mathcal{K}_G),
\]
then $F_0$ and $F_1$ are conjugate by a unitary in $1+J_C$.
\end{prop}
\begin{proof}
    By \eqref{eq:regularization}, the homomorphisms
    $\varphi_0^{\mathbbmss u_0},\varphi_1^{\mathbbmss u_1}\colon
    A\otimes\mathcal K_G\to C_\infty\otimes\mathcal K_G$ are equivariant.
    Since $q_{C_\infty}\circ F_0=q_{C_\infty}\circ F_1$, the two regularizations agree modulo
    $J_C\otimes\mathcal K_G$.
    Since both cocycles are trivial, it follows that the pair is anchored.
    Let $D_0\subseteq C_\infty\otimes\mathcal K_G$ be
    the separable $G$-invariant C*-algebra generated by the images of the
    two regularizations.
    Over the ideal $D_0\cap(J_C\otimes\mathcal K_G)$ the regularizations
    define a relative class whose image in $\KK^G(A\otimes\mathcal K_G,
    J_C\otimes\mathcal K_G)$ is zero by hypothesis. By the direct limit
    definition, there is a separable $G$-invariant subalgebra
    $J_0\subseteq J_C\otimes\mathcal K_G$ containing this ideal in which
    the image of the relative class vanishes.

    Let $E_0\subseteq C_\infty$ be the $G$-invariant unital subalgebra
    generated by the matrix coefficients of the elements of $D_0$ and $J_0$,
    and set $I_0=E_0\cap J_C$. Then $E_0$ is separable and
    $J_0\subseteq I_0\otimes\mathcal K_G$. Thus
    $[\varphi_0^{\mathbbmss u_0},\varphi_1^{\mathbbmss u_1}]=0$ in
    $\KK^G(A\otimes\mathcal K_G,I_0\otimes\mathcal K_G)$.

    For each finite $L\subseteq G$, apply \autoref{lem:markers} to
    $(C,\gamma)$ with the prescribed subset $E_0$ to obtain a positive contraction $b_L\in C_\infty\cap E_0'$ and a
    probability measure $\mu_L$ on $[0,1]$ with full support such that
    $\gamma_{\infty,k}(b_L)\gamma_{\infty,\ell}(b_L)=0$ for all distinct
    $k,\ell\in L$ and
    \begin{equation}\label{eq:relative-corner-trace}
    \tau(f(q_{C_\infty}(b_L))c)=\Bigl(\int_{[0,1]}f\,d\mu_L\Bigr)\tau(c)
    \end{equation}
    for all $f\in C([0,1])$, all $c\in q_{C_\infty}(E_0)$, and all $\tau\in T(C^\infty)$.
    By the choice of $E_0$, the contraction $b_L\otimes1$ commutes with
    $\varphi_j^{\mathbbmss u_j}(a)$ for $j=0,1$ and all $a\in A\otimes\mathcal K_G$.

    Set $D=(C_0((0,1])\otimes(A\otimes\mathcal K_G)^\dagger)^\dagger$,
    and set
    $\psi=(q_{C_\infty}\otimes\id_{\mathcal K_G})\circ\varphi_0^{\mathbbmss u_0}
    =(q_{C_\infty}\otimes\id_{\mathcal K_G})\circ\varphi_1^{\mathbbmss u_1}$.
    For each $L$, define a unital homomorphism
    $\Psi_L\colon D\to M_2(\M(C^\infty\otimes\mathcal K_G))$ by
    \[
    \Psi_L(f\otimes(a+\lambda1))=
    \begin{pmatrix}
    (f(q_{C_\infty}(b_L))\otimes1)(\psi(a)+\lambda1)&0\\
    0&\lambda f(q_{C_\infty}(b_L))\otimes1
    \end{pmatrix}
    \]
    for all $f\in C_0((0,1])$, all $a\in A\otimes\mathcal K_G$ and all $\lambda\in\C$.
    Choose nonzero finite-rank diagonal projections $P_m\in\mathcal K_G$,
    for $m\in\N$, increasing strongly to $1$, and set
    $p_m=\operatorname{diag}(1_{C^\infty}\otimes P_m,1_{C^\infty}\otimes P_m)
    \in M_2(C^\infty\otimes\mathcal K_G)$.
    Since $C^\infty$ has strict comparison by part~(ii) of \cite[Proposition 6.3]{CGSTW},
    apply \autoref{lem:finite-regular-corner} for each finite $L\subseteq G$
    with $q_{C_\infty}\circ\varphi_0$, the unitaries $q_{C_\infty}(\mathbbmss{u}_{0,g})$,
    the contraction $q_{C_\infty}(b_L)$, and the projections $P_m$. The required
    trace identity is \eqref{eq:relative-corner-trace} with
    $c=q_{C_\infty}(\varphi_0(a))$ for $a\in A$. We thus obtain a countable set
    $Y_L\subseteq M_2(C^\infty\otimes\mathcal K_G)$ with the two
    properties of \autoref{lem:fullness-subextension} for $\Psi_L$ and
    $(p_m)_{m\in\N}$. In particular, $C^*(Y_L)$ contains
    $p_m\Psi_L(D)p_m$ and $p_m$ for every $m\in\N$. Lift the nonzero matrix coefficients of the elements
    of each $Y_L$ to $C_\infty$, and let $R$ be the
    separable $G$-invariant unital subalgebra generated by these lifts,
    $E_0$, and all $b_L$. Apply \autoref{prop:hulls} with algebra $C$,
    action $\gamma$, and prescribed subset $R$ to obtain a separable
    $G$-invariant unital subalgebra $E\subseteq C_\infty$ containing $R$
    such that $I=E\cap J_C$ is $\mathcal Z$-stable and $\gamma_\infty|_I$ is
    amenable and strongly stable. We also write $\gamma$ for this action on $I$.

    Set $\widetilde I=M_2(I\otimes\mathcal{K}_G)$, and denote the induced
    action on $M_2(C_\infty\otimes\mathcal{K}_G)$ and its restriction
    to $\widetilde I$ by $\widetilde\gamma$. Denote by
    $\widetilde\mu\colon M_2(E\otimes\mathcal{K}_G)\to\M(\widetilde I)$
    the multiplication homomorphism. For $j=0,1$, define
    $\Phi_j\colon A\otimes\mathcal{K}_G\to\M(\widetilde I)$ by
    $\Phi_j(a)=\widetilde\mu(\varphi_j^{\mathbbmss{u}_j}(a)\oplus0)$ for all $a\in A\otimes\mathcal{K}_G$.
    \begin{claim}
    The representation $(\Phi_j,\mathbbm{1})$ is absorbing for $j=0,1$.
    \end{claim}
    \begin{claimproof}
    Write $\widetilde{\overline\mu}\colon M_2(q_{C_\infty}(E)\otimes\mathcal K_G)\to
    \Ca(\widetilde I)$ for the Busby map, and set
    $\overline p_m=\widetilde{\overline\mu}(p_m)$ for all $m\in\N$.
    By the choice of $R$, we have $Y_L\subseteq M_2(q_{C_\infty}(E)\otimes\mathcal K_G)$.
    Since $I$ is stable, \cite[Theorem 4.23]{Brown} shows that $\overline p_m$ is equivalent to the unit, and is thus full in $\Ca(\widetilde I)$, for all $m\in\N$.
    Let $\mu\colon E\to\M(I)$ be the multiplication homomorphism, and let
    $b=\operatorname{diag}(\mu(b_L)\otimes1,\mu(b_L)\otimes1)$.
    For $j=0,1$, denote by $\rho_{j,L}^\dagger\colon D\to\Ca(\widetilde I)$
    the unital homomorphism determined by
    \[
    \rho_{j,L}^\dagger(f\otimes a)
    =f(\pi_{\widetilde I}(b))\,\pi_{\widetilde I}(\Phi_j^\dagger(a))
    \]
    for all $f\in C_0((0,1])$ and all $a\in(A\otimes\mathcal K_G)^\dagger$.
    Since the two regularizations agree in the quotient, we have
    \[
    \widetilde{\overline\mu}(p_m\Psi_L(x)p_m)=\overline p_m\rho_{j,L}^\dagger(x)\overline p_m
    \]
    for $j=0,1$, all $x\in D$, and all $m\in\N$. Apply \autoref{lem:fullness-subextension}
    to $\widetilde{\overline\mu}$ on $C^*(Y_L)$ and $\rho_{j,L}^\dagger$ to deduce
    that $\rho_{j,L}^\dagger$ is full. Since the diagonal multipliers have orthogonal
    translates under $L$, the last assertion of \autoref{prop:abstractabsorption}
    applied to $\Phi_j^\dagger$ and any cocycle representation $(\psi,\mathbbmss{v})$
    of $(A\otimes\mathcal K_G,\alpha^\lambda)$ on $(\widetilde I,\widetilde\gamma)$ gives
    $(\Phi_j,\mathbbm{1})\oplus(\psi,\mathbbmss{v})\sim_{\mathrm{asymp}}(\Phi_j,\mathbbm{1})$.
    \end{claimproof}

    Let $c\colon I_0\otimes\mathcal K_G\to\widetilde I$ be the corner embedding given by
    $c(x)=x\oplus0$ for all $x\in I_0\otimes\mathcal K_G$. Since $c_*$ sends the relative class of the
    two regularizations to $[\Phi_0,\Phi_1]$, we have $[\Phi_0,\Phi_1]=0$ in $\KK^G(A\otimes\mathcal
    K_G,\widetilde I)$. Since the absorbing
    representations $(\Phi_0,\mathbbm{1})$ and $(\Phi_1,\mathbbm{1})$ form an anchored pair,
    part~(2) of \autoref{prop:range-uniqueness} gives a norm-continuous path
    $U\colon[0,\infty)\to\U(1+\widetilde I)$ with $U_0=1$ such that
    \begin{equation}\label{eq:regularized-path}
    \lim_{t\to\infty}\|\Ad(U_t)(\varphi_0^{\mathbbmss{u}_0}(a)\oplus0)
                      -(\varphi_1^{\mathbbmss{u}_1}(a)\oplus0)\|=0\enspace\text{and}\enspace
    \lim_{t\to\infty}\|\widetilde\gamma_g(U_t)-U_t\|=0
    \end{equation}
    for all $a\in A\otimes\mathcal{K}_G$ and all $g\in G$. Both differences in
    \eqref{eq:regularized-path} belong to $\widetilde I$. Since
    $\widetilde\mu$ is isometric on $\widetilde I$, the limits also hold
    in the norm of $M_2(C_\infty\otimes\mathcal K_G)$.

    \begin{claim}
    There is a unitary $v\in\U(1+J_C)$ satisfying $\Ad(v)\cdot F_0=F_1$.
    \end{claim}
    \begin{claimproof}
    For $g,h\in G$, set $e_{g,h}=e_{(g,1),(h,1)}\in\mathcal K_G$, and set $p=\operatorname{diag}(1_{C_\infty}\otimes e_{1,1},0)\in M_2(C_\infty\otimes\mathcal K_G)$.
    Since $(\varphi_j^{\mathbbmss{u}_j}\oplus0)(1_A\otimes e_{1,1})=p$ for
    $j=0,1$, we have $\lim_{t\to\infty}\|[U_t,p]\|=0$. For $t\geq0$, set
    $a_t=pU_tp\in p+p\widetilde I p$.
    Then
    \[
    \lim_{t\to\infty}\|a_t^*a_t-p\|=0
    \quad\text{and}\quad
    \lim_{t\to\infty}\|a_ta_t^*-p\|=0.
    \]
    For all sufficiently large $t$, set $z_t=a_t(a_t^*a_t)^{-1/2}\in
    \U(p+p\widetilde I p)$. Identifying
    $pM_2(C_\infty\otimes\mathcal K_G)p$ with $C_\infty$ and
    $p\widetilde I p$ with $I$, we have $z_t\in\U(1+I)$ and $\lim_{t\to\infty}\|z_t-a_t\|=0$. Moreover,
    \[
    \lim_{t\to\infty}\|z_t\varphi_0(a)z_t^*-\varphi_1(a)\|=0
    \]
    for every $a\in A$. Fix $g\in G$. Taking $s=1$, $h=g$, $j=k=1$, and $a=1_A$ in \eqref{eq:regularization}, and using $\mathbbmss u_{i,1}=1$, we obtain $\varphi_i^{\mathbbmss u_i}(1_A\otimes e_{1,g})=\mathbbmss u_{i,g}\otimes e_{1,g}$
    for $i=0,1$.
    Set $p_g=\widetilde\gamma_g(p)$. Since
    \[
    \|p_gU_tp_g-\widetilde\gamma_g(a_t)\|\leq\|U_t-\widetilde\gamma_g(U_t)\|
    \]
    for every $t\geq0$, applying \eqref{eq:regularized-path} to
    $1_A\otimes e_{1,g}$ gives
    \[
    \lim_{t\to\infty}
    \|z_t\mathbbmss{u}_{0,g}-\mathbbmss{u}_{1,g}\gamma_{\infty,g}(z_t)\|=0
    \]
    for every $g\in G$.
    Since $z_t-1\in J_C$ for
    all sufficiently large $t$, a diagonal argument gives a unitary
    $v\in\U(1+J_C)$ satisfying $v\varphi_0(a)v^*=\varphi_1(a)$ and $v\mathbbmss{u}_{0,g}\gamma_{\infty,g}(v^*)=\mathbbmss{u}_{1,g}$ for all $a\in A$ and all $g\in G$, as desired.\qedhere
    \end{claimproof}
\end{proof}

Set $\operatorname{Pro}(\N)=\{r\colon\N\to\N\colon r\text{ is proper}\}$,
which is a semigroup under composition.

\begin{lma}\label{lem:proper-monoid}
Let $H$ be a cancellative monoid, written additively with identity $0$, and let $d\colon\operatorname{Pro}(\N)\to H$
satisfy $d_{r\circ s}=d_r+d_s$ for all $r,s\in\operatorname{Pro}(\N)$.
Then $d=0$.
\end{lma}
\begin{proof}
    Fix $r\in\operatorname{Pro}(\N)$, and define proper maps $s_0,s_1\colon\N\to\N$
    by $s_0(n)=2n$ and $s_1(n)=2n-1$ for all $n\in\N$. Since $r$ is proper,
    the map $t\colon\N\to\N$ given by 
    \[t(n)=\begin{cases}
    	2r(k), &\mbox{ if } n=2k,\\
    	2k+1, &\mbox{ if } n=2k+1
    \end{cases}\]
is also proper. Since $t\circ s_1=s_1$, additivity gives
    $d_t+d_{s_1}=d_{s_1}$, and therefore $d_t=0$. Using $t\circ s_0=s_0\circ r$, we get
    $d_{s_0}+d_r=d_t+d_{s_0}=d_{s_0}$, and hence $d_r=0$, as desired.
\end{proof}

We apply \autoref{lem:proper-monoid} to show that the relative
KK$^G$-classes of a regularized cocycle morphism and its
reparameterizations vanish.

\begin{prop}\label{prop:reparametrization}
Let $G$ be a countable group with the Haagerup property, let $A$ and $B$ be simple, separable, unital, nuclear C*-algebras, and suppose that $B$ is stably finite. Let $\alpha$ and $\beta$ be actions of $G$
on $A$ and $B$, respectively, with $\beta$ amenable.
Let $\iota_\infty\colon B_{\mathcal Z}\to E_B\subseteq(B_{\mathcal Z})_\infty$ denote the
inclusion of \autoref{nota:Q}, and let
$F\colon(A,\alpha)\to(E_B,(\gamma_B)_\infty)$ be a unital cocycle morphism
such that $[F]$ is in the image of $(\iota_\infty)_*\colon\KK^G(A,B_{\mathcal Z})\to\KK^G(A,E_B)$.
Then there is a unital cocycle embedding $S\colon(A,\alpha)\to(B_{\mathcal Z},\gamma_B)$
such that $\iota_\infty\circ S$ is unitarily equivalent to $F$ as a cocycle morphism
into $((B_{\mathcal Z})_\infty,(\gamma_B)_\infty)$.
\end{prop}
\begin{proof}
    Write $F=(\psi,\mathbbmss{v})$, and abbreviate
    $J=J_{B_{\mathcal Z}}\otimes\mathcal{K}_G$,
    $E=E_B\otimes\mathcal{K}_G$, and $Q=\mathcal{Q}_B\otimes\mathcal{K}_G$.
    
    For a proper map $r\colon\N\to\N$, we also write $r^*$ for
    $r^*\otimes\id_{\mathcal K_G}$ on $E$. By \autoref{nota:Q}, $r^*$
    induces the identity on $Q=E/J$, so
    $r^*(\psi^{\mathbbmss{v}}(a))-\psi^{\mathbbmss{v}}(a)\in J$
    for all $a\in A\otimes\mathcal K_G$. Thus the equivariant homomorphisms
    $r^*\circ\psi^{\mathbbmss{v}}$ and $\psi^{\mathbbmss{v}}$ form a
    Cuntz pair over $J$. It follows that
    $\big((r^*\circ\psi^{\mathbbmss{v}},\mathbbm{1}),(\psi^{\mathbbmss{v}},\mathbbm{1})\big)$ is an anchored pair. Using \autoref{prop:prelim-cuntz}, we set
    \begin{equation}\label{eq:relative-reparameterization}
    	d_r=\big[(r^*\circ\psi^{\mathbbmss{v}},\mathbbm{1}),(\psi^{\mathbbmss{v}},\mathbbm{1})\big]
    	\in\KK^G(A\otimes\mathcal K_G,J).
    \end{equation}
    Choose $x\in\KK^G(A,B_{\mathcal Z})$ with
    $(\iota_\infty)_*(x)=[F]$. By \autoref{lem:regularization-class} and
    naturality of the exterior product, we have
    $[\psi^{\mathbbmss v}]=(\iota_\infty\otimes\id_{\mathcal K_G})_*(\mathrm{st}_G(x))$.
    Since $r^*$ fixes the image of $\iota_\infty\otimes\id_{\mathcal K_G}$
    pointwise, the image of $d_r$ in $\KK^G(A\otimes\mathcal K_G,E)$
    is $(r^*)_*[\psi^{\mathbbmss v}]-[\psi^{\mathbbmss v}]=0$.

    Let $\partial_1\colon\KK_1^G(A\otimes\mathcal{K}_G,Q)\to\KK^G(A\otimes\mathcal{K}_G,J)$ be the boundary map from \autoref{prop:bootstrap} for the trace kernel extension (see \eqref{eq:pullback-extension}), and set $H=\operatorname{im}(\partial_1)$.
    Since the image of $d_r$ in $\KK^G(A\otimes\mathcal{K}_G,E)$ is zero, it follows from part~(2) of \autoref{prop:bootstrap} that $d_r\in H$.
    For a proper map $s\colon\N\to\N$, denote also by $s_*$ the map on
    the $\KK^G$-groups induced by $s^*$. Since $s^*|_Q=\id_Q$,
    naturality of the boundary map gives
    \begin{equation}\label{eq:boundary-reparameterization}
    s_*(\partial_1 x)=\partial_1\bigl((s^*|_Q)_*(x)\bigr)=\partial_1 x
    \end{equation}
    for every $x\in\KK_1^G(A\otimes\mathcal{K}_G,Q)$. For proper maps $r,s\colon\N\to\N$, using $(r\circ s)^*=s^*\circ r^*$
    and additivity of Cuntz pairs, we get
    \begin{align*}
    d_{r\circ s}
    &=\big[\big(s^*\circ r^*\circ\psi^{\mathbbmss{v}},\mathbbm{1}\big),\big(s^*\circ\psi^{\mathbbmss{v}},\mathbbm{1}\big)\big]
    +\big[\big(s^*\circ\psi^{\mathbbmss{v}},\mathbbm{1}\big),\big(\psi^{\mathbbmss{v}},\mathbbm{1}\big)\big]\\
    &\overset{\eqref{eq:relative-reparameterization}}{=}s_*(d_r)+d_s
    \overset{\eqref{eq:boundary-reparameterization}}{=}d_r+d_s.
    \end{align*}
    Applying \autoref{lem:proper-monoid}, we deduce that
    $d_r=0$ for every proper $r\colon\N\to\N$.

    Fix a proper map $r\colon\N\to\N$.
    Since $r^*$ fixes $\mathcal{Q}_B$, we have
    $q_{B,\mathcal{Z}}\circ r^*\circ F=q_{B,\mathcal{Z}}\circ F$. Moreover, their regularizations have relative class $d_r=0$. Apply
    \autoref{prop:regularized-uniqueness} to obtain a unitary
    $V_r\in \mathcal U(1+J_{B_{\mathcal Z}})$ satisfying
    \[
    V_r r^*(\psi(a))V_r^*=\psi(a)
    \quad\text{and}\quad
    V_r r^*(\mathbbmss{v}_g)(\gamma_B)_{\infty,g}(V_r^*)=\mathbbmss{v}_g
    \]
    for all $a\in A$ and all $g\in G$.
    Since $F\sim_u r^*\circ F$ for every proper
    map $r$, \cite[Theorem 4.10]{SCat} gives
    a unital cocycle morphism
    $S$ as in the statement.
\end{proof}

Combining realization with reparameterization gives the following embedding result
with prescribed maps on $K$-theory and traces.

\begin{cor}\label{cor:realized-embedding}
Let $G$ be a countable group with the Haagerup property,
let $A$ and $B$ be simple, separable, unital, stably finite, nuclear, $\mathcal{Z}$-stable
C*-algebras satisfying the UCT, and let
$\alpha\colon G\to\Aut(A)$ and $\beta\colon G\to\Aut(B)$ be amenable and strongly outer
actions. Let $h\colon T(B)\to T(A)$ be an equivariant affine homeomorphism
and let $x\in\KK^G(A,B)$ be a class which preserves the unit and is tracially compatible with $h$. Then there is a unital cocycle embedding
$(\varphi,\mathbbmss{u})\colon(A,\alpha)\to(B_{\mathcal Z},\gamma_B)$ satisfying
\[
K_*(\varphi)=K_*(j_B)\circ K_*(x)
\quad\text{and}\quad
\tau\circ\varphi=h(\tau|_B)
\]
for every $\tau\in T(B_{\mathcal Z})$.
\end{cor}
\begin{proof}
    Apply \autoref{prop:tracialCC} to obtain a cocycle conjugacy
    $(\Theta,\mathbbmss{w})\colon(\mathcal M_A,\alpha)\to(\mathcal M_B,\beta)$ satisfying
    $(\tau\circ\Theta)|_A=h(\tau)$ for all $\tau\in T(B)$.
    Denote by $j_B\colon B\to B_{\mathcal Z}$ the canonical embedding into the first factor, denote by $\iota_\infty\colon B_{\mathcal Z}\to E_B$ the inclusion as constant sequences, and set
    \[
    \kappa=KK^G(\iota_\infty\circ j_B)(x)\in\KK^G(A,E_B).
    \]
    Let $\theta\colon A\to \mathcal M_B$ denote the restriction of $\Theta$ to $A\subseteq \mathcal M_A$.
    Since $q_{B,\mathcal Z}\circ\iota_\infty\circ j_B=\lambda_B$, tracial compatibility gives
    $(q_{B,\mathcal Z})_*(\kappa)=[\theta,\mathbbmss{w}]$ in $\KK^G(A,\mathcal{Q}_B)$.
    Apply \autoref{thm:realization} to obtain a cocycle morphism $(\psi,\mathbbmss v)\colon(A,\alpha)\to E_B$ lifting $(\theta,\mathbbmss{w})$ with $
    [\psi,\mathbbmss v]=\kappa$.
    Since $[\psi,\mathbbmss v]=KK^G(\iota_\infty\circ j_B)(x))$, \autoref{prop:reparametrization} gives a cocycle embedding $(\varphi,\mathbbmss u)\colon(A,\alpha)\to(B_{\mathcal Z},\gamma_B)$ such that
    \[
    (\iota_\infty\circ\varphi,\iota_\infty\circ\mathbbmss u)
    \sim_{\mathrm u}(\psi,\mathbbmss v)
    \]
    as cocycle morphisms $(A,\alpha)\to((B_{\mathcal Z})_\infty,(\gamma_B)_\infty)$. In particular, $\iota_\infty\circ\varphi\sim_u\psi$.
    Since $K_\ast(\iota_\infty)$ is injective by \cite[Lemma 3.16]{CGSTW}, we deduce that
    $K_*(\varphi)=K_*(j_B)\circ K_*(x)$. Since unitary equivalence also preserves
    traces, we conclude that $\tau\circ\varphi=h(\tau|_B)$ for all $\tau\in T(B_{\mathcal Z})$ as well.
\end{proof}

\subsection{Intertwining and cocycle conjugacy}\label{sec:classification} 

The following theorem will allow us to replace the cocycle embedding
in \autoref{cor:realized-embedding} by a cocycle conjugacy and thereby
prove \autoref{thm:main}. We will also apply the theorem to first-factor
embeddings to prove \autoref{cor:ssa-intro} and \autoref{cor:bernoulli-intro}
without assuming the UCT.

\begin{thm}\label{thm:rigidity}
Let $G$ be a countable group, let $A$ and $B$ be simple, separable,
unital, stably finite, nuclear, $\mathcal{Z}$-stable C*-algebras, and let
$\alpha\colon G\to\Aut(A)$ and $\beta\colon G\to\Aut(B)$ be amenable and strongly outer
actions. Let
$(\varphi,\mathbbmss{u})\colon(A,\alpha)\to(B,\beta)$ be a unital cocycle
embedding whose class is invertible in $\KK^G(A,B)$ and which induces an
affine homeomorphism $T(B)\to T(A)$. Then $(\varphi,\mathbbmss{u})$ is approximately unitarily equivalent
to a cocycle conjugacy. 
\end{thm}
\begin{proof}
    We first treat the case $\mathbbmss u=1$, so that $\varphi$ is an equivariant homeomorphism. Define $h\colon T(B)\to T(A)$ by $h(\tau)=\tau\circ \varphi$ for
    $\tau\in T(B)$, and write $\iota_{\infty,A}\colon A\to A_\infty$ and $\iota_{\infty,B}\colon B\to B_\infty$ for the inclusions as constant sequences.
    Denote the corresponding maps into $A^\infty$ and $B^\infty$ by $\iota^\infty_A$ and $\iota^\infty_B$, respectively.
    Apply part~(1) of \autoref{prop:tracialEU} to obtain a unital equivariant homomorphism
    $\theta_0\colon B\to A^\infty$ such that
    $\psi\circ\theta_0=h^{-1}(\psi|_A)$ for all $\psi\in T_\infty(A)$.
    Since $\theta_0\circ \varphi$ and $\iota^\infty_A$ induce the same map
    on limit traces (namely, restriction to $A$), part~(2) of \autoref{prop:tracialEU} applied to
    $(\theta_0\circ \varphi,\mathbbm{1})$ and $(\iota^\infty_A,\mathbbm{1})$ gives $u\in\U(A^\infty)^{\alpha^\infty}$ with
    $u\theta_0(\varphi(a))u^*=\iota^\infty_A(a)$ for all $a\in A$.
    Set $\theta=\Ad(u)\circ\theta_0\colon B\to A^\infty$, and note that $\theta$ is equivariant
    and satisfies $\theta\circ\varphi=\iota^\infty_A$. Since $[\varphi]$ is
    invertible, part~(1) of \autoref{thm:relative-subalgebra}
    gives a unital equivariant homomorphism
    $\rho\colon B\to A_\infty$ satisfying
    \begin{equation}\label{eq:left-composite}
    q_{A_\infty}\circ\rho=\theta
    \quad\text{and}\quad \rho\circ \varphi=\iota_{\infty,A}.
    \end{equation}
    In particular, $KK^G(\varphi)([\rho])=[\iota_{\infty,A}]$, so
    $[\rho]=KK^G(\varphi)^{-1}([\iota_{\infty,A}])$ in $\KK^G(B,A_\infty)$.
    Let $\varphi_\infty\colon A_\infty\to B_\infty$ be the map induced by $\varphi$, and set $\psi=\varphi_\infty\circ\rho\colon B\to B_\infty$. Since $\varphi$ induces $h$ and $q_{A_\infty}\circ\rho=\theta$ induces $h^{-1}$,
    the maps $q_{B_\infty}\circ\psi$ and $\iota^\infty_B$ induce the same map
    on limit traces. Moreover, 
    \[\psi\circ \varphi=\varphi_\infty\circ\rho\circ \varphi\stackrel{\eqref{eq:left-composite}}{=}\varphi_\infty\circ\iota_{\infty,A}=\iota_{\infty,B}\circ \varphi.\]
    Apply part~(2) of \autoref{prop:tracialEU} to
    $(q_{B_\infty}\circ\psi,\mathbbm{1})$ and $(\iota^\infty_B,\mathbbm{1})$ with the separable
    subalgebra $\varphi(A)\subseteq B$ to obtain a $\beta^\infty$-invariant unitary $w\in\U(B^\infty\cap \varphi(A)')$ satisfying $\Ad(w)\circ q_{B_\infty}\circ\psi=\iota_B^\infty$.
    Set $S=\iota_{\infty,B}(\varphi(A))$.
\vspace{.1cm}
    
    \textbf{Claim:} \emph{There is $W\in \U(B_\infty\cap S')^{\beta_\infty}$ with $q(W)=w$.}
    Abbreviate $q_{B_\infty}=q$.
    Use \cite[Theorem~A]{GZ} and \cite[Theorem~3.7]{SzaboSSone}, as well as a reindexing argument, to find
    a unital homomorphism $\eta\colon\mathcal Z\to(B_\infty\cap B')^{\beta_\infty}$ such that
    $w$ commutes with $q(\eta(\mathcal Z))$. Use
    \cite[Corollary~4.14]{ThielHaar} to choose a Haar unitary
    $v\in\mathcal Z$, and set
    $U=\eta(v)$. By \autoref{lem:commuting-traces}, we have
    $\tau((wq(U))^k)=\tau(w^k)\tau_{\mathcal Z}(v^k)=0$ for all
    $k\in\Z\setminus\{0\}$ and all $\tau\in T(B^\infty)$.
    Applying \autoref{lem:haar-logarithm}, we obtain a selfadjoint
    element $h\in (B^\infty\cap q(S)')^{\beta^\infty}$ satisfying $e^{ih}=wq(U)$.
    Part~(2) of \autoref{prop:prelim-sigmaideal}, applied to $S$ and
    $C^*(1,h)$, gives a selfadjoint lift $H\in(B_\infty\cap S')^{\beta_\infty}$
    of $h$. Then $W=e^{iH}U^*$ belongs to
    $\U(B_\infty\cap S')^{\beta_\infty}$ and satisfies $q(W)=w$, as desired.
    \vspace{.2cm}
    
    Let $W$ be a lift of $w$ as above, and note that
\[q_{B_\infty}\circ\Ad(W)\circ\psi=\iota^\infty_B \ \ \mbox{ and } \ \
(\Ad(W)\circ\psi)\circ \varphi=\iota_{\infty,B}\circ \varphi.\]
    Thus $\Ad(W)\circ\psi$ and $\iota_{\infty,B}$ are lifts of $\iota^\infty_B$
    whose compositions with $\varphi$ agree with $\iota_{\infty,B}\circ\varphi$.
    Applying part~(2) of \autoref{thm:relative-subalgebra} to these two
    lifts, we obtain $V\in\U(1+J_B)^{\beta_\infty}\cap S'$ satisfying
    $VW\psi(b)W^*V^*=\iota_{\infty,B}(b)$ for all $b\in B$.
    Set $Z=VW\in\U(B_\infty)$ and note that
    \[  [Z,\varphi(a)]=0,\qquad \Ad(Z)(\varphi_\infty(\rho(b)))=\iota_{\infty,B}(b),\quad\text{and}\quad \beta_{\infty,g}(Z)=Z \]
    for all $a\in A$, all $b\in B$, and all $g\in G$. If $(Z_n)_{n\in\N}$ is a sequence of unitaries in $B$ representing $Z$, then the above limits show that conditions (2.1a), (2.1b) and (2.1c) in
    \cite[Lemma 2.1]{SzaboSSone} are satisfied by $Z_n$ if $n$ is large enough. Applying said lemma we deduce that 
    $(\varphi,\mathbbm{1})$ is approximately unitarily equivalent to a cocycle conjugacy, as desired.

    We now treat the general case. Define an action $\beta^{\mathbbmss{u}}\colon G\to\Aut(B)$ by
    $\beta_g^{\mathbbmss{u}}=\Ad(\mathbbmss{u}_g)\circ\beta_g$ for all
    $g\in G$, and note that $\beta^{\mathbbmss u}$ is strongly outer and that it induces the same action on $T(B)$ as $\beta$. Then
    $\varphi\colon(A,\alpha)\to(B,\beta^{\mathbbmss{u}})$ is an equivariant
    embedding and a $KK^G$-equivalence. Apply the case $\mathbbmss u=1$ to $(\varphi,\mathbbm{1})\colon(A,\alpha)\to(B,\beta^{\mathbbmss u})$ to obtain a cocycle conjugacy
    $(\Phi,\mathbbmss{v})\colon(A,\alpha)\to(B,\beta^{\mathbbmss{u}})$
    which is approximately unitarily equivalent to $(\varphi,\mathbbm{1})$.
    Composing with $(\id_B,\mathbbmss{u})$, we obtain the cocycle
    conjugacy $(\Phi,(\mathbbmss{v}_g\mathbbmss{u}_g)_{g\in G})\colon(A,\alpha)\to(B,\beta)$, which is
    approximately unitarily equivalent to $(\varphi,\mathbbmss{u})$.
\end{proof}

We will use the following consequence of \autoref{thm:rigidity} for the
first-factor embeddings appearing in the proof \autoref{cor:ssa-intro}.

\begin{cor}\label{cor:first-factor-rigidity}
Let $G$ be a countable torsion-free group with the Haagerup property, let $A$ be a simple, separable,
unital, stably finite, nuclear, $\mathcal Z$-stable C*-algebra, and let $D$ be a
simple, separable, unital, nuclear C*-algebra with a unique trace $\tau_D$. Let $\alpha\colon G\to\Aut(A)$ be amenable and strongly outer, and let
$\delta\colon G\to\Aut(D)$ be any action. If the first-factor embedding $j_A\colon A\to A\otimes D$ is a $KK$-equivalence, then there exists a cocycle conjugacy
$(\Phi,\mathbbmss{u})\colon(A,\alpha)\to(A\otimes D,\alpha\otimes\delta)$ with $(\Phi,\mathbbmss{u})\approx_u(j_A,\mathbbm{1})$.
In particular, $K_*(\Phi)=K_*(j_A)$ and $(\tau\otimes\tau_D)\circ\Phi=\tau$ for every
$\tau\in T(A)$.
\end{cor}
\begin{proof}
    Since $j_A$ is equivariant and a $KK$-equivalence, \autoref{lem:prelim-detection} implies that $\KK^G(j_A)$ is invertible in $\KK^G(A,A\otimes D)$. Moreover, $j_A$ induces the affine homeomorphism with inverse $h\colon T(A)\to T(A\otimes D)$ given by $h(\tau)=\tau\otimes\tau_D$ for $\tau\in T(A)$.
    Since $\alpha\otimes\delta$ is amenable and strongly outer, the result follows from \autoref{thm:rigidity}.
\end{proof}

We are now ready to prove \autoref{thm:main} from the introduction.
Recall that $\mathcal{Q}_B$ is the norm inductive limit of the uniform tracial
completions $\mathcal M_{B\otimes\mathcal{Z}^{\otimes n}}$ and that
$\lambda_B\colon B\to \mathcal{Q}_B$ is the canonical inclusion. Given an equivariant
affine homeomorphism $h\colon T(B)\to T(A)$, the class $\mathfrak t_{\alpha,\beta}(h)$
defined in \autoref{def:TC} is constructed as follows. Use \autoref{prop:tracialCC}
to choose a cocycle conjugacy $(\Theta,\mathbbmss{w})\colon(\mathcal M_A,\alpha)\to(\mathcal M_B,\beta)$
inducing $h$, and define $\theta\colon A\to \mathcal{Q}_B$ by $\theta(a)=\Theta(a)\in \mathcal M_B$
for all $a\in A$. Then $\mathfrak t_{\alpha,\beta}(h)=[\theta,\mathbbmss{w}]$
in $\KK^G(A,\mathcal{Q}_B)$.

\begin{thm}\label{thm:classification-restated}(Classification)
Let $G$ be a countable group with the Haagerup property, and let $A$ and $B$ be simple,
separable, unital, stably finite, nuclear, $\mathcal{Z}$-stable C*-algebras satisfying the UCT. Let $\alpha\colon G\to\Aut(A)$ and
$\beta\colon G\to\Aut(B)$ be amenable and strongly outer actions.
Then the following are equivalent.
\begin{enumerate}
\item $(A,\alpha)$ and $(B,\beta)$ are cocycle conjugate.
\item There are an equivariant affine
homeomorphism $h\colon T(B)\to T(A)$ and a tracially compatible, invertible, unital class $x\in\KK^G(A,B)$.
\end{enumerate}
Given $x$ and $h$ as in (2), the cocycle conjugacy $(\Phi,\mathbbmss{u})$ can be chosen
so that $K_*(\Phi)=K_*(x)$ and $\tau\circ\Phi=h(\tau)$ for every $\tau\in T(B)$.
\end{thm}
\begin{proof}
It is immediate that (1) implies (2).
Conversely, suppose that (2) holds, and set
    $B_{\mathcal Z}=B\otimes\mathcal{Z}^{\otimes\N}$ with the action
    $\gamma_B=\beta\otimes\beta_G^{\otimes\N}$. 
    By equation~(2.5) in the proof of \cite[Corollary~2.12]{KranzNishikawa},
    applied to the $G$-set $G\times\N$ with left translation on the first
    coordinate, both equivariant tensor-factor embeddings into $\big(\mathcal Z\otimes \mathcal{Z}^{\otimes\N},\id_{\mathcal Z}\otimes \beta_G^{\otimes\N}\big)$
    are $\KK^G$-equivalences.
    Since the unital inclusion $(\C,\id_\C)\to(\mathcal Z,\id_{\mathcal{Z}})$ is a $\KK^G$-equivalence, we deduce that the unital inclusion $(\C,\id_\C)\to \big(\mathcal{Z}^{\otimes\N},\beta_G^{\otimes\N}\big)$ is also a $\KK^G$-equivalence.
    Taking the exterior product with $[\id_B]$, we conclude that the
    first-factor embedding $j_B\colon(B,\beta)\to(B_{\mathcal Z},\gamma_B)$
    is a $\KK^G$-equivalence. Since $\mathcal{Z}^{\otimes\N}$ has a unique trace, restriction
    along $j_B$ is an affine homeomorphism. Thus \autoref{thm:rigidity}
    gives a cocycle conjugacy
    $F_B=(\Phi_B,\mathbbmss{v})\colon(B,\beta)\to(B_{\mathcal Z},\gamma_B)$ which is
    approximately unitarily equivalent to $(j_B,\mathbbm{1})$. In particular,
    $K_*(\Phi_B)=K_*(j_B)$ and $\tau\circ\Phi_B=\tau|_B$
    for all $\tau\in T(B_{\mathcal Z})$.
    
    Apply \autoref{cor:realized-embedding} to obtain
    a unital cocycle embedding
    $f=(\varphi,\mathbbmss{u})\colon(A,\alpha)\to(B_{\mathcal Z},\gamma_B)$ satisfying
    $K_*(\varphi)=K_*(j_B)\circ K_*(x)$ and
    $\tau\circ\varphi=h(\tau|_B)$ for all $\tau\in T(B_{\mathcal Z})$.
    
    \begin{claim}
$[\varphi,\mathbbmss{u}]$ is invertible in $KK^G(A,B_\mathcal{Z})$.
    \end{claim}
    \begin{claimproof}
    Write $D=B_{\mathcal Z}$, let $\iota_{\infty,D}\colon D\to D_\infty$
    be the canonical embedding, and set $y=KK^G(j_B)(x)\in KK^G(A,D)$.
    Then $y$ is invertible, and the construction in the proof of
    \autoref{cor:realized-embedding} gives
    \[
    (\iota_{\infty,D})_*[\varphi,\mathbbmss{u}]
    =(\iota_{\infty,D})_*(y).
    \]
    Thus $d=[\varphi,\mathbbmss{u}]\circ y^{-1}-[\id_D]$ belongs to the
    kernel of $(\iota_{\infty,D})_*$. We will now show that $d^2=0$.
    
    Let $\rho_D\colon D\to\ell^\infty(\N,D)$ be the embedding as constant sequences.
    Applying part~(2) of \autoref{prop:bootstrap} to the extension
    \[
    0\longrightarrow c_0(\N,D)\longrightarrow\ell^\infty(\N,D)
    \longrightarrow D_\infty\longrightarrow0,
    \]
    we obtain a lift $\widetilde d\in\KK^G(D,c_0(\N,D))$ of $KK^G(\rho_D)(d)$.
    For a separable $G$-algebra $C$, let $qC$ be the kernel of the fold map
    $C\ast C\to C$ and set $P(C)=\mathcal K_G\otimes q(\mathcal K_G\otimes C)$.
    By \cite[Theorem~6.5]{MeyerGenHom}, there is an equivariant homomorphism $\theta\colon P(D)\to P(c_0(\N,D))$
    representing $\widetilde d$. Then
    $\theta_n=P(\operatorname{ev}_n)\circ\theta$ represents $d$ for every $n\in\N$.
    Moreover, since  $P(\operatorname{ev}_n)$
    vanishes on the image of $P(\bigoplus_{j=1}^m D)$ whenever $n>m$,
    and the union of these images is dense in $P(c_0(\N,D))$ by the
    free-product description of $q$, it follows that $\lim_{n\to\infty}\theta_n(x)=0$ for all $x\in P(D)$.
    
    For each $n\in\N$, choose an equivariant homotopy $(H_{n,t})_{t\in[0,1]}$
    from $\theta_n$ to $\theta_{n+1}$. A diagonal argument on a dense sequence in $P(D)$
    gives increasing integers $k_n\in\N$ such that
    \[
    \lim_{n\to\infty}\sup_{t\in[0,1]}
    \|\theta_{k_n}(H_{n,t}(x))\|=0
    \]
 for all $x\in P(D)$. for all $x\in P(D)$. Note that $\theta_{k_n}\circ H_{n,t}$ is a homotopy betweeen $\theta_{k_n}\circ\theta_n$ and
 $\theta_{k_n}\circ\theta_{n+1}$.
 Since $\theta_{k_n}$ and $\theta_{k_{n+1}}$ represent $d$, there is an
 equivariant homotopy $L_{n,t}$ between them. Thus the path
 $L_{n,t}\circ\theta_{n+1}$ satisfies
 \[
 \sup_{t\in[0,1]}\|L_{n,t}(\theta_{n+1}(x))\|
 \leq\|\theta_{n+1}(x)\|\to 0
 \]
 for all $x\in P(D)$. The preceding two estimates show that the
 concatenation extends by zero at infinity. Thus
 $\theta_{k_1}\circ\theta_1$, which represents $d^2$ by
 \cite[Theorem~6.5]{MeyerGenHom}, is equivariantly null homotopic.
 Hence $d^2=0$, so $[\id_D]+d$ has inverse
    $[\id_D]-d$. Since $[\varphi,\mathbbmss{u}]=([\id_D]+d)\circ y$,
    we conclude that $[\varphi,\mathbbmss{u}]$ is invertible.
        \end{claimproof}

   Since $\tau\circ\varphi=h(\tau\circ\Phi_B)$ for all $\tau\in T(B_{\mathcal Z})$
    and $\Phi_B$ is an isomorphism, we deduce that $\varphi$ induces an affine
    homeomorphism $T(B_{\mathcal Z})\to T(A)$. Apply \autoref{thm:rigidity} to obtain a cocycle conjugacy
    $F_A=(\Phi_A,\mathbbmss{z})\colon(A,\alpha)\to(B_{\mathcal Z},\gamma_B)$ satisfying
    \[
    K_*(\Phi_A)=K_*(j_B)\circ K_*(x)
    \quad\text{and}\quad \tau\circ\Phi_A=h(\tau|_B)
    \]
    for all $\tau\in T(B_{\mathcal Z})$.
    It follows that $F_B^{-1}\circ F_A\colon (A,\alpha)\to (B,\beta)$ is a cocycle conjugacy
    and its homomorphism
    $\Phi:=\Phi_B^{-1}\circ\Phi_A$ satisfies
    $K_*(\Phi)=K_*(x)$ and $\tau\circ\Phi=h(\tau)$
    for all $\tau\in T(B)$, as desired.
\end{proof}

We now apply \autoref{cor:first-factor-rigidity} to prove \autoref{cor:ssa-intro}
from the introduction.

\begin{cor}\label{cor:ssa-body}
Let $G$ be a countable torsion-free amenable group, and let $\mathcal D$ be a stably finite
strongly self-absorbing C*-algebra. Then any two strongly outer actions of $G$
on $\mathcal D$ are cocycle conjugate.
\end{cor}
\begin{proof}
By \cite[Theorem 2.2]{DW}, the first-factor
    embedding $\mathcal D\to\mathcal D\otimes\mathcal D$ is homotopic to an isomorphism, and in particular is a $KK$-equivalence. (Note that we have not chosen actions on any of the tensor factors.) By \autoref{lem:prelim-detection}, it follows that the equivariant first-factor embedding $(\mathcal D,\alpha)\to(\mathcal D\otimes\mathcal D,\alpha\otimes\beta)$ is a $KK^G$-equivalence. By \autoref{thm:rigidity}, we have $\alpha\cc\alpha\otimes\beta$. Reversing the roles of $\alpha$ and $\beta$, we also get $\beta\cc\beta\otimes\alpha$, and thus $\alpha\cc\beta$ as desired.
\end{proof}

We turn to \autoref{cor:bernoulli-intro} from the introduction. For a
countable group $G$, identify $\mathcal{Z}$ with $\bigotimes_{g\in G}\mathcal{Z}$
and let $\beta_G$ denote the Bernoulli shift on $\mathcal Z$.

\begin{cor}\label{cor:bernoulli-body}
Let $G$ be a countable group with the Haagerup property, let $A$ be a simple,
separable, unital, stably finite, nuclear, $\mathcal{Z}$-stable C*-algebra, and let $\alpha\colon G\to\Aut(A)$ be an amenable action. Then $\alpha$ is strongly outer if and only if
\[
(A,\alpha)\cc(A\otimes\mathcal{Z},\alpha\otimes\beta_G).
\]
\end{cor}
\begin{proof}
	Since it is clear that $\alpha$ is strongly outer whenever it absorbs $\beta_G$, we only need to show the ``only if" implication, so assume that $\alpha$ is strongly outer. Since $\alpha$ is amenable, we have $\alpha\cc\alpha\otimes\id_{\mathcal Z}$ by \cite[Theorem A]{GZ}.
    By equation~(2.5) in the proof of \cite[Corollary 2.12]{KranzNishikawa},
    applied to $\mathcal Z$ and the action of $G$ on itself by left translation,
    the first-factor embedding $(\mathcal Z,\id_{\mathcal Z})\to (\mathcal Z\otimes\mathcal Z,\id_{\mathcal Z}\otimes\beta_G)$ is a
    $KK^G$-equivalence. It follows
    that the first-factor embedding
    \[
    j_{A\otimes\mathcal Z}\colon(A\otimes\mathcal Z,\alpha\otimes\id_{\mathcal Z})\to
    (A\otimes\mathcal Z\otimes\mathcal Z,\alpha\otimes\id_{\mathcal Z}\otimes\beta_G)
    \]
    is also a $KK^G$-equivalence. Moreover, 
    $j_{A\otimes\mathcal Z}$ induces the affine
    homeomorphism $T(A\otimes\mathcal{Z})\to T(A\otimes\mathcal Z\otimes\mathcal Z)$ given by $\tau\mapsto \tau\otimes\tau_{\mathcal{Z}}$, with respect to which $x=[j_{A\otimes \mathcal{Z}}]$ is tracially compatible.
    Applying \autoref{thm:rigidity} we obtain
    $\alpha\otimes\id_{\mathcal Z}\cc\alpha\otimes\id_{\mathcal Z}\otimes\beta_G$,
    and hence $\alpha\cc\alpha\otimes\beta_G$, as desired.
\end{proof}

\subsection{Tracial compatibility and the trace pairing}\label{sec:example}

For two actions on a monotracial algebra $A$, any KK$^G$-equivalence inducing the identity on $K_0(A)$ preserves the ordinary trace pairing. The following example proves that such a $KK^\Z$-equivalence may exist even if the actions are not cocycle conjugate, showing that tracial compatibility in part~(2) of \autoref{thm:classification-restated} cannot be replaced by preservation of the trace pairing.

\begin{prop}\label{prop:rotation-example}
Let $\theta\in\R\setminus\Q$. Then the irrational rotation algebra $A_\theta$ admits uncountably many strongly outer actions of $\Z$ which are pairwise $KK^\Z$-equivalent through classes preserving the ordinary trace pairing, but which are not pairwise cocycle conjugate.
\end{prop}
\begin{proof}
    Denote by $u,v\in A_\theta$ the canonical unitaries.
    For $s\in[0,1]$, define $\alpha^s\colon\Z\to\Aut(A_\theta)$ by
    $\alpha^s_n(u)=e^{2\pi ins}u$ and $\alpha^s_n(v)=v$ for all $n\in\Z$.
    Denote by $\tau$ the unique trace on $A_\theta$, and set $S=[0,1]\setminus(\Q+\theta\Q)$.
    For $s\in S$ and $n\in\Z\setminus\{0\}$, we have $ns\notin\Z+\theta\Z$,
    so the extension of $\alpha^s_n$ to $\pi_\tau(A_\theta)''$ is outer by \cite[Lemma 3.2]{OsakaPhillips}.
    Thus $\alpha^s$ is strongly outer for every $s\in S$.

    Set $D=C([0,1],A_\theta)$, and define $\delta\colon\Z\to\Aut(D)$ by
    $\delta_n(f)(r)=\alpha^r_n(f(r))$ for all $f\in D$, all $n\in\Z$ and all $r\in[0,1]$.
    Since $[0,1]$ is contractible, for each $s\in S$ the equivariant evaluation map $\operatorname{ev}_s\colon(D,\delta)\to(A_\theta,\alpha^s)$ is a nonequivariant homotopy equivalence, so the class $[\operatorname{ev}_s]\in\KK^\Z(D,A_\theta)$ is invertible by \autoref{lem:prelim-detection}. For $s,t\in S$, set
    \[
    x_{s,t}=KK^\Z(\mathrm{ev}_t)\big([\operatorname{ev}_s]^{-1}\big)
    \in\KK^\Z((A_\theta,\alpha^s),(A_\theta,\alpha^t)).
    \]
    Note that the maps ev$_s$ and ev$_t$ are homotopic, and therefore
    $\operatorname{Res}^{\Z}_{\{0\}}(x_{s,t})=[\id_{A_\theta}]$.
    In particular, $x_{s,t}$ induces the identity on $K_0(A_\theta)$. Since $A_\theta$ has a unique trace, it follows that $x_{s,t}$ preserves the ordinary trace pairing.

    Fix $s\in S$, and set $C_s=A_\theta\rtimes_{\alpha^s}\Z$. Since $\alpha^s$ is
    strongly outer, \cite[Corollary 1.7]{Ursu} implies that there is a unique trace $\tau_s$ on $C_s$. The implementing
    unitary $w\in C_s$ satisfies $wu=e^{2\pi is}uw$ and $wv=vw$, so $C_s$
    is the three-dimensional noncommutative torus with generators $v,u,w$.
    Applying Elliott's trace formula \cite[Theorem 3.1]{ElliottTori} in the
    form of \cite[Corollary 4.2 and Section 4.3]{Chakraborty}, we obtain
    \begin{equation}\label{eq:rotation-trace-range}
    (\tau_s)_*(K_0(C_s))=\Z+\theta\Z+s\Z.
    \end{equation}
    If $t\in S$ and $\alpha^t$ is cocycle conjugate to $\alpha^s$, then $C_t$
    and $C_s$ are isomorphic and hence their traces have the same range on $K_0$, so
    $t\in\Z+\theta\Z+s\Z$ by \eqref{eq:rotation-trace-range}.
    Thus, for each $s\in S$, at most countably many $t\in S$ give an
    action cocycle conjugate to $\alpha^s$. Since $S$ is uncountable,
    choosing one action from each cocycle conjugacy class gives an
    uncountable family in which no two distinct actions are cocycle conjugate, but which are all $KK^\Z$-equivalent via classes preserving the ordinary trace pairing.
\end{proof}

\end{document}